\documentclass[reqno,11pt]{amsart}
\usepackage{amsmath,amssymb,latexsym,soul,cite,mathrsfs,accents}
\usepackage[dvipsnames]{xcolor}
\usepackage{color,enumitem,graphicx}
\usepackage[english]{babel}
\usepackage[a4paper,left=2.6cm,right=2.6cm,top=2.9cm,bottom=2.9cm]{geometry}
\usepackage{tensor}
\usepackage{microtype}
\usepackage[colorlinks=true,urlcolor=black,
  citecolor=red,linkcolor=blue,linktocpage,pdfpagelabels,
  bookmarksnumbered,bookmarksopen,hypertexnames=false]{hyperref}
\newtheorem{theorem}{Theorem}
\newtheorem{lemma}[theorem]{Lemma}
\newtheorem{corollary}[theorem]{Corollary}
\newtheorem{proposition}[theorem]{Proposition}
\newtheorem{remark}[theorem]{Remark}

\newcommand{\innerthmname}{}

\theoremstyle{definition}

\makeatletter
\def\namedlabel#1#2{\begingroup
  #2%
  \def\@currentlabel{#2}%
  \phantomsection\label{#1}\endgroup
}

\def\XXint#1#2#3{{\setbox0=\hbox{$#1{#2#3}{\int}$}%
  \vcenter{\hbox{$#2#3$}}\kern-.6\wd0}}

\newcommand*\owedge{\mathpalette\@owedge\relax}
\newcommand*\@owedge[2]{%
  \mathbin{\ooalign{%
    $#1\m@th\bigcirc$\cr
    \hidewidth$#1\m@th\wedge$\hidewidth\cr
  }}%
}
\makeatother

\newcommand{\ud}{\mathrm{d}}

\allowdisplaybreaks[3]

\newcommand{\R}{\mathbb R}
\newcommand{\Z}{\mathbb Z}
\newcommand{\Sn}{\mathbb S^{n-1}}
\newcommand{\dd}{\,\ud}
\setlist[enumerate]{label=\textup{(\roman*)},leftmargin=2em,itemsep=3pt,topsep=4pt}
\title[The critical Hartree equation with an isolated singularity]
  {Classification and nondegeneracy for the\\critical Hartree equation with an isolated singularity}
\author[T. Feng]{Tao Feng}
\author[M. Yang]{Minbo Yang}
\address[T. Feng]{School of Mathematical Sciences, Zhejiang Normal University
  \newline\indent 321004, Jinhua-ZJ, People's Republic of China}
\email{\href{mailto:fengtao@zjnu.edu.cn}{fengtao@zjnu.edu.cn}}
\address[M. Yang]{School of Mathematical Sciences, Zhejiang Normal University
  \newline\indent 321004, Jinhua-ZJ, People's Republic of China}
\email{\href{mailto:mbyang@zjnu.edu.cn}{mbyang@zjnu.edu.cn}}
\date{}
\hypersetup{pdfauthor={Tao Feng and Minbo Yang},pdftitle={Classification and nondegeneracy for the critical Hartree equation with an isolated singularity}}

\begin{document}
\begin{abstract}
We study positive classical solutions $u$ of the critical Hartree equation in $\R^n\setminus\{0\}$ for $n\ge3$ and Riesz order $0<\alpha<n$. We give a necessary and sufficient condition for the singularity at the origin to be removable. If it is nonremovable, then $u$ is radial and satisfies $u(x)\asymp |x|^{-(n-2)/2}$ for all $x\ne0$.
We construct Fowler solutions $u(r)=r^{-(n-2)/2}v(\log r)$, where $v$ is nonconstant and periodic. The minimum of $v$ can be any $c\in(0,c_0)$, where $c_0$ is the unique positive constant profile.
We also determine a critical period and prove that there is a Fowler solution whose profile has least period $T$ if and only if $T$ is greater than this critical period.

For $0<\alpha<2$, we develop a method that combines weighted estimates with conservation of energy to classify solutions with a nonremovable singularity. We prove that every such solution is either homogeneous or a Fowler solution. The same classification holds for $\alpha=2$ and for even integers $4\le\alpha\le n-4$.

In these cases, each Fowler solution is uniquely determined, up to dilation, by either the minimum of its periodic profile or its energy. On the cylinder, the linearized equation at each Fowler solution has a two-dimensional space of solutions of at most polynomial growth.
\end{abstract}
\maketitle

\numberwithin{equation}{section}
\numberwithin{theorem}{section}

\section{Introduction and main results}

Let $n\ge3$, $0<\alpha<n$ and $p=(n+\alpha)/(n-2)$. We study positive classical solutions $u\in C^2(\R^n\setminus\{0\})$ of the critical Hartree equation
\begin{equation}\label{eq:hartree}
 -\Delta u=V[u]u^{p-1}\quad\text{in }\R^n\setminus\{0\},
\end{equation}
where the Hartree potential is given by
\[
 V[u](x)=\frac1p\int_{\R^n}\frac{u(y)^p}{|x-y|^{n-\alpha}}\dd y .
\]
Since $u$ is $C^2$ away from the origin, $-\Delta u(x)$ is finite for every $x\ne0$. As $u(x)^{p-1}>0$, the pointwise identity~\eqref{eq:hartree} implies that $V[u](x)<\infty$. We call the singularity at the origin \emph{removable} if $u$ extends to a positive $C^2$ solution of~\eqref{eq:hartree} on $\R^n$, and \emph{nonremovable} otherwise.

Hartree and Choquard equations arise in the study of nonlocal interactions in quantum mechanics. In Pekar's model of a polaron~\cite{Pekar}, an electron polarizes the surrounding crystal and interacts with the resulting electric field. In three dimensions this interaction is described by the Coulomb kernel $|x-y|^{-1}$. We refer to Moroz and Van Schaftingen~\cite{MVS} for the physical background and a survey of Choquard equations.

For the Riesz kernel $|x-y|^{\alpha-n}$, the choice $p=(n+\alpha)/(n-2)$ makes~\eqref{eq:hartree} invariant under the dilations
\[
 u_\lambda(x)=\lambda^\beta u(\lambda x),\qquad
 \beta=\frac{n-2}{2},\quad \lambda>0 .
\]

If the singularity is removable, the problem reduces to the classification of positive entire solutions. For $p\ge2$, Du and Yang~\cite{DY} and Guo, Hu, Peng and Shuai~\cite{GHPS} classified positive solutions of finite energy. For the full range $0<\alpha<n$, Le~\cite[Theorem~2]{Le} and Andrade, Feng, Piccione and Yang~\cite[Theorem~1.1]{AFPY} obtained the classification without assuming finite energy. In the normalization of~\eqref{eq:hartree}, let
\[
 A_{n,\alpha}=
 \left(\frac{pn(n-2)\Gamma((n+\alpha)/2)}
 {\pi^{n/2}\Gamma(\alpha/2)}\right)^{1/(2p-2)} .
\]
Then for some $\mu>0$ and $x_0\in\R^n$,
\begin{equation}\label{eq:intro-bubble}
 u(x)=A_{n,\alpha}\left(\frac{\mu}{\mu^2+|x-x_0|^2}\right)^{\frac{n-2}{2}}.
\end{equation}
These are the Aubin--Talenti bubbles~\cite{Aubin,Talenti} up to a constant factor. Symmetry and classification results for a related scalar critical integral equation can be found in~\cite{CLO05,CLO}. For related Schr\"odinger--Hartree--Maxwell equations and critical Hartree problems on bounded domains, see~\cite{DLQ} and~\cite{GY,SYZ}, respectively.

In this paper we are interested in solutions with a nonremovable singularity at the origin. Under the assumption that $u(x)\to+\infty$ as $x\to0$, Andrade, Feng, Piccione and Yang~\cite[Theorem~1.2]{AFPY} proved that $u$ is radially symmetric about the origin and nonincreasing in $|x|$. For the equation in a punctured ball, with the potential taken over the ball, they also proved an upper bound of order $|x|^{-\beta}$ and asymptotic radial symmetry under the same assumption~\cite[Theorem~1.4]{AFPY}.
Under the assumption of finite total curvature, Feng, Yang and Zhou~\cite{FYZ} derived asymptotic estimates near an isolated singularity for a planar Hartree equation with exponential nonlinearity.
For results on singular sets of zero capacity, Choquard--Pekar inequalities and symmetry of singular solutions to fractional Hartree equations, see~\cite{CGJ}, \cite{GT} and~\cite{AFPYfrac,GJY,GJYsub,GJYcrit}, respectively.

To our knowledge, our joint work with J.~H.~Andrade and P.~Piccione~\cite{AFPYfrac} was the first to establish radial symmetry for positive singular solutions of the critical fractional Hartree equation throughout the range~$0<s<1$ and~$0<\alpha<n$. Under an additional restriction on~$\alpha$, we also constructed Delaunay solutions for all sufficiently large periods. Gu, Jevnikar and Yang later treated the subcritical case~\cite{GJYsub} and extended our symmetry result in the critical case~\cite{GJYcrit}.

For~\eqref{eq:hartree}, our first result shows that nonremovability alone implies blow-up and gives the precise order of $u$ at the origin and at infinity.

\begin{theorem}\label{thm:sing}
Let \(n\ge3\) and \(0<\alpha<n\). Suppose that \(u\in C^2(\R^n\setminus\{0\})\) is a positive classical solution of~\eqref{eq:hartree}. The singularity at the origin is removable if and only if
\[
 \liminf_{x\to0}|x|^\beta u(x)=0 .
\]
In the nonremovable case, $u$ is radial about the origin and $u_r(r)<0$ for $r=|x|>0$. Moreover, $m_u:=\inf_{x\ne0}|x|^\beta u(x)>0$ and there is a constant $M_{n,\alpha}$ depending only on $n,\alpha$ such that
\begin{equation}\label{eq:intro-bound}
 m_u\le |x|^\beta u(x)\le M_{n,\alpha}\qquad\text{for all }x\ne0 .
\end{equation}
\end{theorem}

We prove radial symmetry by the method of moving spheres~\cite{Li,LiZhang,LiZhu}. The key observation is that equality at a stopping radius would make the singularity removable. In view of~\eqref{eq:intro-bound} and the scaling law $V[u_\lambda](x)=\lambda^\gamma V[u](\lambda x)$, where $\gamma=(n-\alpha)/2$, we set $r=|x|$ and introduce the Emden--Fowler variables
\begin{equation}\label{eq:intro-ef}
 t=\log r,\qquad v(t)=r^\beta u(r),\qquad W(t)=r^\gamma V[u](r) .
\end{equation}
Let $\dd\theta$ denote surface measure on $\Sn$ and set
\begin{equation}\label{eq:kernel}
 K_\alpha(t)=\int_{\Sn}\frac{\dd\theta}{[2(\cosh t-\theta_1)]^\gamma}.
\end{equation}
Then~\eqref{eq:hartree} becomes
\begin{equation}\label{eq:cyl}
 -v''+\beta^2 v=Wv^{p-1},\qquad W=\frac1p K_\alpha*v^p
 \quad\text{on }\R .
\end{equation}
Here $*$ denotes convolution on $\R$. The kernel $K_\alpha$ is positive, even and integrable. Set
\[
 \kappa=\int_\R K_\alpha(s)\dd s,\qquad
 c_0=\left(\frac{p\beta^2}{\kappa}\right)^{1/(2p-2)} .
\]

The unique positive constant solution $v\equiv c_0$ of~\eqref{eq:cyl} corresponds to $u(x)=c_0|x|^{-\beta}$. By Theorem~\ref{thm:sing}, it remains to classify the bounded nonconstant solutions of~\eqref{eq:cyl} with positive infimum. Since $u_\lambda$ has profile $v(t+\log\lambda)$, dilations of $u$ correspond to translations of $v$. We call $u$ a \emph{Fowler solution} if $v$ is nonconstant and periodic, and refer to $c=\min_\R v$ as its \emph{necksize}~\cite{Koenig}.

For the classical Yamabe equation $-\Delta z=z^{(n+2)/(n-2)}$, the symmetry theorem of Caffarelli, Gidas and Spruck~\cite{CGS} reduces the classification of positive singular solutions to the study of
\[
 -w''+\beta^2w=w^{(n+2)/(n-2)},\qquad w(t)=r^\beta z(r).
\]
The nonconstant singular profiles trace closed orbits in the phase plane, each determined by its minimum~\cite{Fowler,Schoen}. The same family describes the asymptotic behavior of solutions near an isolated singularity in a ball~\cite{CGS,KMPS}. See also~\cite{HLL,CLi} for higher order expansions and asymptotic symmetry.

For the higher order equation
\[
 (-\Delta)^\sigma z=z^{(n+2\sigma)/(n-2\sigma)},\qquad 0<\sigma<n/2 ,
\]
the value and first derivative at a minimum no longer give all the initial data when $\sigma$ is an integer greater than one. In the biharmonic case, Guo, Huang, Wang and Wei~\cite{GHWW} constructed periodic solutions, and Frank and K\"onig~\cite{FK} proved uniqueness up to translation for a given minimum. See also~\cite{Ratzkin} for the asymptotic problem,~\cite{AW} for the sixth order equation and~\cite{Koenig} for the classification at all integer orders.

For noninteger $\sigma$ the radial equation is nonlocal. DelaTorre and Gonz\'alez~\cite{DG} computed the Fourier symbol of the operator on the cylinder. For local estimates and the construction of periodic solutions, see~\cite{CJSX,JX} and~\cite{DelaTorre,JX}, respectively. Andrade et al.~\cite{ADdORW} treated the classification for $\sigma<1$ close to one. Following their work on the boundary Yamabe problem~\cite{JLXB}, Jin, Liao and Xiong~\cite[Theorems~1.1 and~1.3]{JLX} classified the orbits by their Hamiltonian and determined the radial Jacobi fields of polynomial growth for $0<\sigma<1$ and $n\ge2$. Andrade et al.~\cite[Theorem~1]{ADKRWY} obtained the classification for $0<\sigma<n/2$.

For the critical Hartree equation~\eqref{eq:hartree}, Andrade, Feng, Piccione and Yang~\cite[Conjecture~1.5(i)]{AFPY} conjectured the existence of Fowler solutions for every~$0<\alpha<n$. We prove this conjecture and determine the possible values of the minimum and of the least period.

Let $\widehat K_\alpha(\xi)=\int_\R K_\alpha(t)e^{-i\xi t}\dd t$. By Lemma~\ref{lem:frequency}, the equation
\[
 \xi^2+(2-p)\beta^2-c_0^{2p-2}\widehat K_\alpha(\xi)=0
\]
has a unique positive root $\omega_0$. Thus $\cos(\omega_0t)$ solves the linearized equation at $c_0$. We set $T_*=2\pi/\omega_0$.

\begin{theorem}\label{thm:exist}
Let \(n\ge3\) and \(0<\alpha<n\).
\begin{enumerate}
\item For every \(0<c<c_0\), equation~\eqref{eq:cyl} admits a positive nonconstant periodic solution \(v\) with \(\min_\R v=c\).
\item Equation~\eqref{eq:cyl} admits a positive nonconstant periodic solution of least period $T$ if and only if $T>T_*$. For $0<T\le T_*$, every positive $T$-periodic solution of~\eqref{eq:cyl} is identically equal to $c_0$.
\end{enumerate}
In both existence statements the solution can be chosen even, with
\[
 v(0)=\min_\R v,\qquad v'(t)>0\quad\text{for }0<t<T/2,
\]
where $T$ denotes its least period.
\end{theorem}

We combine local bifurcation at $c_0$ with Leray--Schauder degree theory. By prescribing the minimum and solving for the profile and its frequency, we can use a priori bounds on the period to continue the degree from small oscillations to every $0<c<c_0$. The difficulty in proving the converse is to rule out all nonconstant positive solutions of period $T\le T_*$, regardless of their amplitude. We factor the convolution operator in~\eqref{eq:cyl} and compare the logarithmic derivatives of $v$ and $W$ over one period. This argument requires no symmetry or monotonicity of the periodic solution.

It is natural to ask whether the Fowler solutions of Theorem~\ref{thm:exist}, together with the homogeneous solution, exhaust all positive solutions with a nonremovable singularity. Even if a profile attains its minimum $c$ at zero, the usual uniqueness theorem for the initial value problem does not apply, since
\[
 v''(0)=\beta^2c-\frac{c^{p-1}}p\int_\R K_\alpha(s)v(s)^p\dd s .
\]
This integral depends on $v$ on the whole line. Moreover, \eqref{eq:intro-bound} does not ensure that $v$ attains its infimum. We settle the classification problem in the following three cases.

\begin{theorem}\label{thm:class}
Let \(n\ge3\) and \(0<\alpha<n\). Suppose that one of the following conditions holds.
\begin{enumerate}
\item \(0<\alpha<2\).
\item \(\alpha=2\).
\item \(\alpha\ge4\) is an even integer and \(n\ge\alpha+4\).
\end{enumerate}
For each \(0<c<c_0\) there is a unique positive periodic solution \(v_c\) of~\eqref{eq:cyl} with \(v_c(0)=\min_\R v_c=c\). This solution is even. If \(T(c)\) denotes its least period, then
\[
 v_c'(t)>0\quad\text{for }0<t<T(c)/2,\qquad
 v_c''(0)>0,\qquad v_c''(T(c)/2)<0 .
\]
The positive classical solutions of~\eqref{eq:hartree} in \(\R^n\setminus\{0\}\) consist precisely of the bubbles~\eqref{eq:intro-bubble}, the homogeneous solution \(c_0|x|^{-\beta}\), and the Fowler solutions
\begin{equation}\label{eq:intro-fowler}
 u_{c,\tau}(x)=|x|^{-\beta}v_c(\log|x|+\tau),\qquad 0<c<c_0,\quad \tau\in\R .
\end{equation}
Each Fowler solution determines \(c\) uniquely and \(\tau\) uniquely modulo \(T(c)\).
\end{theorem}

For $0<\alpha<2$, we prove that two profiles attaining the same minimum at the same point coincide. We estimate their difference on both sides of this point using exponential weights. As $\alpha$ approaches $2$, the leading term of $K_\alpha$ decays too slowly for the direct estimate. We keep the convolution with this term as a second unknown and derive weighted estimates for the resulting system.

It remains to show that a bounded nonconstant solution $v$ of~\eqref{eq:cyl} with positive infimum attains its infimum. By Lemma~\ref{lem:constant-order}, $0<\inf_\R v<c_0$. Translating $v$ along a minimizing sequence and using compactness, we obtain a limit which attains this infimum at zero. Uniqueness at a common minimum identifies the limit with the periodic solution of Theorem~\ref{thm:exist}\textup{(i)}. To compare $v$ with this limit, we follow the Hamiltonian approach of Jin, Liao and Xiong~\cite{JLX} and its integral formulation in~\cite[Section~3.1]{ADKRWY}. For~\eqref{eq:cyl} the conserved energy is
\begin{equation}\label{eq:energy-intro}
 \begin{aligned}
 E(v)={}&\frac12\bigl(v'(t)^2-\beta^2v(t)^2\bigr)+\frac1pW(t)v(t)^p\\
 &-\frac1{p^2}\int_{s<t<r}[-K_\alpha'(r-s)]v(s)^p v(r)^p\dd s\dd r .
 \end{aligned}
\end{equation}

The translates and their limit have the same energy. Near the periodic limit we use the weighted estimates and the first variation of the energy to prove local uniqueness up to translation at fixed energy. It follows that $v$ is itself a translate of the limit.

For even $\alpha$, the potential $W$ satisfies a differential equation of order $\alpha$. When $\alpha=2$, the maximum principle shows that $W$ is proportional to $v$, and the classification follows by phase plane analysis. For even $\alpha\ge4$, prescribing $v$ and $v'$ at a point leaves the initial data for $W$ undetermined. For two profiles $v_1,v_2$, the assumption $n\ge\alpha+4$, or equivalently $p\le2$, makes $\sqrt{v_1v_2}$ a positive supersolution for the second order operator in the equation for their difference. This allows us to factor the operator and reduce the problem to a cyclic first order system. We then prove that a bounded difference with a double zero vanishes identically. In particular, a profile is symmetric about each of its critical points. We obtain periodicity by showing that a nonconstant profile has at least two such points. For related uniqueness results, see K\"onig~\cite[Theorem~3.1]{Koenig} and Huang, Jiang, Zhou and Zhou~\cite[Lemma~4.3]{HJZZ}.

The energy~\eqref{eq:energy-intro} also enters the proof of the lower bound in~\eqref{eq:intro-bound}. In Section~\ref{sec:singularities} we show for every $0<\alpha<n$ that a radial solution has zero energy in the removable case and negative energy otherwise. In the cases covered by Theorem~\ref{thm:class}, we show that the energy, like the minimum, determines a Fowler solution up to dilation.

\begin{theorem}\label{thm:energy}
Let \(n\) and \(\alpha\) be as in Theorem~\ref{thm:class}. For the normalized profile \(v_c\) of least period \(T(c)\), set
\[
 E(c)=E(v_c),\qquad E_0=-\frac{p-1}{2p}\beta^2c_0^2 .
\]
The map
\[
 c\longmapsto\bigl(v_c(T(c)\,\cdot),T(c),E(c)\bigr)
\]
is real analytic from \((0,c_0)\) into \(H^2(\R/\Z)\times\R^2\). Moreover, \(E\) is a real analytic diffeomorphism from \((0,c_0)\) onto \((E_0,0)\) and
\[
 E'(c)<0\qquad\text{for }0<c<c_0 .
\]
\end{theorem}

Here $E_0$ is the energy of $v\equiv c_0$. Thus each $e\in(E_0,0)$ determines exactly one Fowler solution up to dilation. For a given least period we prove finiteness in Corollary~\ref{cor:finite-period}.

To prove $E'(c)<0$, we study the linearized equation. A \emph{Jacobi field} at a Fowler solution $u$ is a classical solution of
\begin{equation}\label{eq:intro-jacobi}
 -\Delta\psi=(p-1)V[u]u^{p-2}\psi+
 u^{p-1}\int_{\R^n}\frac{u(y)^{p-1}\psi(y)}{|x-y|^{n-\alpha}}\dd y \quad\text{in }\R^n\setminus\{0\}.
\end{equation}
Differentiating~\eqref{eq:intro-fowler} with respect to $\tau$ and $c$ gives two independent radial Jacobi fields. Our estimates at a minimum show that they span the space of radial Jacobi fields of at most polynomial growth on the cylinder. If $E'(c)$ vanished, the Fredholm alternative on the circle would give a third independent field in this space. The sign of $E'$ then follows from the endpoint values of the energy.

Can a Jacobi field of polynomial growth depend on the angular variables? For the classical Yamabe equation, Mazzeo, Pollack and Uhlenbeck~\cite{MPU} showed that the two variations above span the space of Jacobi fields of polynomial growth on a nonconstant Delaunay cylinder. See~\cite{ACdORS,ADGW,MP} for applications to problems with several singularities and~\cite{DY,LLTX} for the nondegeneracy of the regular Hartree bubble. Our last result concerns Fowler solutions.

\begin{theorem}\label{thm:jacobi}
Let \(n\) and \(\alpha\) be as in Theorem~\ref{thm:class}. Fix \(0<c<c_0\) and \(\tau\in\R\), and let
\[
 u(x)=u_{c,\tau}(x)=|x|^{-\beta}v_c(\log|x|+\tau).
\]
Suppose that \(\psi\in C^2(\R^n\setminus\{0\})\) is a real-valued solution of~\eqref{eq:intro-jacobi} at \(u\). Set
\[
 h(t,\theta)=e^{\beta t}\psi(e^t\theta),\qquad (t,\theta)\in\R\times\Sn .
\]
If there exist \(C,N>0\) such that
\[
 \sup_{\theta\in\Sn}|h(t,\theta)|\le C(1+|t|)^N \qquad (t\in\R),
\]
then \(\psi\) is radial and there are unique constants \(A_1,A_2\in\R\) such that
\[
 \psi=A_1\partial_\tau u_{c,\tau}+A_2\partial_c u_{c,\tau}.
\]
Here \(\partial_c\) is taken with \(\tau\) fixed. Conversely, every such linear combination solves~\eqref{eq:intro-jacobi} and has at most linear growth in cylindrical coordinates.

If \(h\) satisfies the above growth bound and \(h(t,\cdot)\to0\) uniformly on \(\Sn\) as \(t\to+\infty\) or as \(t\to-\infty\), then \(\psi\equiv0\).
\end{theorem}

We exclude angular dependence by comparing each spherical harmonic mode of positive degree with two positive solutions of the degree-one equation. This works for all $0<\alpha<n$, even for nonperiodic profiles (Lemma~\ref{lem:angular}). Only the dimension estimate for the radial kernel requires the restrictions in Theorem~\ref{thm:class}.

We prove Theorem~\ref{thm:sing} in Section~\ref{sec:singularities}. Sections~\ref{sec:existence} and~\ref{sec:period-sharp} give the existence and the sharp period bound in Theorem~\ref{thm:exist}. Sections~\ref{sec:weighted} and~\ref{sec:classification} prove Theorem~\ref{thm:class} for $0<\alpha<2$ and for even orders, respectively. Section~\ref{sec:energy} proves Theorems~\ref{thm:energy} and~\ref{thm:jacobi} and Corollary~\ref{cor:finite-period}. Appendix~\ref{app:estimates} gives the kernel and quadratic form estimates used in Section~\ref{sec:weighted}.

\section{Radial symmetry and a priori estimates}\label{sec:singularities}

We prove Theorem~\ref{thm:sing} for $0<\alpha<n$. After establishing radial symmetry by the method of moving spheres, we use the Green function on the cylinder to obtain the upper bound in~\eqref{eq:intro-bound}. For the lower bound, we show that $\inf_\R v=0$ implies zero energy and sufficient decay to extend $u$ across the origin.

\subsection{The method of moving spheres}

\enlargethispage{\baselineskip}
\begin{proposition}\label{prop:sing-symmetry}
Let \(u\in C^2(\R^n\setminus\{0\})\) be a positive solution of \eqref{eq:hartree} with a nonremovable singularity at the origin. Then \(u\) is radial about the origin and \(u_r(r)<0\) for every \(r>0\).
\end{proposition}
\begin{proof}
We follow the moving spheres argument in~\cite[Proposition~3.5]{AFPY} with one change in the proof of Claim~2. In~\cite{AFPY}, the assumption that $u(y)\to+\infty$ as $y\to0$ is used to obtain strict inequality at one point outside the sphere. We show that nonremovability suffices.

Fix $x\ne0$. For $0<\mu<|x|$, the inversion in the sphere $\partial B_\mu(x)$ is given by
\begin{equation*}
 \mathcal I_{x,\mu}(y)=x+\frac{\mu^2(y-x)}{|y-x|^2},\qquad y\ne x\,.
\end{equation*}
For $y\notin\{x,\mathcal I_{x,\mu}(0)\}$, define the Kelvin transform of $u$ by
\begin{equation*}
 u_{x,\mu}(y)=\left(\frac{\mu}{|y-x|}\right)^{n-2}u\bigl(\mathcal I_{x,\mu}(y)\bigr)\,.
\end{equation*}
Define the maximal radius by
\begin{equation*}
 \bar\mu(x)=\sup\left\{L\in(0,|x|]:
 \begin{array}{l}
 u_{x,\mu}(y)\le u(y)\ \text{for every }0<\mu<L\\
 \text{and every }y\ne0\ \text{with }|y-x|\ge\mu
 \end{array}\right\}\,.
\end{equation*}
Since the integral representation in~\cite[Proposition~3.4]{AFPY} holds without the blow-up assumption, we can argue as in Claim~1 of the proof of~\cite[Proposition~3.5]{AFPY} to obtain $\bar\mu=\bar\mu(x)>0$. We next show that $\bar\mu=|x|$. Suppose to the contrary that $\bar\mu<|x|$. Letting $\mu\uparrow\bar\mu$ in the comparison inequality defining $\bar\mu(x)$, we obtain by continuity
\begin{equation*}
 u_{x,\bar\mu}(y)\le u(y)\qquad\text{for }y\ne0,\quad |y-x|\ge\bar\mu\,.
\end{equation*}

We claim that there exists $y_0\ne0$ such that
\begin{equation*}
 |y_0-x|>\bar\mu,\qquad u_{x,\bar\mu}(y_0)<u(y_0)\,.
\end{equation*}
Otherwise, $u(y)=u_{x,\bar\mu}(y)$ whenever $y\ne0$ and $|y-x|>\bar\mu$, in particular for $0<|y|<|x|-\bar\mu$. To compare the Hartree potentials at the origin, we now show that $u=u_{x,\bar\mu}$ almost everywhere in $B_{\bar\mu}(x)$ as well. For $y\in B_{\bar\mu}(x)\setminus\{x,\mathcal I_{x,\bar\mu}(0)\}$, let $z=\mathcal I_{x,\bar\mu}(y)$. By the definition of inversion, $z\ne0$, $\mathcal I_{x,\bar\mu}(z)=y$ and $|y-x|\,|z-x|=\bar\mu^2$. Since $|y-x|<\bar\mu$, we have $z\in\R^n\setminus\overline{B_{\bar\mu}(x)}$. Using $u(z)=u_{x,\bar\mu}(z)$ in the Kelvin transform, we obtain
\begin{equation*}
 u_{x,\bar\mu}(y)
 =\left(\frac{\bar\mu}{|y-x|}\right)^{n-2}u(z)
 =\left(\frac{\bar\mu}{|y-x|}\right)^{n-2}u_{x,\bar\mu}(z)
 =\left(\frac{\bar\mu^2}{|y-x|\,|z-x|}\right)^{n-2}u(y)=u(y)\,.
\end{equation*}
Thus $u=u_{x,\bar\mu}$ almost everywhere in $\R^n$.

As $\mathcal I_{x,\bar\mu}(0)=(1-\bar\mu^2/|x|^2)x\ne0$, it follows from~\cite[Proposition~2.2]{AFPY} that $u_{x,\bar\mu}$ is a positive $C^2$ solution of~\eqref{eq:hartree} near the origin. Setting $u(0)=u_{x,\bar\mu}(0)$ gives $u=u_{x,\bar\mu}$ throughout $B_{|x|-\bar\mu}(0)$ and hence a $C^2$ extension of $u$. Using the fact that $u=u_{x,\bar\mu}$ almost everywhere in $\R^n$, we obtain
\begin{equation*}
 V[u](0)=\frac1p\int_{\R^n}\frac{u_{x,\bar\mu}(z)^p}{|z|^{n-\alpha}}\dd z
 =V[u_{x,\bar\mu}](0)<\infty\,.
\end{equation*}
Since $u=u_{x,\bar\mu}$ in a neighborhood of the origin and $u_{x,\bar\mu}$ solves~\eqref{eq:hartree} there, it follows that
\begin{equation*}
 -\Delta u(0)=-\Delta u_{x,\bar\mu}(0)
 =V[u_{x,\bar\mu}](0)u_{x,\bar\mu}(0)^{p-1}
 =V[u](0)u(0)^{p-1}\,.
\end{equation*}
The extension leaves $V[u](y)$ unchanged for every $y\ne0$ because $\{0\}$ has measure zero. Thus $u$ extends to a positive $C^2$ solution of~\eqref{eq:hartree} in $\R^n$, a contradiction. This proves the claim.

By continuity, $u_{x,\bar\mu}<u$ in a neighborhood of $y_0$. The argument in Claim~2 of the proof of~\cite[Proposition~3.5]{AFPY} now allows us to move the sphere past $\bar\mu$, contrary to the definition of $\bar\mu(x)$. Hence $\bar\mu(x)=|x|$ for all $x\ne0$. Arguing as in Claim~3 of the same proof, we obtain $u=u(r)$ and $u_r\le0$. To see that $u_r<0$, we use the radial form of~\eqref{eq:hartree},
\begin{equation*}
 (r^{n-1}u_r)'=-r^{n-1}V[u]u^{p-1}<0\qquad\text{for }r>0\,.
\end{equation*}
Thus $r^{n-1}u_r(r)<s^{n-1}u_r(s)\le0$ for $0<s<r$, which proves that $u_r(r)<0$ for every $r>0$.
\end{proof}

\subsection{The Emden--Fowler transformation}\label{sec:radial-profile}

By Proposition~\ref{prop:sing-symmetry}, it suffices to consider radial solutions when the singularity at the origin is nonremovable. Let $u=u(r)$ be a positive radial solution of~\eqref{eq:hartree}, where $r=|x|>0$. Recall that
\begin{equation*}
 \beta=\frac{n-2}{2},\qquad \gamma=\frac{n-\alpha}{2}\,.
\end{equation*}
Since the Riesz kernel is invariant under rotations, $V[u]$ is also radial. As in~\eqref{eq:intro-ef}, set
\begin{equation*}
 t=\log r,\qquad v(t)=r^\beta u(r),\qquad W(t)=r^\gamma V[u](r)\,.
\end{equation*}
Differentiating $u(r)=r^{-\beta}v(\log r)$ and using $2\beta=n-2$, we obtain
\begin{equation*}
 -v''(t)+\beta^2v(t)
 =-r^{\beta+2}\left(u_{rr}(r)+\frac{n-1}{r}u_r(r)\right)
 =W(t)v(t)^{p-1}\,,
\end{equation*}
where the last equality follows from~\eqref{eq:hartree} and $\beta+2-(p-1)\beta=\gamma$.

As $V[u]$ is radial, we may take $x=re_1$, where $e_1=(1,0,\ldots,0)$. Write $y=\rho\theta$ with $\rho>0$ and $\theta=(\theta_1,\ldots,\theta_n)\in\Sn$, and set $s=\log\rho$. Then
\[
 |re_1-\rho\theta|^2=r^2+\rho^2-2r\rho\theta_1
 =2r\rho\bigl(\cosh(t-s)-\theta_1\bigr).
\]
Using polar coordinates, $p\beta+\gamma=n$ and~\eqref{eq:kernel}, we obtain by Tonelli's theorem
\begin{align*}
 pW(t)
 &=r^\gamma\int_0^\infty\int_{\Sn}
     \frac{\rho^{n-1}u(\rho)^p}{|re_1-\rho\theta|^{2\gamma}}
        \dd\theta\dd\rho\\
 &=\int_0^\infty K_\alpha(t-\log\rho)\,
      v(\log\rho)^p\,\frac{\ud\rho}{\rho}\\
 &=\int_\R K_\alpha(t-s)v(s)^p\dd s\,.
\end{align*}
Thus $v$ and $W$ satisfy the system~\eqref{eq:cyl}, namely
\begin{equation*}
 \begin{cases}
  -v''(t)+\beta^2v(t)=W(t)v(t)^{p-1}, & t\in\R,\\[4pt]
  \displaystyle W(t)=\frac1p\int_\R K_\alpha(t-s)v(s)^p\dd s, & t\in\R\,.
 \end{cases}
\end{equation*}

For fixed $\alpha$, we write $K=K_\alpha$. We shall use the integrability of $t|K'(t)|$ on $(0,\infty)$ to differentiate the double integral in~\eqref{eq:energy-intro}.

\begin{lemma}[The Hartree kernel]\label{lem:hartree-kernel}
Let $0<\alpha<n$. The kernel $K$ defined by~\eqref{eq:kernel} is positive, even and integrable on $\R$, and $K'(t)<0$ for $t>0$. For $0<|t|\le1/2$,
\[
 K(t)\asymp
 \begin{cases}
  |t|^{\alpha-1}, & 0<\alpha<1,\\
  1+\log(1/|t|), & \alpha=1,\\
  1, & 1<\alpha<n.
 \end{cases}
\]
For $|t|\ge1$, we have $K(t)+|K'(t)|\le Ce^{-\gamma|t|}$. Moreover,
\begin{equation}\label{eq:kernel-moment}
 \int_0^\infty t|K'(t)|\dd t=\int_0^\infty K(t)\dd t=\frac{\kappa}{2}<\infty.
\end{equation}
\end{lemma}

\begin{proof}
In view of~\cite[Lemma~3.1(i)]{AFPYfrac}, we need only show that $K'(t)<0$ for $t>0$, estimate $K'$ at infinity and prove~\eqref{eq:kernel-moment}.

On every compact subinterval of $(0,\infty)$, $\cosh t-\theta_1$ is bounded away from zero uniformly in $\theta\in\Sn$. We may therefore differentiate under the integral sign in~\eqref{eq:kernel} to obtain
\[
 K'(t)=-\gamma\int_{\Sn}[2(\cosh t-\theta_1)]^{-\gamma}
         \frac{\sinh t}{\cosh t-\theta_1}\dd\theta<0\qquad(t>0).
\]
For $|t|\ge1$, $|\sinh t|\le C(\cosh t-1)\le C(\cosh t-\theta_1)$, so $|K'(t)|\le CK(t)\le Ce^{-\gamma|t|}$.

Using $K'<0$ and integrating by parts on $[a,b]\subset(0,\infty)$, we obtain
\[
 \int_a^b t|K'(t)|\dd t
 =aK(a)-bK(b)+\int_a^b K(t)\dd t\,.
\]
Since $K$ is even and $tK(t)\to0$ at zero and infinity, \eqref{eq:kernel-moment} follows by letting $a\downarrow0$ and $b\to\infty$.
\end{proof}

\begin{remark}\label{rem:inverse-ef}
If $v$ is a bounded positive $C^2$ solution of~\eqref{eq:cyl}, set $u(x)=|x|^{-\beta}v(\log|x|)$ for $x\ne0$. Reversing the change of variables above and applying Lemma~\ref{lem:hartree-kernel}, we obtain
\[
 0<r^\gamma V[u](r)=W(\log r)\le\frac{\kappa}{p}\|v\|_\infty^p,\qquad r>0\,.
\]
It follows from the first equation in~\eqref{eq:cyl} that $u$ is a positive radial solution of~\eqref{eq:hartree}.
\end{remark}

\subsection{The upper bound and compactness}

We first prove a uniform upper bound for positive solutions of~\eqref{eq:cyl} and derive the Green representation for $v$ on $\R$. We then use these estimates to prove compactness under translations.

\begingroup
\setlength{\abovedisplayskip}{3pt plus 1pt minus 1pt}
\setlength{\belowdisplayskip}{3pt plus 1pt minus 1pt}
\begin{proposition}\label{lem:profile-bound}
Let $v$ be a positive $C^2$ solution of~\eqref{eq:cyl} on $\R$. Then
\[
 v(t)\le M_{n,\alpha},\qquad |v'(t)|\le\beta v(t)\qquad(t\in\R),
\]
where $M_{n,\alpha}>0$ depends only on $n$ and $\alpha$. Moreover,
\[
 v(t)=\frac1{2\beta}\int_\R e^{-\beta|s|}W(t+s)v(t+s)^{p-1}\dd s\,.
\]
\end{proposition}
\begin{proof}
Fix $t\in\R$ and $R>0$. Let $\varphi(s)=\sinh(\beta(R-s))$. Then $-\varphi''+\beta^2\varphi=0$ on $[0,R]$ and
\[
 \varphi(0)=\sinh(\beta R),\quad
 \varphi'(0)=-\beta\cosh(\beta R),\qquad
 \varphi(R)=0,\quad \varphi'(R)=-\beta.
\]
Multiplying the first equation in~\eqref{eq:cyl} at $t\pm s$ by $\varphi(s)$ and integrating by parts twice, we obtain
\begin{align*}
 \int_0^R (Wv^{p-1})(t\pm s)\varphi(s)\dd s
 &=\bigl[v(t\pm s)\varphi'(s)\mp v'(t\pm s)\varphi(s)\bigr]\Big|_0^R\\*
 &\quad{}+\int_0^R v(t\pm s)\bigl(-\varphi''(s)+\beta^2\varphi(s)\bigr)\dd s\\*
 &=\beta v(t)\cosh(\beta R)\pm v'(t)\sinh(\beta R)-\beta v(t\pm R).
\end{align*}
Rearranging the terms, we obtain
\[
 \beta v(t)\pm v'(t)\tanh(\beta R)
 =\frac{\beta v(t\pm R)}{\cosh(\beta R)}
 +\int_0^R\frac{\sinh(\beta(R-s))}{\cosh(\beta R)}(Wv^{p-1})(t\pm s)\dd s.
\]
For $0\le s<R$,
\[
 \frac{\sinh(\beta(R-s))}{\cosh(\beta R)}
 =\tanh(\beta R)\cosh(\beta s)-\sinh(\beta s).
\]
For each fixed $s\ge0$, the quotient on the left, extended by zero for $s\ge R$, increases to $e^{-\beta s}$ as $R\to\infty$. Since $\frac{\beta v(t\pm R)}{\cosh(\beta R)}>0$, the monotone convergence theorem yields
\begin{equation}\label{eq:green-inequalities}
 \beta v(t)\pm v'(t)\ge\int_0^\infty e^{-\beta s}(Wv^{p-1})(t\pm s)\dd s>0\,.
\end{equation}
In particular, $|v'|\le\beta v$. Integrating $|(\log v)'|\le\beta$ gives
\begin{equation}\label{eq:profile-shift}
 e^{-\beta|s|}v(t)\le v(t+s)\le e^{\beta|s|}v(t)\qquad(s,t\in\R).
\end{equation}

Adding the two inequalities in~\eqref{eq:green-inequalities}, we obtain
\[
 v\ge G_\beta*(Wv^{p-1}),
\]
where $G_q(t)=\frac1{2q}e^{-q|t|}$ is the Green function of $-\partial_t^2+q^2$ on $\R$ for $q>0$. By the lower bound in~\eqref{eq:profile-shift} and Lemma~\ref{lem:hartree-kernel},
\[
 pW(t)=\int_\R K(s)v(t-s)^p\dd s
 \ge v(t)^p\int_\R K(s)e^{-p\beta|s|}\dd s.
\]
Using this estimate at $t-s$ and applying~\eqref{eq:profile-shift} once more, we find
\begin{align*}
 p\,v(t)&\ge\int_\R G_\beta(s)\,pW(t-s)v(t-s)^{p-1}\dd s\\*
 &\ge\frac{v(t)^{2p-1}}{2p\beta^2}\int_\R K(s)e^{-p\beta|s|}\dd s,
\end{align*}
where we used
\[
 \int_\R G_\beta(s)e^{-(2p-1)\beta|s|}\dd s
 =\frac1{2p\beta^2}.
\]
Since $v(t)>0$ and $p>1$, it follows that
\[
 v(t)\le\left(\frac{2p^2\beta^2}{\displaystyle\int_\R K(s)e^{-p\beta|s|}\dd s}\right)^{\frac1{2p-2}}=:M_{n,\alpha}.
\]

Since $v$ is bounded, the boundary term $\frac{\beta v(t\pm R)}{\cosh(\beta R)}$ tends to zero as $R\to\infty$. Passing to the limit in the two identities on $[0,R]$, we obtain
\begin{equation}\label{eq:green-halves}
 \beta v(t)\pm v'(t)=\int_0^\infty e^{-\beta s}(Wv^{p-1})(t\pm s)\dd s\,.
\end{equation}
Adding these identities gives the Green representation for $v$.
\end{proof}

Proposition~\ref{lem:profile-bound} yields the following compactness result, which we shall use below.

\begin{corollary}[Compactness under translations]\label{cor:profile-compactness}
Fix $n$ and $\alpha$. Let $(v_j)$ be a sequence of positive $C^2$ solutions of~\eqref{eq:cyl} on $\R$. For any sequence $(t_j)\subset\R$, there is a subsequence such that
\[
 v_{j_k}(t_{j_k}+\cdot)\longrightarrow w\quad\text{in }C^2_{\mathrm{loc}}(\R),
\]
where $w\ge0$ satisfies
\[
 -w''+\beta^2w=\frac1p(K*w^p)w^{p-1}\quad\text{on }\R.
\]
In particular, if a positive solution $v$ has a limit $\ell$ at $+\infty$ or $-\infty$, then $\ell\in\{0,c_0\}$. Here $c_0$ is the unique positive constant solution introduced just after~\eqref{eq:cyl}.
\end{corollary}
\begin{proof}
By translation invariance, we may take $t_j=0$ for all $j$. Proposition~\ref{lem:profile-bound} and the integrability of $K$ give uniform bounds for $v_j$, $v_j'$ and $W_{v_j}=\frac1p K*v_j^p$, hence also for $v_j''$ by~\eqref{eq:cyl}. By the Arzel\`a--Ascoli theorem and a diagonal argument, we may pass to a subsequence, still indexed by $j$, such that $v_j\to w$ in $C^1_{\mathrm{loc}}(\R)$ with $0\le w\le M_{n,\alpha}$.

For $L>0$,
\[
 \sup_{|t|\le L}\bigl|pW_{v_j}(t)-(K*w^p)(t)\bigr|
 \le\int_\R K(s)\sup_{|t|\le L}\bigl|v_j(t-s)^p-w(t-s)^p\bigr|\dd s
 \longrightarrow0.
\]
Indeed, for fixed $s$, $v_j^p\to w^p$ uniformly on $[-L-s,L-s]$. The integrand is bounded by $M_{n,\alpha}^pK(s)\in L^1(\R)$, so the dominated convergence theorem applies.
By~\eqref{eq:cyl} and the uniform continuity of $z\mapsto z^{p-1}$ on $[0,M_{n,\alpha}]$,
\[
 v_j''=\beta^2v_j-W_{v_j}v_j^{p-1}
 \longrightarrow\beta^2w-\frac1p(K*w^p)w^{p-1}
 \qquad\text{in }C_{\mathrm{loc}}(\R).
\]
Consequently, $v_j\to w$ in $C^2_{\mathrm{loc}}(\R)$ and $w$ solves~\eqref{eq:cyl}.

If $v(t)\to\ell$ as $t\to+\infty$ or $t\to-\infty$, apply the first assertion to $v_j=v$ with $t_j$ tending to the same end of the line. The limit $w\equiv\ell$ solves~\eqref{eq:cyl}, so $p\beta^2\ell=\kappa\ell^{2p-1}$. Hence $\ell=0$ or $\ell=c_0$.
\end{proof}
\endgroup

\subsection{The lower bound and removability of the singularity}

In this subsection, we establish the lower bound for positive solutions with a nonremovable singularity and characterize the removability of the singularity at the origin. To this end, we first show that the energy is conserved and determine its sign.

For a nonnegative solution $v$ of~\eqref{eq:cyl}, define
\begin{equation}\label{eq:sing-energy}
 E(v)=\frac{v'(t)^2-\beta^2v(t)^2}{2}
       +\frac{W(t)v(t)^p}p-\frac{\Pi(t)}{p^2},
\end{equation}
where
\[
 \Pi(t):=\iint_{x<t<y}[-K'(y-x)]v(x)^pv(y)^p\dd x\dd y.
\]

\begin{lemma}\label{lem:physical-energy}
Let $v$ be a positive $C^2$ solution of~\eqref{eq:cyl} on $\R$. Then the energy $E(v)$ in~\eqref{eq:sing-energy} is independent of $t$, and
\[
 E(v)=0\qquad\text{if and only if}\qquad \inf_\R v=0\,.
\]
If \(m=\inf_\R v>0\), then
\[
 E(v)\le-\frac{p-1}{2p}\,\beta^2m^2<0.
\]
Moreover, if a sequence $(v_j)$ of positive solutions of~\eqref{eq:cyl} converges to $w$ in $C^1_{\mathrm{loc}}(\R)$, then $E(v_j)\to E(w)$.
\end{lemma}
\begin{proof}
To compute $\Pi'(t)$, set $s=y-x$ in the definition of $\Pi(t)$. Since $x<t<y$ is equivalent to $s>0$ and $t-s<x<t$, and $\dd x\dd y=\dd x\dd s$, we have
\[
 \Pi(t)=\int_0^\infty[-K'(s)]\int_{t-s}^t v(x)^pv(x+s)^p\dd x\dd s.
\]
For each $s>0$,
\[
 \frac{\dd}{\dd t}\int_{t-s}^t v(x)^p v(x+s)^p\,\dd x
 =v(t)^p\bigl[v(t+s)^p-v(t-s)^p\bigr].
\]
By Proposition~\ref{lem:profile-bound}, $v^p$ and $(v^p)'$ are bounded. Moreover,
\begin{align*}
 \int_{t-s}^t v(x)^p v(x+s)^p\dd x
 &\le s\|v\|_\infty^{2p}\\
\intertext{and}
 v(t)^p\bigl|v(t+s)^p-v(t-s)^p\bigr|
 &\le 2s\|v\|_\infty^p\|(v^p)'\|_\infty .
\end{align*}
In view of~\eqref{eq:kernel-moment}, these estimates show that $\Pi(t)$ is finite and justify differentiation under the integral sign. Integrating by parts in $s$, first on $[a,b]\subset(0,\infty)$ and then letting $a\downarrow0$ and $b\to\infty$, we obtain
\begin{align*}
 \Pi'(t)
 &=v(t)^p\int_0^\infty[-K'(s)]\bigl[v(t+s)^p-v(t-s)^p\bigr]\dd s\\*
 &=-\left.v(t)^pK(s)\bigl[v(t+s)^p-v(t-s)^p\bigr]\right|_{s=0^+}^{s=\infty}\\*
 &\quad+v(t)^p\int_0^\infty K(s)\bigl[(v^p)'(t+s)+(v^p)'(t-s)\bigr]\dd s.
\end{align*}
By Proposition~\ref{lem:profile-bound} and Lemma~\ref{lem:hartree-kernel},
\[
 K(s)\bigl[v(t+s)^p-v(t-s)^p\bigr]
 =\begin{cases}
 O(sK(s))=o(1),&s\downarrow0,\\
 O(K(s))=o(1),&s\to\infty.
 \end{cases}
\]
Hence the boundary term vanishes. Using the evenness of $K$ and~\eqref{eq:cyl}, we can write
\[
 \Pi'(t)=v(t)^p\int_\R K(s)(v^p)'(t-s)\dd s=pv(t)^pW'(t).
\]

Differentiating~\eqref{eq:sing-energy} and using $\Pi'=pv^pW'$ and~\eqref{eq:cyl}, we obtain
\begin{align*}
 \frac{\dd}{\dd t}E(v)
 &=v'(v''-\beta^2v)+\frac{W'v^p+W(v^p)'}p-\frac{\Pi'}{p^2}\\
 &=v'\bigl(v''-\beta^2v+Wv^{p-1}\bigr)
   +\frac{pv^pW'-\Pi'}{p^2}=0 .
\end{align*}

We next prove the continuity of the energy. Suppose that $v_j\to w$ in $C^1_{\mathrm{loc}}(\R)$. Proposition~\ref{lem:profile-bound} gives $v_j\le M_{n,\alpha}$. By Corollary~\ref{cor:profile-compactness} with $t_j=0$ and uniqueness of the limit, $w$ is a nonnegative solution of~\eqref{eq:cyl}. Passing to the limit in~\eqref{eq:profile-shift} gives
\[
 0\le w(t+s)\le e^{\beta|s|}w(t)\qquad(t,s\in\R).
\]
Thus either $w>0$ or $w\equiv0$.

Since the energy is independent of $t$, we may take $t=0$ in~\eqref{eq:sing-energy}. Denote by $(W_{v_j},\Pi_{v_j})$ and $(W_w,\Pi_w)$ the pairs $(W,\Pi)$ corresponding to $v_j$ and $w$, respectively. As in the proof of Corollary~\ref{cor:profile-compactness}, $W_{v_j}(0)\to W_w(0)$. On $x<0<y$, the integrand in $\Pi_{v_j}(0)$ is bounded by $M_{n,\alpha}^{2p}[-K'(y-x)]$. Setting $s=y-x$ and using~\eqref{eq:kernel-moment}, we obtain
\[
 \iint_{x<0<y}[-K'(y-x)]\dd x\dd y=\frac{\kappa}{2}.
\]
We may therefore apply the dominated convergence theorem to obtain
\[
 \Pi_{v_j}(0)\longrightarrow\Pi_w(0).
\]
It follows from~\eqref{eq:sing-energy} that $E(v_j)\to E(w)$.

To determine the sign of $E(v)$, let $m=\inf_\R v$ and choose $t_j$ such that $v(t_j)\to m$. By Corollary~\ref{cor:profile-compactness}, after passing to a subsequence we have
\[
 v(t_j+\cdot)\longrightarrow w\quad\text{in }C^2_{\mathrm{loc}}(\R),
 \qquad w(0)=\min_\R w=m.
\]
By continuity and translation invariance of the energy,
\[
 E(w)=\lim_{j\to\infty}E\bigl(v(t_j+\cdot)\bigr)=E(v).
\]
If $m=0$, then $w(0)=0$ and hence $w\equiv0$. Thus $E(v)=E(w)=0$.

Suppose now that $m>0$. Since $w'(0)=0$ and $w''(0)\ge0$, equation~\eqref{eq:cyl} gives
\[
 W_w(0)m^p=\beta^2m^2-mw''(0)\le\beta^2m^2 .
\]
The lower bound $w\ge m$ implies
\[
 w(x)^pw(y)^p\ge\frac{m^p}{2}\bigl[w(x)^p+w(y)^p\bigr]\qquad(x<0<y).
\]
For $x<0$ and $y>0$, respectively,
\[
 \int_0^\infty[-K'(y-x)]\dd y=K(-x),\qquad
 \int_{-\infty}^0[-K'(y-x)]\dd x=K(y).
\]
Hence, by Tonelli's theorem and the evenness of $K$,
\begin{align*}
 \Pi_w(0)
 &\ge\frac{m^p}{2}\iint_{x<0<y}[-K'(y-x)]\bigl[w(x)^p+w(y)^p\bigr]\dd x\dd y\\
 &=\frac{m^p}{2}\left(\int_{-\infty}^0 K(-x)w(x)^p\dd x+\int_0^\infty K(y)w(y)^p\dd y\right)\\
 &=\frac p2 m^p W_w(0).
\end{align*}
Evaluating~\eqref{eq:sing-energy} for $w$ at $t=0$, we conclude that
\[
 E(v)=E(w)\le -\frac{\beta^2m^2}{2}+\frac{m^pW_w(0)}{2p}
 \le -\frac{p-1}{2p}\,\beta^2m^2<0 .\qedhere
\]
\end{proof}

The upper bound for $E(v)$ in Lemma~\ref{lem:physical-energy} is sharp. Indeed, for $v\equiv c_0$, we have $\Pi=\kappa c_0^{2p}/2$ by~\eqref{eq:kernel-moment}. Since $\kappa c_0^{2p-2}=p\beta^2$, it follows from~\eqref{eq:sing-energy} that
\begin{equation}\label{eq:constant-profile-energy}
 E(c_0)=E_0=-\frac{p-1}{2p}\,\beta^2c_0^2 .
\end{equation}
We now prove the lower bound in Theorem~\ref{thm:sing}.

\begin{proposition}\label{lem:zero-tail}
Let $u\in C^2(\R^n\setminus\{0\})$ be a positive radial solution of~\eqref{eq:hartree} and let $v(t)=e^{\beta t}u(e^t)$. If $\inf_\R v=0$, then there exists a constant $C=C(u)>0$ such that
\[
 v(t)\le Ce^{-\beta|t|}\qquad\text{for all }t\in\R,
\]
and $u$ extends to a positive $C^2$ solution of~\eqref{eq:hartree} in $\R^n$.
\end{proposition}
\begin{proof}
By Lemma~\ref{lem:physical-energy}, $E(v)=0$. We first claim that
\[
 \liminf_{t\to+\infty}v(t)=\liminf_{t\to-\infty}v(t)=0.
\]
Suppose that $\liminf_{t\to+\infty}v(t)>0$. Then there exist $d>0$ and $T>0$ such that $v(t)\ge d$ for $t\ge T$. Take $t_j\to+\infty$. By Corollary~\ref{cor:profile-compactness}, we may pass to a subsequence such that
\[
 v(t_j+\cdot)\longrightarrow w\quad\text{in }C^2_{\mathrm{loc}}(\R).
\]
For each fixed $s\in\R$, we have $t_j+s\ge T$ for all sufficiently large $j$. Thus $w(s)=\lim_{j\to\infty}v(t_j+s)\ge d$. By Lemma~\ref{lem:physical-energy} and the translation invariance of the energy,
\[
 0>E(w)=\lim_{j\to\infty}E\bigl(v(t_j+\cdot)\bigr)=E(v)=0,
\]
a contradiction. The same argument at $-\infty$ proves the claim.

We next estimate the logarithmic derivative of $v$ when $v$ is small. To control $Wv^{p-2}$ even when $p<2$, choose $\theta$ depending only on $n$ and $\alpha$ so that
\[
 \max\{0,2-p\}<\theta<\min\left\{p,\frac{\gamma}{\beta}\right\}.
\]
Such a choice is possible since $p>1$, $\gamma>0$ and $\gamma-\beta(2-p)=2$. By Lemma~\ref{lem:hartree-kernel}, the uniform upper bound in Proposition~\ref{lem:profile-bound} and~\eqref{eq:profile-shift}, we have
\begin{equation}\label{eq:small-potential}
 \begin{aligned}
 W(t)&=\frac1p\int_\R K(s)v(t-s)^p\dd s
       \le\frac{M_{n,\alpha}^{p-\theta}}p\int_\R K(s)v(t-s)^\theta\dd s\\
 &\le\frac{M_{n,\alpha}^{p-\theta}}p\,v(t)^\theta
     \int_\R K(s)e^{\theta\beta|s|}\dd s
     \le C v(t)^\theta .
 \end{aligned}
\end{equation}
Hence, for every positive solution of~\eqref{eq:cyl},
\[
 Wv^{p-2}\le Cv^\delta,\qquad \delta=\theta+p-2>0,
\]
where $C$ and $\delta$ depend only on $n$ and $\alpha$.

By Proposition~\ref{lem:profile-bound}, $|v'|\le\beta v$. Since $E(v)=0$ and $\Pi\ge0$, it follows from~\eqref{eq:sing-energy} that
\[
 0\le\beta^2-\left(\frac{v'}v\right)^2
 =\frac2p Wv^{p-2}-\frac{2\Pi}{p^2v^2}
 \le Cv^\delta.
\]
Choose $0<\varepsilon<v(0)$ so small that $C\varepsilon^\delta\le 3\beta^2/4$. Then
\[
 |v'(t)|\ge\frac{\beta}{2}v(t)>0\qquad\text{whenever }v(t)<\varepsilon.
\]

By the claim, there exists $t_1>0$ with $v(t_1)<\varepsilon$. If $v(t_2)=\varepsilon$ for some $t_2>t_1$, then $v$ attains its minimum on $[0,t_2]$ at some $t_0\in(0,t_2)$, with
\[
 v(t_0)\le v(t_1)<\varepsilon,\qquad v'(t_0)=0,
\]
a contradiction. Thus $v<\varepsilon$ on $[t_1,\infty)$ and $v'$ has a fixed sign there. Since $\liminf_{t\to+\infty}v(t)=0$, we must have $v'<0$ on this interval. Hence
\[
 -\beta\le\frac{v'(t)}{v(t)}\le-\frac{\beta}{2}\qquad(t\ge t_1).
\]
In particular, $v(t)\le Ce^{-\beta t/2}$ for $t\ge t_1$. Using the estimate for $\beta^2-(v'/v)^2$ above, we obtain
\[
 0\le\frac{\dd}{\dd t}\bigl(\log v(t)+\beta t\bigr)
 =\frac{\beta^2-(v'/v)^2}{\beta-v'/v}
 \le Cv^\delta\le Ce^{-\beta\delta t/2}.
\]
Since $\delta>0$, integration from $t_1$ to $t$ gives $v(t)\le Ce^{-\beta t}$ for $t\ge t_1$. As $K$ is even, the same argument applies to $v(-t)$. Enlarging $C$ if necessary, we obtain
\[
 v(t)\le Ce^{-\beta|t|}\qquad(t\in\R).
\]
In terms of $r=e^t$, this gives
\[
 u(r)=r^{-\beta}v(\log r)=
 \begin{cases}
  O(1),&r\to0,\\
  O(r^{2-n}),&r\to\infty.
 \end{cases}
\]

It remains to prove that the singularity is removable. Write $V=V[u]$. Since $u^p$ is bounded near the origin, for $|x|<\rho<1/2$ we have
\[
 \int_{|y|<2\rho}|x-y|^{\alpha-n}u(y)^p\dd y
 \le C\int_{|z|<3\rho}|z|^{\alpha-n}\dd z
 \le C\rho^\alpha.
\]
For $|y|\ge2\rho$, we have $|x-y|\ge |y|/2$. Since $|y|^{\alpha-n}u(y)^p=O(|y|^{-2n})$ at infinity, we may apply dominated convergence on this region as $x\to0$. Letting $\rho\downarrow0$, we conclude that $V$ is finite and continuous at the origin.

Since $Vu^{p-1}$ is bounded near the origin, the radial equation
\[
 (r^{n-1}u_r)'=-r^{n-1}Vu^{p-1}
\]
implies that $r^{n-1}u_r$ has a finite limit as $r\downarrow0$. As $u$ is bounded and $n\ge3$, this limit must be zero. Hence
\[
 u_r(r)=-r^{1-n}\int_0^r s^{n-1}V(s)u(s)^{p-1}\dd s<0,
 \qquad u_r(r)=O(r)\quad\text{as }r\to0 .
\]
Setting $u(0)=\lim_{r\to0}u(r)>0$ gives a $C^1$ extension with $\nabla u(0)=0$. By continuity of $Vu^{p-1}$,
\[
 \frac{u_r(r)}r=-\int_0^1 a^{n-1}V(ra)u(ra)^{p-1}\dd a
 \longrightarrow-\frac{V(0)u(0)^{p-1}}n .
\]
Since $\nabla u(x)=\frac{u_r(r)}r x$ for $x\ne0$, this limit shows that $\nabla u$ is differentiable at the origin. Here $I_n$ denotes the identity matrix and $x\otimes x=(x_i x_j)_{1\le i,j\le n}$. By the radial equation,
\begin{align*}
 D^2u(x)&=\frac{u_r(r)}r I_n
 -\left(V(r)u(r)^{p-1}+n\frac{u_r(r)}r\right)\frac{x\otimes x}{r^2}\\
 &\longrightarrow -\frac{V(0)u(0)^{p-1}}n I_n=D^2u(0)
 \qquad\text{as }x\to0.
\end{align*}
Thus $u$ extends to a positive $C^2$ solution of~\eqref{eq:hartree} in $\R^n$.
\end{proof}

\begin{proof}[Proof of Theorem~\ref{thm:sing}]
Suppose that the singularity at the origin is nonremovable. By Proposition~\ref{prop:sing-symmetry}, $u$ is radial about the origin and $u_r(r)<0$ for $r>0$. Proposition~\ref{lem:zero-tail} then implies that $m_u=\inf_\R v>0$. Combining this with Proposition~\ref{lem:profile-bound}, we obtain~\eqref{eq:intro-bound}, namely
\[
 m_u\le |x|^\beta u(x)\le M_{n,\alpha}\qquad(x\ne0).
\]
If the singularity is removable, the continuity of $u$ at the origin gives $|x|^\beta u(x)\to0$ as $x\to0$. This proves the removability criterion.

In the nonremovable case, $m_u\le v\le M_{n,\alpha}$ and~\eqref{eq:cyl} also yield
\[
 \frac{\kappa m_u^p}{p}\le |x|^\gamma V[u](x)
 \le\frac{\kappa M_{n,\alpha}^p}{p}\qquad(x\ne0).
\]
\end{proof}

\section{Existence of Fowler solutions}\label{sec:existence}

We prove Theorem~\ref{thm:exist}\textup{(i)} and the sufficiency of $T>T_*$ in \textup{(ii)}. We seek even solutions of~\eqref{eq:cyl} with a minimum at zero and positive derivative on the first half-period. We first compute the Leray--Schauder degree for minima close to $c_0$ and then vary the minimum. To prescribe the least period we restrict the same homotopy to frequencies above the desired frequency.

\subsection{Monotonicity of the periodized kernel}\label{sec:period-kernel}

Fix $T>0$ and write $I_T=(-T/2,T/2)$.
For a \(T\)-periodic profile, we split the convolution in \eqref{eq:cyl}
over the translates of \(I_T\) to obtain
\[
 K^{\mathrm{per}}_T(t)=\sum_{j\in\mathbb Z}K(t+jT),\qquad
 W(t)=\frac1p\int_{I_T}K^{\mathrm{per}}_T(t-s)v(s)^p\dd s.
\]
By Tonelli's theorem, \(\int_{I_T}K^{\mathrm{per}}_T=\int_{\mathbb R}K=\kappa\). Only the almost everywhere values of \(K^{\mathrm{per}}_T\) enter the convolution, even when \(K^{\mathrm{per}}_T(0)=+\infty\).
For related symmetry results for periodic integro-differential equations, see~\cite{CCM}.

We use the product formula for $\widehat K$ to prove the monotonicity of $K_T^{\mathrm{per}}$. The Fourier transform of $K$ also determines the frequency of small oscillations about $c_0$ and enters the proof of the period bound in Section~\ref{sec:period-sharp}. By the evenness of $K$,
\begin{equation}\label{eq:trig-modes}
 K*\cos(\xi\,\cdot)=\widehat K(\xi)\cos(\xi\,\cdot),\qquad
 K*\sin(\xi\,\cdot)=\widehat K(\xi)\sin(\xi\,\cdot).
\end{equation}
Linearizing \(-v''+\beta^2v-Wv^{p-1}\) at \(c_0\) in the direction of \(\cos(\xi t)\), we obtain
\[
 \lambda(\xi)\cos(\xi t),
\]
where
\begin{equation}\label{eq:period-root}
 \lambda(\xi)=\xi^2+(2-p)\beta^2-c_0^{2p-2}\widehat K(\xi).
\end{equation}
Indeed, the variation of \(W\) along \(\cos(\xi t)\) is \(c_0^{p-1}\widehat K(\xi)\cos(\xi t)\), and \(\kappa c_0^{2p-2}=p\beta^2\).

\begin{lemma}\label{lem:frequency}
The function \(\lambda\) defined in~\eqref{eq:period-root} satisfies \(\lambda'(\xi)>0\) for \(\xi>0\) and has a unique positive zero \(\omega_0\).
\end{lemma}
\begin{proof}
To compute \(\widehat K\) we use logarithmic polar coordinates as in Section~\ref{sec:radial-profile}. For \(\alpha<\operatorname{Re}\sigma<n\),
\[
 \int_{\R^n}|e_1-y|^{\alpha-n}|y|^{-\sigma}\dd y
 =\int_\R K(s)e^{((n+\alpha)/2-\sigma)s}\dd s .
\]
At \(\sigma=(n+\alpha)/2+i\xi\) the right-hand side is \(\widehat K(\xi)\).
Write both powers on the left as gamma integrals with parameters
\(s,q>0\). The restrictions on \(\operatorname{Re}\sigma\) ensure
absolute convergence. After completing the square in
\(s|y-e_1|^2+q|y|^2\), we evaluate the Gaussian integral in \(y\) as
\(\pi^{n/2}(s+q)^{-n/2}e^{-sq/(s+q)}\).
With \(R=s+q\), \(\vartheta=s/R\), the remaining integral, apart from
\(\pi^{n/2}/(\Gamma(\gamma)\Gamma(\sigma/2))\), is
\begin{align*}
 &\int_0^1\vartheta^{\gamma-1}(1-\vartheta)^{\sigma/2-1}
 \int_0^\infty R^{(\sigma-\alpha)/2-1}
              e^{-R\vartheta(1-\vartheta)}\dd R\dd\vartheta\\
 &\qquad=\Gamma((\sigma-\alpha)/2)\int_0^1
 \vartheta^{(n-\sigma)/2-1}(1-\vartheta)^{\alpha/2-1}\dd\vartheta .
\end{align*}
The beta integral yields
\[
 \int_{\R^n}|e_1-y|^{\alpha-n}|y|^{-\sigma}\dd y
 =
 \frac{\pi^{n/2}\Gamma(\alpha/2)
       \Gamma((n-\sigma)/2)\Gamma((\sigma-\alpha)/2)}
      {\Gamma(\gamma)\Gamma(\sigma/2)\Gamma((n+\alpha-\sigma)/2)} .
\]
For $\xi\in\R$, substitution of $\sigma=(n+\alpha)/2+i\xi$ gives
\begin{equation}\label{eq:multiplier}
 \widehat K_\alpha(\xi)
 =\frac{\pi^{n/2}\Gamma(\alpha/2)}{\Gamma(\gamma)}
   \frac{|\Gamma((\gamma+i\xi)/2)|^2}{|\Gamma((\gamma+\alpha+i\xi)/2)|^2}>0.
\end{equation}
For $j\ge0$ put $q_j=\gamma+2j$.
By Euler's product for the gamma function,
\begin{equation}\label{eq:kernel-product}
 \frac{\widehat K_\alpha(\xi)}{\kappa}
 =\prod_{j=0}^{\infty}\frac{1+\xi^2/(q_j+\alpha)^2}{1+\xi^2/q_j^2}.
\end{equation}
The series of logarithmic derivatives converges locally uniformly, so
\[
 \frac{\widehat K'(\xi)}{\widehat K(\xi)}
 =2\xi\sum_{j=0}^{\infty}
   \left(\frac1{(q_j+\alpha)^2+\xi^2}-\frac1{q_j^2+\xi^2}\right)<0
 \qquad(\xi>0),
\]
since $q_j+\alpha>q_j>0$. Thus
\(\lambda'(\xi)=2\xi-c_0^{2p-2}\widehat K'(\xi)>0\) for \(\xi>0\).
As \(\widehat K(0)=\kappa\) and \(|\widehat K(\xi)|\le\kappa\),
\(\lambda(0)=2(1-p)\beta^2<0\) and \(\lambda(\xi)\to\infty\)
as \(\xi\to\infty\). Hence \(\omega_0\) exists and is unique.
\end{proof}

On \((0,T/2)\) the summands \(K(t+jT)\) with \(j<0\) are increasing. To prove that the sum over all integers is strictly decreasing, we use~\eqref{eq:kernel-product} to express \(K^{\mathrm{per}}_T\) as a positive average of heat kernels on the circle.

\begin{lemma}\label{lem:period-decrease}
For every \(T>0\), the kernel \(K^{\mathrm{per}}_T\) is strictly decreasing on \((0,T/2]\).
\end{lemma}
\begin{proof}
Put $\pi_j=q_j^2/(q_j+\alpha)^2$ in~\eqref{eq:kernel-product}.
Each factor equals \(\pi_j+(1-\pi_j)q_j^2/(q_j^2+\xi^2)\), the Laplace
transform at \(\xi^2\) of a nonnegative random variable \(X_j\) with law
\(\pi_j\delta_0+(1-\pi_j)\operatorname{Exp}(q_j^2)\), where
\(\operatorname{Exp}(q_j^2)\) has rate \(q_j^2\).
Choose the \(X_j\) independent. The sum \(\sum_j X_j\) is finite and positive almost
surely, since
\[
 \sum_j\mathbb E X_j=\sum_j(q_j^{-2}-(q_j+\alpha)^{-2})<\infty,\qquad
 \mathbb P\Big(\sum_j X_j=0\Big)=\prod_j \pi_j=0 ,
\]
where we used \(q_j^{-2}-(q_j+\alpha)^{-2}=O(j^{-3})\) and
$\log \pi_j=-\alpha/j+O(j^{-2})$ as \(j\to\infty\).
Let \(\nu\) be the law of this sum on \((0,\infty)\). By independence
and bounded convergence in \eqref{eq:kernel-product},
\[
 \widehat K_\alpha(\xi)=\kappa\int_0^\infty e^{-s\xi^2}\dd\nu(s).
\]
The Gaussian of variance \(2s\) has Fourier transform \(e^{-s\xi^2}\).
Its \(\nu\)-average belongs to \(L^1(\R)\) by Tonelli's theorem and is
continuous off zero since \(\sup_{s>0}s^{-1/2}e^{-d^2/(4s)}<\infty\)
for \(d>0\). Uniqueness of the Fourier transform identifies this average
with \(K_\alpha/\kappa\) off zero. Periodizing, we obtain for \(t\notin T\Z\)
\[
 H_{s,T}(t)=\sum_{\ell\in\Z}
       \frac{\exp(-(t+\ell T)^2/(4s))}{\sqrt{4\pi s}},\qquad
 K^{\mathrm{per}}_T(t)=\kappa\int_0^\infty H_{s,T}(t)\dd\nu(s).
\]
For \(q=\exp(-4\pi^2s/T^2)\), Poisson summation and the Jacobi product
\cite[(20.5.3)]{DLMF} yield
\[
 TH_{s,T}(t)=\prod_{j=1}^{\infty}(1-q^{2j})
 \bigl(1+2q^{2j-1}\cos(2\pi t/T)+q^{4j-2}\bigr).
\]
For \(0<t_1<t_2\le T/2\), each factor involving the cosine is positive
and decreasing. Thus \(H_{s,T}(t_1)/H_{s,T}(t_2)\) is at least the
ratio of the first such factors, which exceeds one.
Integrating the strict inequality against \(\nu\), we obtain \(K^{\mathrm{per}}_T(t_1)>K^{\mathrm{per}}_T(t_2)\).
\end{proof}

The derivative of an even profile is odd. We now use the monotonicity of the periodized kernel to obtain a positive integral kernel for the equation satisfied by this derivative on a half-period.

\begin{corollary}[Strict monotonicity]\label{cor:strict-half}
Let \(T>0\), and let \(v\) be a positive nonconstant even
\(T\)-periodic solution of \eqref{eq:cyl}.
If \(v'\ge0\) on \((0,T/2)\), then
\[
 v'(t)>0\quad(0<t<T/2),\qquad v''(0)>0,\quad v''(T/2)<0.
\]
Moreover, \(T\) is the least positive period of \(v\), with exactly one
minimum and one maximum per least period.
\end{corollary}
\begin{proof}
Put $L=T/2$, $h=v'$, $b=v^{p-1}$ and $S=(p-1)Wv^{p-2}$. For an odd $T$-periodic function the kernel of convolution with $K$ on $(0,L)$ is
\begin{equation*}
 K_-(t,s)=K^{\mathrm{per}}_T(t-s)-K^{\mathrm{per}}_T(t+s).
\end{equation*}
Since \(v\) is positive and periodic, it has a positive minimum. If \(v\in C^k\), we may differentiate \(K*v^p\) up to \(k\) times by placing the derivatives on \(v^p\), whose derivatives are bounded, and using \(K\in L^1(\R)\). Equation~\eqref{eq:cyl} then gives \(v\in C^{k+2}\). In particular, differentiating the equation and using the oddness of \(bh\), we obtain on \((0,L)\)
\begin{align}
 -h''+\beta^2h
 &=S h+b\int_0^L K_-(t,s)b(s)h(s)\dd s .
 \label{eq:half-jacobi}
\end{align}
For \(0<t,s<L\), \(t-s\) is strictly closer to \(T\Z\) than \(t+s\).
By Lemma~\ref{lem:period-decrease}, the difference kernel is positive off the diagonal. Its possible
singularity on the diagonal is integrable. Since \(h\ge0\) and \(h\not\equiv0\),
the right-hand side \(R(t)\) is strictly positive on \((0,L)\).
As \(h(0)=h(L)=0\), the Dirichlet Green formula reads
\[
 h(t)=\int_0^L
 \frac{\sinh(\beta\min(t,s))\sinh(\beta(L-\max(t,s)))}
      {\beta\sinh(\beta L)}R(s)\dd s>0 .
\]
At the endpoints the derivatives are
\[
 h'(0)=\int_0^L\frac{\sinh(\beta(L-s))}{\sinh(\beta L)}R(s)\dd s>0,
 \qquad
 h'(L)=-\int_0^L\frac{\sinh(\beta s)}{\sinh(\beta L)}R(s)\dd s<0.
\]
Evenness and periodicity imply that \(v\) is strictly decreasing on \((T/2,T)\).
Its minima occur precisely at \(T\Z\) and its maxima at \(T/2+T\Z\).
Every period \(P\) satisfies \(v(P)=v(0)\), so the least positive
period is \(T\).
\end{proof}

\subsection{Period bounds and local bifurcation}\label{sec:period-bounds}

We seek even profiles with \(v(0)=c\) and \(v'\ge0\) on \((0,T/2)\).
To continue the Leray--Schauder degree from minima near \(c_0\), we need
period bounds on compact subintervals of \((0,c_0)\).
The next lemma excludes the monotone limits that would arise if the periods were unbounded. For the analogous comparison with the constant profile in the fractional Yamabe problem, see Cruz-Bl\'azquez, DelaTorre and Ruiz~\cite[Theorem~1.1]{CDR}.

\begin{lemma}\label{lem:constant-order}
Let \(v\) be a bounded positive solution of \eqref{eq:cyl} on \(\R\).
If \(v\le c_0\) on \(\R\) or \(v\ge c_0\) on \(\R\), then \(v\equiv c_0\).
\end{lemma}
\begin{proof}
Write \(z=v/c_0\), \(P=K/\kappa\). Then
\[
 z-\beta^{-2}z''=z^{p-1}(P*z^p).
\]
Take a nonnegative $\chi\in C_c^\infty(\R)$ equal to one near zero and set $\chi_R(t)=\chi(t/R)$. By evenness of $P$ and Taylor's formula,
\begin{align*}
 P*\chi_R(t)-\chi_R(t)
 &=\frac12\int_\R P(s)\big(\chi_R(t+s)+\chi_R(t-s)-2\chi_R(t)\big)\dd s\,,\\
 \|P*\chi_R-\chi_R\|_1
 &\le \frac12\|\chi_R''\|_1\int_\R s^2P(s)\dd s=O(R^{-1})\,.
\end{align*}
Here $\|\chi_R''\|_1=R^{-1}\|\chi''\|_1$.

If $z\le1$, then $z^{p-1}\le1$. Testing the equation against $\chi_R$ and using the evenness of $P$, we obtain
\begin{align*}
 \int_\R\chi_R(z-z^p)\dd t
 &=\beta^{-2}\int_\R z\chi_R''\dd t
   +\int_\R\chi_R\big(z^{p-1}(P*z^p)-z^p\big)\dd t\\
 &\le\beta^{-2}\int_\R z\chi_R''\dd t
   +\int_\R z^p(P*\chi_R-\chi_R)\dd t\,.
\end{align*}
If $z\ge1$, the inequality is reversed and $z-z^p\le0$. In either case,
\begin{equation*}
 \int_\R\chi_R|z-z^p|\dd t
 \le\beta^{-2}\|z\|_\infty\|\chi_R''\|_1
  +\|z\|_\infty^p\|P*\chi_R-\chi_R\|_1=O(R^{-1})\,.
\end{equation*}
Letting \(R\to\infty\), we obtain \(z=z^p\) on every compact interval.
Thus \(z=1\) since \(z>0\) and \(p>1\).
\end{proof}

For a nonconstant even $T$-periodic solution with $v'\ge0$ on $(0,T/2)$, put $c=v(0)$. Lemma~\ref{lem:constant-order} and~\eqref{eq:profile-shift} give
\begin{equation}\label{eq:period-lower}
 c_0<\max_\R v=v(T/2)\le c e^{\beta T/2},
 \qquad T>\frac2\beta\log\frac{c_0}{c}.
\end{equation}
We next show that the periods are bounded above when $c$ stays in a compact subinterval of $(0,c_0)$.

\begin{lemma}\label{lem:neck-compact}
Let \(I=[c_-,c_+]\subset(0,c_0)\). For each positive even \(T\)-periodic
solution \(v\) of \eqref{eq:cyl} with \(v(0)\in I\) and \(v'\ge0\) on
\((0,T/2)\), put \(\omega=2\pi/T\) and \(w(x)=v(x/\omega)\).
The set of all such pairs \((w,\omega)\) is compact in
\(C^2(\R/2\pi\mathbb Z)\times(0,\infty)\).
\end{lemma}
\begin{proof}
Let $v_j$ be such profiles with periods $T_j$. Put $\omega_j=2\pi/T_j$ and $w_j(x)=v_j(x/\omega_j)$. By~\eqref{eq:period-lower},
\begin{equation*}
 T_j>\frac2\beta\log\frac{c_0}{c_+}>0 .
\end{equation*}

If \(T_j\to\infty\), Corollary~\ref{cor:profile-compactness} provides
a subsequence converging in \(C^2_{\mathrm{loc}}(\R)\) to a bounded even
solution \(v_*\) with \(v_*(0)\in I\). The inequalities \(v_j'\ge0\) on
\((0,T_j/2)\) imply that \(v_*\) is nondecreasing on \((0,\infty)\).
The limit of $v_*$ at $+\infty$ is positive and therefore equals $c_0$ by Corollary~\ref{cor:profile-compactness}. By evenness $v_*\le c_0$ on $\R$. Lemma~\ref{lem:constant-order} forces $v_*\equiv c_0$, contrary to $v_*(0)\in I$.

The frequencies therefore stay in a compact subinterval of \((0,\infty)\).
After passing to a subsequence, \(\omega_j\to\omega>0\) and,
by Corollary~\ref{cor:profile-compactness}, \(v_j\to v\) in
\(C^2_{\mathrm{loc}}(\R)\) for a solution \(v\) of \eqref{eq:cyl}.
The arguments \(x/\omega_j\) stay in a fixed compact interval for \(|x|\le\pi\),
so \(w_j\to w=v(\cdot/\omega)\) in \(C^2(\R/2\pi\mathbb Z)\).
The limit is even, nondecreasing on \([0,\pi]\), and nonconstant since
\(w(0)\in I\). The strict derivative inequalities for \(w\) follow from Corollary~\ref{cor:strict-half} applied to \(v\).
\end{proof}

To compute the degree at a minimum close to \(c_0\), we need exactly one solution in the class under consideration and an invertible derivative at that solution. Local bifurcation alone would still allow other solutions with frequencies far from \(\omega_0\). We first exclude this possibility. Writing \(v(t)=w(\omega t)\) with \(w\) even and \(2\pi\)-periodic, set
\[
 \mathcal{K}_\omega f(x)=\int_\R K(s)f(x-\omega s)\dd s,\qquad
 \mathcal{R}(w,\omega)=-\omega^2w''+\beta^2w
              -p^{-1}w^{p-1}\mathcal{K}_\omega(w^p).
\]
Then~\eqref{eq:cyl} is equivalent to $\mathcal R(w,\omega)=0$.

\begin{lemma}\label{lem:anchor}
For every \(c\in(0,c_0)\) sufficiently close to \(c_0\), there is exactly one pair \((w,\omega)\) with \(\omega>0\) and \(w\in C^2_{\mathrm{even}}(\R/2\pi\Z)\) satisfying
\[
 \mathcal{R}(w,\omega)=0,\qquad w(0)=c,\qquad w'>0\quad\text{on }(0,\pi).
\]
As \(c\uparrow c_0\), this pair converges to \((c_0,\omega_0)\) in \(C^2(\R/2\pi\Z)\times\R\). At each such pair the derivative of
\((w,\omega)\mapsto(\mathcal{R}(w,\omega),w(0))\)
is an isomorphism from \(C^2_{\mathrm{even}}\times\R\) onto \(C^0_{\mathrm{even}}\times\R\).
\end{lemma}
\begin{proof}
Consider any sequence of profiles \(v_j(t)=w_j(\omega_j t)\) as in the statement with \(c_j=v_j(0)\uparrow c_0\). If \(\|v_j-c_0\|_\infty\) did not tend to zero,
the maxima along a subsequence would stay a fixed distance above \(c_0\).
Translating these maxima to zero and applying
Corollary~\ref{cor:profile-compactness}, we would obtain a limit
\(v_*\ge c_0\) with \(v_*(0)>c_0\), contrary to Lemma~\ref{lem:constant-order}.

It remains to locate the frequencies. For each $j$ put $T_j=2\pi/\omega_j$, $L_j=T_j/2$ and $W_j=K*v_j^p/p$. Suppressing $j$ for the moment, write
\[
 h=v',\qquad b=v^{p-1},\qquad S=(p-1)Wv^{p-2}.
\]
Let $s_\omega(t)=\sin(\omega t)$. Since $h>0$ on $(0,L)$, we have
\[
 D:=\int_0^L s_\omega(t)h(t)\dd t>0.
\]
We test~\eqref{eq:half-jacobi} against $s_\omega$. As $s_\omega$ and $h$ vanish at both endpoints, integration by parts gives
\[
 (\omega^2+\beta^2)D
 =\int_0^L s_\omega(t) S(t) h(t)\dd t+
 \int_0^L\int_0^L s_\omega(t)b(t)K_-(t,s)b(s)h(s)\dd s\dd t .
\]
Recall that $K_-(t,s)=K^{\mathrm{per}}_T(t-s)-K^{\mathrm{per}}_T(t+s)$. Since $s_\omega$ is odd,~\eqref{eq:trig-modes} gives
\begin{equation*}
 \int_0^L K_-(t,s)s_\omega(t)\dd t=\widehat K(\omega)s_\omega(s).
\end{equation*}
Fubini's theorem applies since $K^{\mathrm{per}}_T$ is integrable and the other factors are bounded.
Using \(K_->0\) and \(h>0\) in the interior, we divide by \(D\) to obtain
\[
 \min S+(\min b)^2\widehat K(\omega)
 \le \omega^2+\beta^2
 \le \max S+(\max b)^2\widehat K(\omega).
\]
From \(\|v_j-c_0\|_\infty\to0\) and
\(\|W_j-\kappa c_0^p/p\|_\infty\le(\kappa/p)\|v_j^p-c_0^p\|_\infty\)
we deduce that \(S_j\to(p-1)\beta^2\) and \(b_j\to c_0^{p-1}\) uniformly.
The preceding bounds and \(0<\widehat K\le\kappa\) imply
\(\lambda(\omega_j)\to0\). As \(\lambda\) is strictly increasing
with unique positive zero \(\omega_0\), it follows that
\(\omega_j\to\omega_0\). In particular,
\[
 \|w_j''\|_\infty
 =\omega_j^{-2}\|\beta^2v_j-W_jv_j^{p-1}\|_\infty\longrightarrow0 .
\]
Together with \(w_j'(0)=0\), this proves \(w_j\to c_0\) in \(C^2\).

All the solutions under consideration therefore lie near $(c_0,\omega_0)$ when their minima are close to $c_0$. We next construct the local branch.

On the open set of positive \(w\) and \(\omega>0\), the map \(\mathcal{R}:C^2_{\mathrm{even}}\times(0,\infty)\to C^0_{\mathrm{even}}\) is \(C^2\). In fact, for \(f\in C^2(\R/2\pi\Z)\) and \(j=0,1,2\),
\[
 \partial_\omega^j\mathcal{K}_\omega f(x)
 =\int_\R (-s)^j K(s)f^{(j)}(x-\omega s)\dd s .
\]
Since $s^2K(s)\in L^1(\R)$ and the derivatives of $f$ are uniformly continuous, we may differentiate in the uniform norm. For $z=\omega s$ the preceding formula becomes
\begin{equation*}
 k_{j,\omega}(z)=\frac1\omega\left(-\frac z\omega\right)^j K(z/\omega),\qquad
 \partial_\omega^j\mathcal K_\omega f(x)
 =\int_\R k_{j,\omega}(z)f^{(j)}(x-z)\dd z .
\end{equation*}
Continuity of dilations in $L^1$ gives $\|k_{j,\omega}-k_{j,\omega'}\|_1\to0$ as $\omega'\to\omega$. Thus the operators depend continuously on $\omega$ in the norm from $C^2$ to $C^0$. The assertion follows from smoothness of the power maps on positive functions.

At \(w=c_0\), the linearization in \(w\) is a compact perturbation of
an isomorphism from \(C^2_{\mathrm{even}}\) to \(C^0_{\mathrm{even}}\) and acts
on \(\cos(kx)\) by \(\lambda(k\omega)\), \(k=0,1,\ldots\).
It follows from Lemma~\ref{lem:frequency} that
\[
 \ker D_w\mathcal R(c_0,\omega_0)=\operatorname{span}\{\cos x\}.
\]
Symmetry and the Fredholm alternative identify the range as the orthogonal
complement of \(\cos x\) under the \(L^2\) pairing.

We use the simple eigenvalue bifurcation argument of Crandall and Rabinowitz~\cite{CR}, keeping track of the value at zero. Write \(w=c_0+a\cos x+y\), \(y\perp\cos x\).
Let $P$ be the $L^2$-orthogonal projection onto $\cos x$. The derivative in $y$ of $(I-P)\mathcal{R}$ is an isomorphism between the complementary spaces at $(c_0,\omega_0)$. The implicit function theorem yields a unique $C^2$ map $y=y(a,\omega)$ with $y(0,\omega)=0$. Differentiating the projected equation at $a=0$, we find
\begin{equation*}
 (I-P)D_w\mathcal{R}(c_0,\omega)\partial_a y(0,\omega)
 =-(I-P)\lambda(\omega)\cos x=0\,.
\end{equation*}
Thus $\partial_a y(0,\omega)=0$ for $\omega$ near $\omega_0$.

Write
\begin{equation*}
 P\mathcal{R}(c_0+a\cos x+y(a,\omega),\omega)=F(a,\omega)\cos x\,.
\end{equation*}
Since $F(0,\omega)=0$ and $F_a(0,\omega)=\lambda(\omega)$, we have
\begin{equation*}
 g(a,\omega)=\int_0^1 F_a(sa,\omega)\dd s,\qquad
 F(a,\omega)=a g(a,\omega).
\end{equation*}
In particular, $g$ is $C^1$ and $g(0,\omega)=\lambda(\omega)$.
Since \(\partial_\omega g(0,\omega_0)=\lambda'(\omega_0)>0\),
the nonconstant solutions form a unique local branch \(\omega=\omega(a)\).

Along this branch \(\|y\|_{C^2}=O(a^2)\). By evenness and periodicity,
\(y'(0)=y'(\pi)=0\), so
\[
 |y'(x)|\le C a^2\min(x,\pi-x)\le(\pi/2)Ca^2\sin x
 \qquad (0\le x\le\pi).
\]
Thus \(w'=-a\sin x+y'>0\) on \((0,\pi)\) for small \(a<0\).
Since \(w(0)=c_0+a+O(a^2)\) with derivative tending to \(1\), each
nearby \(c<c_0\) determines a unique \(a<0\). The convergence proved
above places every such profile on this branch.

It remains to check invertibility with the minimum prescribed. Put $N(a,\omega)=c_0+a+y(a,\omega)(0)$. After solving the projected equation, the two remaining equations are $ag(a,\omega)=0$ and $N(a,\omega)=c$.
Using \(\omega'(a)=-g_a/g_\omega\) along \(g=0\), we compute
\[
 \det\frac{\partial(ag,N-c)}{\partial(a,\omega)}
   =a(g_aN_\omega-g_\omega N_a)
   =-a\,g_\omega\,\frac{d}{da}N(a,\omega(a)).
\]
This determinant is nonzero since \(a<0\), \(g_\omega\to\lambda'(\omega_0)>0\)
and $dN(a,\omega(a))/da\to1$. Since the derivative in $y$ of the projected equation remains invertible, elimination of the $y$-variation proves that the augmented derivative is an isomorphism.
\end{proof}

\subsection{Prescribing the minimum or the least period}\label{sec:prescribing}

\begin{proof}[Proof of the existence assertions in Theorem~\ref{thm:exist}]
Fix a minimum $c_*\in(0,c_0)$ for part~\textup{(i)} and a period $L>T_*$ for part~\textup{(ii)}. Write $\omega_L=2\pi/L<\omega_0$. We choose the endpoints of the homotopy so that the frequencies at the two endpoints lie on opposite sides of $\omega_L$. By Lemma~\ref{lem:anchor} we may take $c_+\in(c_*,c_0)$ so close to $c_0$ that the unique profile in that lemma has frequency greater than $\omega_L$. In view of~\eqref{eq:period-lower}, take
\[
 0<c_-<\min\{c_*,c_0 e^{-\beta L/2}\}.
\]

By the periodic Green formula $A_\omega=-\omega^2\partial_x^2+\beta^2:C^2_{\mathrm{even}}\to C^0_{\mathrm{even}}$ is an isomorphism for $\omega>0$, with inverse depending smoothly on $\omega$. On $X=C^2_{\mathrm{even}}(\R/2\pi\Z)\times\R$, for $w>0$, $\omega>0$ and $c\in[c_-,c_+]$, define
\begin{equation*}
 H_c(w,\omega)=
 \left(A_\omega^{-1}[p^{-1}w^{p-1}\mathcal K_\omega(w^p)],\,\omega-w(0)+c\right).
\end{equation*}
The second component imposes the value at zero while leaving the frequency free. Indeed,
\begin{equation}\label{eq:degree-map}
 (I-H_c)(w,\omega)
 =\big(A_\omega^{-1}\mathcal R(w,\omega),\,w(0)-c\big).
\end{equation}
Thus the fixed points are precisely the solutions of $\mathcal R(w,\omega)=0$ with $w(0)=c$.
On bounded sets where \(w\) and \(\omega\) are bounded away from zero,
\(f=p^{-1}w^{p-1}\mathcal{K}_\omega(w^p)\) is bounded in \(C^2\) since
we may differentiate the density and \(\|K\|_1=\kappa\).
The operator $A_\omega^{-1}$ defining $z=A_\omega^{-1}f$
commutes with differentiation on the full periodic space and has a positive Green kernel of mass
\(\beta^{-2}\). Hence
\[
 \|z\|_{C^2}\le\beta^{-2}\|f\|_{C^2},\qquad
 \|z''\|_{C^2}\le\omega^{-2}
       \bigl(\beta^2\|z\|_{C^2}+\|f\|_{C^2}\bigr).
\]
The first component is bounded in \(C^4\), which embeds compactly into \(C^2\), and the second is bounded in \(\R\). Continuity in \(\omega\) follows from the \(L^1\) continuity of dilations of \(K\) and the resolvent identity. Hence \(H_c\) is a compact homotopy on these sets.

By Lemma~\ref{lem:neck-compact} we can choose \(R>0\) and \(0<\omega_-<\omega_L<\omega_+\) so that \(\|w\|_{C^2}<R\) and \(\omega_-<\omega<\omega_+\) for every pair in that lemma with \(I=[c_-,c_+]\). Let \(\Omega\subset X\) consist of pairs satisfying these bounds and
\[
 \min w>c_-/2,\qquad
 w'>0\ \text{on }(0,\pi),\qquad w''(0)>0,\quad w''(\pi)<0.
\]
This bounded set is open. Indeed, the signs of \(w''\) persist near
the endpoints under small \(C^2\) perturbations, and evenness and
periodicity ensure \(w'(0)=w'(\pi)=0\). On the remaining compact
subinterval, \(w'\) has a positive minimum.

Every fixed point in \(\bar\Omega\) satisfies \(w'\ge0\) on \((0,\pi)\)
and \(\min w=w(0)=c\ge c_-\). Since \(c<c_0\), the profile is nonconstant.
Applying Corollary~\ref{cor:strict-half} to \(v(t)=w(\omega t)\) shows that the derivative inequalities are strict. Lemma~\ref{lem:neck-compact} and the choice of \(R,\omega_-,\omega_+\) exclude equality in the norm and frequency bounds. This rules out fixed points on \(\partial\Omega\) for every \(c\in[c_-,c_+]\).

For $c=c_+$, Lemma~\ref{lem:anchor} gives a unique fixed point in $\Omega$. Since $\mathcal R=0$ there, differentiating~\eqref{eq:degree-map} gives the augmented derivative of Lemma~\ref{lem:anchor} followed by $\operatorname{diag}(A_\omega^{-1},1)$. Both are isomorphisms, so the local Leray--Schauder degree is $+1$ or $-1$. By excision and homotopy invariance,
\[
 \deg(I-H_c,\Omega,0)=\deg(I-H_{c_+},\Omega,0)\ne0
 \quad(c_-\le c\le c_+).
\]
At \(c=c_*\) a fixed point yields the profile \(v(t)=w(\omega t)\) with minimum \(c_*\), proving~\textup{(i)}.

To prescribe \(L\), restrict the same homotopy to
\[
 \Omega_L=\{(w,\omega)\in\Omega:\omega>\omega_L\}.
\]
The unique fixed point at $c_+$ lies in $\Omega_L$, so the degree there is nonzero. At $c_-$, any fixed point in $\overline\Omega$ gives a profile of period $T=2\pi/\omega$. By~\eqref{eq:period-lower} and the choice of $c_-$ we have $T>L$, hence $\omega<\omega_L$. The degree on $\Omega_L$ at $c_-$ is therefore zero. If no fixed point in $\Omega$ had frequency $\omega_L$ during the homotopy, there would be no fixed point on $\partial\Omega_L$, since
\[
 \partial\Omega_L\subset\partial\Omega\cup\{(w,\omega)\in\Omega:\omega=\omega_L\}.
\]
Homotopy invariance would then contradict the two endpoint degrees. Consequently a fixed point with \(\omega=\omega_L\) exists. In both parts, evenness and strict increase on \(0<t<\pi/\omega\) imply that \(2\pi/\omega\) is the least period by Corollary~\ref{cor:strict-half}. In part~\textup{(ii)} this period is \(L\).

By Remark~\ref{rem:inverse-ef}, each periodic solution $v$ constructed above gives a Fowler solution $u$ of~\eqref{eq:hartree}. Since $\min_\R v>0$ and $u(x)\ge |x|^{-\beta}\min_\R v$, the singularity at the origin is nonremovable.
\end{proof}

\section{The sharp lower bound for the period}\label{sec:period-sharp}

We prove the necessity of $T>T_*$ in Theorem~\ref{thm:exist}\textup{(ii)} for all $n\ge3$ and $0<\alpha<n$. We use no symmetry or monotonicity of the periodic solution. The first step is a pointwise comparison valid also for nonperiodic profiles. We then estimate the logarithmic derivatives of the profile and its potential in $L^2$ over one period.

Throughout this section $K=K_\alpha$. The profiles under consideration satisfy
\begin{equation}\label{cl:profile}
 -v''+\beta^2v=Wv^{p-1},\qquad W=p^{-1}K*v^p,\qquad 0<\inf v\leq\sup v<\infty\,.
\end{equation}
Every positive periodic solution of~\eqref{eq:cyl} satisfies these bounds. By Theorem~\ref{thm:sing} they hold as well for the profiles of all solutions with a nonremovable singularity.

\subsection{Comparison with a bubble}\label{sec:sharp}

The comparison below controls $v'/v$ and $W'/W$ for the period estimate. We state it for all profiles satisfying~\eqref{cl:profile}, since we shall also use the bounds for $W$ and $\sup v$ in Section~\ref{sec:weights}. Write $H=p\beta=(n+\alpha)/2$, so that $H-\gamma=\alpha$.

\begin{proposition}[Comparison with a bubble]\label{prop:tangent}
Let \(v\) satisfy~\eqref{cl:profile}, and put \(r=v'/v\). Then
\begin{equation}\label{eq:tangent-profile}
 v(t+s)\ge v(t)\left(\cosh s-\frac{r(t)}{\beta}\sinh s\right)^{-\beta}.
\end{equation}
Equality holds only for \(s=0\). With
\[
 J_0=\int_\R K(s)(\cosh s)^{-H}\dd s
     =\frac{2^\alpha\pi^{n/2}\Gamma(\alpha/2)}{\Gamma(H)}
\]
we have \(|W'|\le\gamma W\) and
\begin{align}
 pW&\ge J_0 v^p\left(1-r^2/\beta^2\right)^{-\alpha/2},\label{eq:tangent-W}\\
 Wv^{p-2}&\le\beta(\beta+1)(1-r^2/\beta^2),\qquad
 \|v\|_\infty^{2p-2}\le H(\beta+1)/J_0 .\label{eq:tangent-upper}
\end{align}
\end{proposition}

For $r=v'/v$ the equation gives $r'=\beta^2-r^2-Wv^{p-2}$. Thus the first bound in~\eqref{eq:tangent-upper} is equivalent to
\[
 -r'\le\beta(1-r^2/\beta^2).
\]
We first allow a factor $L\ge1$ on the right. We show how the corresponding inequality for $v^p$ passes to $W$ under convolution and then use the equation for $v$ to prove that $L=1$ suffices.

For \(\sigma>0,\ L\ge1\) and a positive \(C^2\) function \(f\) bounded
above and away from zero with bounded first and second derivatives, put $d_f=f'/f$. Consider the inequality
\begin{equation}\label{eq:curv}
 -d_f'\le L\sigma(1-d_f^2/\sigma^2).
\end{equation}
Direct differentiation shows that it is equivalent to concavity of
\[
 q(y)=e^{Lt} f(t)^{-L/\sigma},\qquad y=e^{2Lt}.
\]
Since \(q\) is comparable to \(\sqrt y\), each tangent has strictly
positive slope and intercept. Consequently \(|d_f|<\sigma\). The tangent
inequality at \(y=e^{2Lt}\) becomes
\begin{equation}\label{eq:tangent-general}
 f(t+s)\ge f(t)
 \left(\cosh(Ls)-\frac{d_f(t)}\sigma\sinh(Ls)\right)^{-\sigma/L}.
\end{equation}
If \eqref{eq:curv} is strict throughout, so is this inequality for
\(s\ne0\). Adding logarithmic derivatives and using Cauchy's inequality
shows that \(\prod f_i^{s_i}\), \(s_i>0\), satisfies
\eqref{eq:curv} with \(\sigma=\sum s_i \sigma_i\) if each factor does with
\(\sigma_i\) and the same \(L\).

Averaging translates preserves~\eqref{eq:curv}. For the Hartree kernel we also need to decrease the parameter from $H$ to $\gamma$. Both assertions follow from the next lemma.

\begin{lemma}\label{lem:transfer}
For \(0<\rho<\sigma\) let \(P_{\rho,\sigma}\) be the probability density with Fourier
transform
\[
 \widehat P_{\rho,\sigma}(\xi)=
 \left|\frac{\Gamma((\rho+i\xi)/2)\Gamma(\sigma/2)}
 {\Gamma((\sigma+i\xi)/2)\Gamma(\rho/2)}\right|^2 .
\]
Let $f\in C^2(\R)$ be positive and bounded away from zero, with $f,f',f''$ bounded. If $f$ satisfies~\eqref{eq:curv} for some $L\ge1$, then $f*\nu$ satisfies~\eqref{eq:curv} with the same parameters for every probability measure $\nu$ on $\R$. Moreover, $P_{\rho,\sigma}*f$ satisfies the same inequality with $\rho$ in place of $\sigma$ and the same $L$.
\end{lemma}

\begin{proof}
We will express the convolution as two successive averages. To see how each average preserves concavity, suppose $U(y,h)>0$ is
jointly concave on the positive quadrant and $B>d>0$. Then
\[
 Q(y)=\left(\int_0^\infty h^{d-1}U(y,h)^{-B}\dd h\right)^{-1/(B-d)}
\]
is concave whenever the integral is finite. Indeed, take
\(y=\theta_1y_1+\theta_2y_2\), \(\theta_i>0\), \(\theta_1+\theta_2=1\),
and set \(b_i=Q(y_i),\ b=\sum\theta_i b_i\). Then
\[
 \frac{U(y,bz)}{b}\ge
 \sum_i\frac{\theta_i b_i}{b}\frac{U(y_i,b_i z)}{b_i}.
\]
Apply the decreasing convex function $x^{-B}$, multiply by $z^{d-1}$ and integrate. Making the changes of variables $h=bz$ and $h=b_i z$, respectively, we obtain
\begin{equation*}
 \left(\frac{b}{Q(y)}\right)^{B-d}
 \le\sum_i\frac{\theta_i b_i}{b}
 \left(\frac{b_i}{Q(y_i)}\right)^{B-d}=1\,.
\end{equation*}
This proves the concavity of $Q$.

For a probability measure $\nu$ and positive concave functions $q_s$, the same argument without rescaling the integration variable gives concavity of $(\int q_s(y)^{-B}\dd\nu(s))^{-1/B}$ whenever the integral is finite. Taking $B=\sigma/L$ and $q_s(y)=e^{Ls}q(e^{-2Ls}y)$, we see that $f*\nu$ satisfies~\eqref{eq:curv}.

First let $L=1$ and set $d=(\sigma-\rho)/2$. The density proportional to $e^{-\rho s}(1-e^{-2s})^{d-1}$ on $s>0$ has Fourier transform
\[
 \frac{\Gamma((\rho+i\xi)/2)\Gamma(\sigma/2)}
      {\Gamma((\sigma+i\xi)/2)\Gamma(\rho/2)},
\]
by the beta integral with the substitution $x=e^{-2s}$. Convolving this density with its reflection gives $P_{\rho,\sigma}$. We may therefore average $f(t+s)$ first and then average the result at $t-s$ with the same density. In the first average put $y=e^{2t}$ and $h=y(e^{2s}-1)$. Up to a positive factor the result is
\[
 e^{\rho t}\int_0^\infty h^{d-1}q(y+h)^{-\sigma}\dd h
       =e^{\rho t}Q(y)^{-(\sigma-d)}
\]
with \(Q\) concave. The second average, with \(h=e^{2s}-1\), is a
positive multiple of
\[
 e^{\rho t}\int_0^\infty h^{d-1}
       \left[(1+h)Q\left(\frac{y}{1+h}\right)\right]^{-(\sigma-d)}\dd h .
\]
The expression in brackets is jointly concave, as follows by applying
concavity of \(Q\) with weights \(\theta_i(1+h_i)/(1+h)\).
Applying the integral inequality a second time, now with $B=\sigma-d$, gives concavity of $e^t(P_{\rho,\sigma}*f)(t)^{-1/\rho}$ as a function of $y=e^{2t}$, since $\sigma-2d=\rho$. This proves the case $L=1$.

For $L>1$ apply the case $L=1$ to $f(\cdot/L)$ with parameters $\rho/L,\sigma/L$. Scaling back proves the assertion for $P^L(t)=L P_{\rho/L,\sigma/L}(Lt)$. Since averaging translates preserves~\eqref{eq:curv}, it suffices to factor $P_{\rho,\sigma}=P^L*\nu$ with $\nu$ a probability measure. Euler's product, as in~\eqref{eq:kernel-product}, gives
\[
 \log\widehat P^L(\xi)=
 2\int_0^\infty(\cos(\xi s)-1)
 \frac{e^{-\rho s}-e^{-\sigma s}}{s(1-e^{-2Ls})}\dd s .
\]
Here we used, for $a>0$, \(\int_0^\infty(1-\cos(\xi s))e^{-as}\dd s/s
=\frac12\log(1+\xi^2/a^2)\), obtained by differentiation in \(\xi\).
Define $D$ by even reflection of
\[
 D(s)=\frac{e^{-\rho s}-e^{-\sigma s}}s
 \left(\frac1{1-e^{-2s}}-\frac1{1-e^{-2Ls}}\right)\ge0
 \qquad(s>0).
\]
Then
\[
 \log\frac{\widehat P^1(\xi)}{\widehat P^L(\xi)}
 =\int_\R(\cos(\xi s)-1)D(s)\dd s .
\]
Since \(D=O(1/|s|)\) at zero and has an exponential tail, \(s^2D\)
is integrable. For \(\mu_\epsilon=\mathbf1_{\{|s|>\epsilon\}}D(s)\dd s\),
the probability measures
\(e^{-\mu_\epsilon(\R)}\sum_{j\ge0}\mu_\epsilon^{*j}/j!\),
with zeroth power the unit mass at zero, have uniformly bounded second
moments \(\int s^2\dd\mu_\epsilon\). Thus they are tight. Along a weakly convergent subsequence, dominated convergence in the last integral gives the Fourier transform $\widehat P^1/\widehat P^L$ of the limit. This proves the factorization.
\end{proof}

\begin{proof}[Proof of Proposition~\ref{prop:tangent}]
For $F=Wv^{p-1}$ the two identities in~\eqref{eq:green-halves} read
\[
 I_\pm(t):=\int_0^\infty e^{-\beta s}F(t\pm s)\dd s=\beta v(t)\pm v'(t).
\]
Since $v$ and $W$ are bounded above and away from zero, so are $I_\pm$. Thus $\sup|r|<\beta$, and $r'$ is bounded. We can therefore take
\[
 L=\max\left\{1,\ \sup_{t\in\R}\frac{-r'(t)}
               {\beta(1-r(t)^2/\beta^2)}\right\}.
\]
By definition $v$ satisfies~\eqref{eq:curv} with $\sigma=\beta$, so $v^p$ satisfies it with $\sigma=p\beta=H$. Since $K=\kappa P_{\gamma,H}$ by~\eqref{eq:multiplier}, Lemma~\ref{lem:transfer} gives~\eqref{eq:curv} for $W$ with $\sigma=\gamma$. In particular $|W'|\le\gamma W$. The inequality for products following~\eqref{eq:tangent-general} now applies to $F$ with $\sigma=\gamma+(p-1)\beta=\beta+2$.

Fix $t$ and put $z=d_F(t)$. We enlarge $\beta+2$ to $\sigma_*=\beta+2L$ so that the comparison function below has an explicit Green potential. This is allowed since $B-z^2/B$ increases for $B>0$. Put
\[
 P(s)=\cosh(Ls)-(z/\sigma_*)\sinh(Ls),\qquad F_*(s)=F(t)P(s)^{-\sigma_*/L}.
\]
By~\eqref{eq:tangent-general}, $F(t+s)\ge F_*(s)$. The inequality is strict for large $|s|$ since $F$ is bounded away from zero and $F_*$ decays at both ends. Direct differentiation and uniqueness of the bounded inverse give
\[
 (G_\beta*F_*)(s)=
 \frac{F(t)P(s)^{-\beta/L}}{\beta(\beta+L)(1-z^2/\sigma_*^2)} .
\]
Taking the value and derivative at zero as in~\eqref{eq:green-halves}, we obtain
\[
 I_\pm(t)>I_{*,\pm}:=\int_0^\infty e^{-\beta s}F_*(\pm s)\dd s
 =\frac{F(t)}{(\beta+L)(1\mp z/\sigma_*)}.
\]
Consequently
\[
 \frac{\beta F(t)}{v(t)(\beta^2-r(t)^2)}
 =\frac{F(t)}2\left(\frac1{I_+}+\frac1{I_-}\right)
 <\frac{F(t)}2\left(\frac1{I_{*,+}}+\frac1{I_{*,-}}\right)=\beta+L .
\]
As \(r'=\beta^2-r^2-F/v\), this proves strict inequality in
\eqref{eq:curv} for \(v\). If \(L>1\), translate \(v\) along a
maximizing sequence in the definition of \(L\). By
Corollary~\ref{cor:profile-compactness}, a subsequence converges
locally in \(C^2\) to a solution with the same bounds. It satisfies
\eqref{eq:curv} with equality at zero. The strict inequality just
proved for that solution is a contradiction. Thus \(L=1\), proving
\eqref{eq:tangent-profile} and the first bound in~\eqref{eq:tangent-upper}.

We compute the potential of the bubble by stereographic projection. This calculation holds for every $0<\alpha<n$. If \(\zeta_x\in\mathbb S^n\) corresponds to \(x\), then
\[
 \int_{\R^n}|x-y|^{-2\gamma}
 \left(\frac{2}{1+|y|^2}\right)^H\dd y
 =\left(\frac{2}{1+|x|^2}\right)^\gamma
   \int_{\mathbb S^n}|\zeta-\zeta_x|^{-2\gamma}\dd\zeta .
\]
Indeed, the squared chordal distance is $4|x-y|^2/[(1+|x|^2)(1+|y|^2)]$ and $H+\gamma=n$. By polar coordinates the last integral equals $2^\alpha\pi^{n/2}\Gamma(\alpha/2)/\Gamma(H)$. In logarithmic coordinates the identity reads
\begin{equation}\label{eq:bubble-convolution}
 K*(\cosh^{-H})=J_0\cosh^{-\gamma}\,.
\end{equation}
Choose $s_0$ with $\tanh s_0=r(t)/\beta$. By~\eqref{eq:tangent-profile} and~\eqref{eq:bubble-convolution},
\begin{align*}
 pW(t)&\ge v(t)^p(\cosh s_0)^H\int_\R K(s)(\cosh(s-s_0))^{-H}\dd s\\
 &=J_0v(t)^p(\cosh s_0)^{H-\gamma}
 =J_0v(t)^p\big(1-r(t)^2/\beta^2\big)^{-\alpha/2}\,.
\end{align*}
Combining this with the upper bound for $Wv^{p-2}$ proves~\eqref{eq:tangent-upper}.
\end{proof}

\subsection{Estimates for logarithmic derivatives}\label{sec:period-log}

Fix $T>0$ and write $\omega=2\pi/T$. In this subsection and the next, integrals without limits and $L^2$ norms are taken over one period. We continue to write $d_f=f'/f$ for a positive function $f$. For $a>0$ and $T$-periodic $f$, set
\[
 (\mathcal R_a f)(t)=a^2(G_a*f)(t)=a^2\int_\R G_a(s)f(t-s)\dd s.
\]
Thus $\mathcal R_a$ preserves constants and has multiplier $a^2/(a^2+\xi^2)$. We first show that its value at the first nonzero frequency controls the logarithmic derivative of $\mathcal R_a f$. The remainder in~\eqref{per:green} will be needed when $0<\alpha<2$.

\begin{lemma}\label{lem:per-green}
Let $f$ be a smooth positive $T$-periodic function and $u=\mathcal R_a f$. Set
\[
 r=d_u,\qquad B=a^2-r^2,\qquad Y=\frac{r'}B,\qquad
 m_0=\min_{\R}\frac{B}{a^2}.
\]
Then $m_0>0$, $Y<1$ and
\begin{equation}\label{per:green}
 \int r(d_f-r)\ge
 \frac{\omega^2}{a^2}\int r^2+
 m_0\int\frac{r^2Y^2}{1-Y/2}.
\end{equation}
If $f$ is nonconstant, then
\begin{equation}\label{per:green-strict}
 \|d_u\|_2<\frac{a^2}{a^2+\omega^2}\|d_f\|_2 .
\end{equation}
\end{lemma}

\begin{proof}
The two half-line integrals for $au\pm u'$ are positive, as in~\eqref{eq:green-halves}. Hence $|r|<a$ and $m_0>0$ by periodicity. Since $-u''+a^2u=a^2f$,
\[
 \frac{a^2f}{u}=a^2-r^2-r'=B(1-Y)>0 .
\]
In particular $Y<1$. Integrating by parts and using $\int r'\log(a^2-r^2)=0$, we obtain
\begin{align*}
 \int r(d_f-r)&=-\int r'\log(1-Y)
 =\int B Y^2\int_0^1\frac{\dd s}{1-sY}\dd t\\
 &\ge\int\frac{r'^2}{B(1-Y/2)} .
\end{align*}
The last inequality follows from convexity in $s$ and is strict unless $r'\equiv0$.

To estimate the last integral, make the change of variable
\[
 \tau=t-\frac{1}{2a}\operatorname{arctanh}(r/a),
 \qquad \frac{\dd\tau}{\dd t}=1-\frac Y2>0 .
\]
Since $\tau(t+T)=\tau(t)+T$, this is a change of variable on the circle of length $T$. For $j=1,2$ we have
\begin{equation}\label{per:moments}
 \int r^j\dd\tau=\int r^j\dd t-\frac12\int\frac{r^jr'}{a^2-r^2}\dd t
 =\int r^j\dd t ,
\end{equation}
since $r^jr'/(a^2-r^2)$ is a total derivative. Thus $r$ still has mean zero in the new variable. Wirtinger's inequality gives
\[
 \int\frac{r'^2}{1-Y/2}\dd t
 =\int\left|\frac{\dd r}{\dd\tau}\right|^2\dd\tau
 \ge\omega^2\int r^2\dd t .
\]
Using $1/B=1/a^2+r^2/(a^2B)$, we find
\[
 \int\frac{r'^2}{B(1-Y/2)}
 \ge\frac{\omega^2}{a^2}\int r^2
   +\int\frac{B}{a^2}\frac{r^2Y^2}{1-Y/2}.
\]
This proves~\eqref{per:green}. If $r'\equiv0$, periodicity gives $r=0$ and hence $f=u$ is constant. Otherwise the strict inequality above and Cauchy's inequality give~\eqref{per:green-strict}.
\end{proof}

We next consider the probability densities $P_{b,h}$ of Lemma~\ref{lem:transfer}. Write $P_{h,h}=\delta_0$ and, by Euler's product as in~\eqref{eq:kernel-product}, put
\begin{equation}\label{per:product}
 m_{b,h}(\xi)=\widehat P_{b,h}(\xi)
 =\prod_{j=0}^{\infty}
   \frac{1+\xi^2/(h+2j)^2}{1+\xi^2/(b+2j)^2},
 \qquad 0<b\le h.
\end{equation}
In particular, $P_{b,b+2}*f=\mathcal R_b f$. For general $h-b$ we vary the lower parameter $b$. The following estimate allows us to use a fixed frequency $\omega_0\le\omega$ throughout the argument.

\begin{lemma}\label{lem:per-multiplier}
Let $0<b_0<h$, $0<\omega_0\le\omega$ and let $F$ be a smooth positive $T$-periodic function. Put $F_b=P_{b,h}*F$ for $b_0\le b\le h$. Suppose that for each such $b$ and each $q=b+2j$, $j=0,1,\ldots$, there is an $M\ge0$ such that
\begin{equation}\label{per:condition}
 \frac{F_b}{\mathcal R_q F_b}\le1+M,\qquad
 \eta^3(1+M)+2\eta M\le2,\qquad \eta=\frac{\omega_0^2}{q^2}.
\end{equation}
Then $\|d_{F_{b_0}}\|_2\le m_{b_0,h}(\omega_0)\|d_F\|_2$.
\end{lemma}

\begin{proof}
Differentiating the product in~\eqref{per:product} with respect to $b$, we obtain
\begin{align*}
 \partial_b\log m_{b,h}(\xi)
 &=\sum_{j\ge0}\frac2q\frac{\xi^2}{q^2+\xi^2},&
 \partial_b F_b&=\sum_{j\ge0}\frac2q(I-\mathcal R_q)F_b ,
 \qquad q=b+2j.
\end{align*}
Indeed, the sum of the absolute values in the first series is bounded by $2\xi^2\sum_{j\ge0}(b_0+2j)^{-3}$. Since $0<m_{b,h}\le1$ and the Fourier coefficients of $F$ decrease rapidly, termwise differentiation is valid uniformly in $b$, also after differentiation in $t$. Moreover $F_b\ge\min F>0$. For $N(b)=\int d_{F_b}^2$, integrating by parts gives
\[
 N'(b)=2\int d_{F_b}\left(\frac{\partial_b F_b}{F_b}\right)'
 =\sum_{j\ge0}\frac4q\int d_{F_b}'\,\frac{\mathcal R_qF_b}{F_b}.
\]
It suffices to prove that
\begin{equation}\label{per:one-factor}
 \int d_{F_b}'\,\frac{\mathcal R_qF_b}{F_b}
 \ge\frac{\eta}{1+\eta}\int d_{F_b}^2 .
\end{equation}
Indeed, then $N'(b)\ge2\partial_b\log m_{b,h}(\omega_0)\,N(b)$. Hence $N(b)/m_{b,h}(\omega_0)^2$ is nondecreasing, and the result follows by comparison with $b=h$.

Fix $b,q$ and change variables to $x=qt$. In the rest of this proof primes denote $x$ derivatives and integrals are over a period of length $qT$. Set
\[
 f(x)=F_b(x/q),\qquad u=\mathcal R_1 f,\qquad
 \rho=f'/f,\quad y=u'/u,\quad B=1-y^2.
\]
Then $u(x)=(\mathcal R_q F_b)(x/q)$, $B>0$ and
\[
 S=f/u=B-y',\qquad \ell=\log S,\qquad \rho=y+\ell'.
\]
Both sides of~\eqref{per:one-factor} acquire the same factor $q$. Since $\int y'/B=0$ and $(1/S)'=-\ell'/S$, we have
\[
 \int\frac{\rho'}{S}
 =\int y'\left(\frac1S-\frac1B\right)+\int\frac{\ell'^2}{S}
 =\int\frac{y'^2}{BS}+\int\frac{\ell'^2}{S}.
\]
Write $\sigma=\eta/(1+\eta)$. By~\eqref{per:condition}, $\eta M<1$ and $1-\sigma S>0$. Completing the square gives
\[
 \frac{\ell'^2}{S}-\sigma(y+\ell')^2
 =\frac{1-\sigma S}{S}
   \left(\ell'-\frac{\sigma S y}{1-\sigma S}\right)^2
   -\frac{\sigma y^2}{1-\sigma S}.
\]
Thus it remains to show that
\begin{equation}\label{per:wirtinger}
 \int\frac{y'^2}{BS}\ge
 \eta\int\frac{y^2}{1+\eta(y^2+y')}.
\end{equation}

This time set $\tau=x-\operatorname{arctanh} y$. Then $\dd\tau/\dd x=S/B>0$ and the two moment identities in~\eqref{per:moments} still hold, since $\int y^jy'/B=0$ for $j=1,2$. The fundamental frequency on this circle is $\omega/q\ge\sqrt\eta$. Using Wirtinger's inequality, $S\le1+M$ and $(1-B^2)/B=2y^2+y^4/B$, we get
\begin{align*}
 \int\frac{y'^2}{BS}\dd x
 &=\int\left|\frac{\dd y}{\dd\tau}\right|^2\dd\tau
   +\int\frac{(1-B^2)y'^2}{BS}\dd x\\
 &\ge\eta\int y^2\dd x+\frac2{1+M}\int y^2y'^2\dd x .
\end{align*}
On the other hand, expanding the reciprocal to first order in $y'$ and using $\int y^2y'/(1+\eta y^2)^2=0$, we obtain the identity
\begin{align*}
 \eta\int\frac{y^2}{1+\eta(y^2+y')}
 &=\eta\int\frac{y^2}{1+\eta y^2}
   +\eta^3\int\frac{y^2y'^2}{(1+\eta y^2)^2[1+\eta(y^2+y')]} .
\end{align*}
Since $1+\eta(y^2+y')=1+\eta(1-S)\ge1-\eta M$ and
$\eta^3/(1-\eta M)\le2/(1+M)$ by~\eqref{per:condition}, this proves~\eqref{per:wirtinger} and hence~\eqref{per:one-factor}.
\end{proof}

\subsection{Proof of the sharp lower bound}\label{sec:period-necessity}

Suppose that $v$ is a positive nonconstant $T$-periodic solution of~\eqref{eq:cyl} with $T\le T_*$. Thus $\omega=2\pi/T\ge\omega_0$. The profile and the potential are smooth, since $\min v>0$ and derivatives in $K*v^p$ can be taken on $v^p$. Recall from~\eqref{eq:period-root} and~\eqref{per:product} that
\begin{equation}\label{per:root}
 k=\frac{\omega_0^2}{\beta^2},\qquad
 A:=2-p+k=p\,m_{\gamma,H}(\omega_0)>0 .
\end{equation}
In particular $k\le2(p-1)$. We use the notation
\[
 r=\frac{v'}v,\quad R=\frac{W'}W,\quad B=\beta^2-r^2,\quad
 Y=\frac{r'}B,\quad m_0=\min_{\R}\frac B{\beta^2}.
\]
Apply Lemma~\ref{lem:per-green} to $v=\mathcal R_\beta f$ with $f=Wv^{p-1}/\beta^2$. Then $d_f=R+(p-1)r$. The function $f$ is nonconstant, since otherwise $v$ would be constant. By~\eqref{per:green} and~\eqref{per:green-strict},
\begin{align}
 \int r(R-Ar)&\ge m_0\int\frac{r^2Y^2}{1-Y/2},\label{per:remainder}\\
 \|R\|_2&>\left(2-p+\frac{\omega^2}{\beta^2}\right)\|r\|_2
 \ge A\|r\|_2 .\label{per:strict}
\end{align}
Indeed, $(1+\omega^2/\beta^2)\|r\|_2<\|R+(p-1)r\|_2$. The strictness here is essential when $\omega=\omega_0$. Also, Proposition~\ref{prop:tangent} and $r'=B-Wv^{p-2}$ give
\begin{equation}\label{per:shape}
 |R|\le\gamma,\qquad -1/\beta\le Y<1.
\end{equation}

We shall use $W=(\kappa/p)P_{\gamma,H}*v^p$ to contradict~\eqref{per:strict} or, in the second case below,~\eqref{per:remainder}. The distinction concerns the size of $\omega_0^2/b^2$ in~\eqref{per:condition} when $b$ is the lower parameter of the remaining convolution.

\subsubsection*{The case $\alpha\ge2$ or $0<\alpha<2$ with $p\le3/2$}

Write $\alpha=2j+\delta$ with $j$ a nonnegative integer and $0\le\delta<2$. Put $b_0=\gamma+2j=H-\delta$. By~\eqref{per:product},
\begin{equation}\label{per:factors}
 P_{\gamma,H}*v^p
 =\mathcal R_\gamma\mathcal R_{\gamma+2}\cdots
   \mathcal R_{\gamma+2j-2}(P_{b_0,H}*v^p).
\end{equation}
There are no Green factors if $j=0$. If $\delta=0$, the last convolution is the identity. Otherwise we verify~\eqref{per:condition} for $F_b=P_{b,H}*v^p$, $b_0\le b\le H$.

Since $d_{v^p}=pr$ and $Y\ge-1/\beta$ by~\eqref{per:shape}, we have
\[
 -d_{v^p}'=-pr'\le pB/\beta
 =H\left(1-\frac{d_{v^p}^2}{H^2}\right).
\]
Thus $v^p$ satisfies~\eqref{eq:curv} with $L=1$ and $\sigma=H$. Lemma~\ref{lem:transfer} gives this inequality with $\sigma=b$ first for $F_b$ and then for $U=\mathcal R_q F_b$, $q=b+2i$, $i\ge0$. Consequently
\[
 \frac{U''}{U}=d_U'+d_U^2\ge-b,\qquad
 \frac{F_b}{U}=1-\frac{U''}{q^2U}\le1+\frac b{q^2}\le1+\frac1b .
\]
We can therefore take $M=1/b$ in~\eqref{per:condition}.

If $j\ge1$, then $\gamma\le\beta$ and the first factor in~\eqref{per:factors} gives
\[
 m_{\gamma,H}(\omega_0)\le(1+k)^{-1},\qquad
 (k-p+1)(k+2)\le0
\]
by~\eqref{per:root}. Thus $k\le p-1$. Since $\beta(p-1)=1+j+\delta/2$ and $b_0=\beta+1+j-\delta/2>\beta+j$, we have
\[
 \eta=\frac{\omega_0^2}{q^2}\le
 \frac{\beta(j+2)}{(\beta+j)^2}\le\frac{j+2}{4j}\le\frac34 .
\]
Moreover $b_0>2j$, so $M\le1/2$.

If $j=0$ and $p\le3/2$, then $\beta(p-1)=1+\alpha/2>1$, so $\beta>2$. Here $\gamma>\beta$ and $\gamma=2\beta+2-H\ge\beta/2+2>3$. Thus $M\le1/3$ and $\eta\le k\le2(p-1)\le1$.

In either case $\eta^3(1+M)+2\eta M\le2$. Applying Lemma~\ref{lem:per-multiplier} to the last convolution when $\delta>0$ and Lemma~\ref{lem:per-green} to each Green factor, we obtain
\[
 \|R\|_2\le
 \left(\prod_{i=0}^{j-1}\frac{(\gamma+2i)^2}{(\gamma+2i)^2+\omega_0^2}\right)
 m_{b_0,H}(\omega_0)\|d_{v^p}\|_2
 =A\|r\|_2 .
\]
This contradicts~\eqref{per:strict}.

\subsubsection*{The case $0<\alpha<2$ and $p>3/2$}

In this range we cannot ensure~\eqref{per:condition} at $b=\gamma$ by the preceding bounds. To increase both parameters by two, we extract the first factor of~\eqref{per:product}. Its numerator acts on $v^p$ by a second order differential operator. The equation for $v$ ensures that the resulting function is positive. Indeed, write
\[
 S=Wv^{p-2}=B-r',\qquad
 F=\frac{H^2-\partial_t^2}{p}\,v^p
   =v^p(pB-r')=v^p\big((p-1)B+S\big)>0 ,
\]
where we used $(v^p)''=p(r'+pr^2)v^p$ and $H=p\beta$. Since
\[
 m_{\gamma,H}(\xi)=
 \frac{1+\xi^2/H^2}{1+\xi^2/\gamma^2}\,
 m_{\gamma+2,H+2}(\xi),
\]
we have
\begin{equation}\label{per:shift}
 W=\frac{\kappa}{H^2}\mathcal R_\gamma(P_{\gamma+2,H+2}*F).
\end{equation}

\smallskip
\noindent\emph{The logarithmic derivative of $F$.}
Put
\[
 J=d_F,\qquad \theta=\frac{S}{(p-1)B+S}=\frac{1-Y}{p-Y}.
\]
By~\eqref{per:shape}, $0<\theta\le(\beta+1)/(H+1)<1$. Since $B'/B=-2rY$, $S'/S=R+(p-2)r$ and $(1-\theta)Y=1-p\theta$, we find
\begin{align}
 J&=pr-2(1-\theta)rY+\theta\big(R+(p-2)r\big)\notag\\
  &=(p-2)r+\theta\big((3p-2)r+R\big).\label{per:J}
\end{align}
It follows that
\[
 |J|\le\beta|p-2+(3p-2)\theta|+\gamma\theta\le H+2.
\]
Indeed, the middle expression is convex in $\theta$. At zero its value is $\beta|p-2|<H+2$. At $\theta=(\beta+1)/(H+1)\ge1/p$ the quantity inside the absolute value is positive. Using $(3p-2)\beta+\gamma=2(H+1)$, we obtain the endpoint value $\beta(p-2)+2(\beta+1)=H+2$.

\smallskip
\noindent\emph{An estimate from the convolution.}
For $\gamma+2\le b\le H+2$ let $F_b=P_{b,H+2}*F$. The inequality $|F'|\le(H+2)F$ passes to $F_b$ by positivity. Hence $F_b(t-s)\ge F_b(t)e^{-(H+2)|s|}$ and integration against $qe^{-q|s|}/2$ gives
\[
 \frac{F_b}{\mathcal R_q F_b}\le1+\frac{H+2}q,\qquad q=b+2i,\quad i\ge0 .
\]
As $\gamma>\beta$, $H<\beta+2$ and $k\le2(p-1)$, we can take
\[
 M=\frac{H+2}q\le1+\frac2{\beta+2}\le2,\qquad
 \eta\le\frac{4\beta}{(\beta+2)^2}\le\frac12.
\]
Writing $h=\beta+2$, we get $\eta M\le4(h^2-4)/h^3$. The last expression attains its maximum at $h=\sqrt{12}$, so
\[
 \eta^3(1+M)+2\eta M\le\frac38+\frac8{3\sqrt3}<2 .
\]
This proves~\eqref{per:condition}. As $\widehat K$ is strictly positive, $W$ cannot be constant unless $v^p$ is constant. Thus the input to $\mathcal R_\gamma$ in~\eqref{per:shift} is nonconstant. Lemmas~\ref{lem:per-green} and~\ref{lem:per-multiplier} give
\begin{equation}\label{per:shift-upper}
 \|R\|_2<
 \frac{m_{\gamma+2,H+2}(\omega_0)}{1+\omega_0^2/\gamma^2}\|J\|_2
 =\frac{m_{\gamma,H}(\omega_0)}{1+k/p^2}\|J\|_2
 =\frac{A}{p+k/p}\|J\|_2 .
\end{equation}

\smallskip
\noindent\emph{An estimate from the equation.}
We prove the reverse of~\eqref{per:shift-upper}. For this purpose set
\[
 M_0=p+k/p,\qquad \Lambda=M_0/A,\qquad D=2p+k .
\]
Since $k\le2(p-1)$, we have $M_0-A=(p-1)(2-k/p)>0$, so $\Lambda>1$. To use~\eqref{per:remainder}, write
\[
 X=R-Ar,\qquad
 \zeta=\theta-\frac1p=-\frac{1-\theta}{p}Y .
\]
Substitution in~\eqref{per:J} gives $J=(M_0+D\zeta)r+\theta X$. Moreover, $\int Yr^2=0$ by~\eqref{per:moments}. As $1-\theta=1-1/p-\zeta$, this cancellation gives
\begin{equation}\label{per:cancel}
 \int\zeta r^2=\frac1p\int\zeta Yr^2
 =-\frac1{p^2}\int(1-\theta)Y^2r^2.
\end{equation}
Expanding the difference of squares, we isolate the term in $rX$ with constant coefficient. This gives
\begin{align*}
 \Lambda^2R^2-J^2
 ={}&2M_0(\Lambda-1/p)rX-(2M_0D\zeta+D^2\zeta^2)r^2\\
    &+(\Lambda^2-\theta^2)X^2-2\zeta(M_0+D\theta)rX .
\end{align*}
The second line is bounded below by
$-\zeta^2(M_0+D\theta)^2r^2/(\Lambda^2-\theta^2)$.
Integrate and use~\eqref{per:cancel} on the term linear in $\zeta$. After factoring out $(1-\theta)Y^2r^2/p^2$, the coefficient of the terms independent of $X$ is bounded below by
\begin{align*}
 2M_0D-(1-\theta)\left(D^2+\frac{(M_0+D\theta)^2}{\Lambda^2-\theta^2}\right)
 &\ge 2M_0D-(1-\theta)D^2-\frac{(M_0+D\theta)^2}{1+\theta}\\
 &=-\frac{(D-M_0)^2}{1+\theta}.
\end{align*}
Finally, we apply~\eqref{per:remainder} to $\int rX$. Since
\[
 \frac1{1-Y/2}=\frac{2(1-\theta)}{1+(p-2)\theta},
\]
we obtain
\begin{equation}\label{per:comparison}
 \begin{aligned}
 \Lambda^2\|R\|_2^2-\|J\|_2^2
 &\ge\int\frac{(1-\theta)Y^2r^2}{p^2}
 \left[\frac{4p^2M_0(\Lambda-1/p)m_0}{1+(p-2)\theta}
             -\frac{(D-M_0)^2}{1+\theta}\right].
 \end{aligned}
\end{equation}
We next show that the expression in brackets is positive.

\smallskip
\noindent\emph{A bound for the slope.}
We estimate $m_0$ using only the period and~\eqref{per:shape}. Put
\[
 w=\operatorname{arctanh}(r/\beta),\qquad
 a=\max w,\qquad -b=\min w.
\]
Then $-1\le w'=\beta Y\le\beta$ and $\int\tanh w=0$, so $a,b>0$. For every nonnegative continuous function $\Phi$ on $[-b,a]$,
\begin{equation}\label{per:slope}
 \int_0^T\Phi(w(t))\dd t\ge(1+\beta^{-1})\int_{-b}^{a}\Phi(s)\dd s .
\end{equation}
Indeed, start at a minimum and choose a maximum in the following period. On the arc up to that maximum multiply $\Phi(w)$ by $w'/\beta$, and on the remaining arc multiply it by $-w'$. Neither integral increases, and the two resulting integrals are evaluated by taking a primitive of $\Phi$. This argument does not require monotonicity on either arc.

Taking $\Phi=1$ in~\eqref{per:slope} gives $a+b\le\ell:=T/(1+\beta^{-1})$. Next take $\Phi(s)=\tanh s+\tanh b$. Since $(\log\cosh s)'=\tanh s$, we obtain
\[
 \log\cosh a
 \le\log\cosh b+(\ell-a-b)\tanh b
 \le\log\cosh(\ell-a),
\]
where the last inequality follows from convexity. Thus $a\le \ell/2$. The same argument applied to $-w(-t)$ gives $b\le \ell/2$. Since $T\le2\pi/\omega_0$,
\begin{equation}\label{per:m0}
 m_0^{-1}=\max_{\R}\cosh^2w
 \le\cosh^2\left(\frac{\pi}{(1+\beta)\sqrt k}\right).
\end{equation}

\smallskip
\noindent\emph{Positivity in~\eqref{per:comparison}.}
Write $d=p-1$. We have $d>1/2$ by the assumption on $p$, and $d<4$ since $\beta d=1+\alpha/2<2$ and $\beta\ge1/2$. As $H<\gamma+2$ and $\gamma>\beta$,~\eqref{per:product} gives
\[
 m_{\gamma,H}(\omega_0)\ge m_{\gamma,\gamma+2}(\omega_0)
 =\frac1{1+\omega_0^2/\gamma^2}\ge\frac1{1+k}.
\]
By~\eqref{per:root}, $(k-p+1)(k+2)\ge0$. Together with the upper bound for $k$, this gives $d\le k\le2d$. We use the variables
\[
 x=\frac{k}{d}\in[1,2],\qquad
 s=\frac{d}{p}\in(1/3,4/5),\qquad z=s(1-s)=\frac{d}{p^2}.
\]
Since $\beta d>1$, we have $(1+\beta)\sqrt k\ge(1+1/d)\sqrt{xd}=\sqrt{x/z}$. Using~\eqref{per:m0}, $z/x\le1/4$ and the monotonicity of $\sinh t/t$ for $t>0$, we obtain
\begin{equation}\label{per:cosh}
 m_0^{-1}\le\cosh^2(\pi\sqrt{z/x})
 \le1+4\sinh^2(\pi/2)\frac zx<1+\frac{22z}x .
\end{equation}
For the last inequality, $4\sinh^2(\pi/2)=2(\cosh\pi-1)<22$. Indeed, using $\pi^2<10$ and bounding the tail of the series for $\cosh\sqrt{10}$ by a geometric series of ratio $1/9$, we find
\[
 \cosh\pi<1+\frac{10}{2!}+\frac{10^2}{4!}+\frac{10^3}{6!}
            +\frac98\,\frac{10^4}{8!}<12 .
\]

The bound $\theta\le(\beta+1)/(H+1)$ and $\beta\ge1/2$ imply
\[
 \frac{\theta}{1+\theta}
 \le\frac{\beta+1}{(p+1)\beta+2}\le\frac3{d+6},\qquad
 \frac{1+(p-2)\theta}{1+\theta}
 =1+(d-2)\frac{\theta}{1+\theta}
 \le\max\left\{1,\frac{4d}{d+6}\right\}.
\]
It remains to compare the two terms in the brackets in~\eqref{per:comparison}. Substituting
\[
 \Lambda-\frac1p=\frac{d(p+2)}{pA},\quad
 A=1+(x-1)d,\quad D-M_0=p(1+xs^2),\quad M_0=p(1+xz)
\]
and applying~\eqref{per:cosh}, we get
\[
 \frac{(D-M_0)^2}{4p^2M_0(\Lambda-1/p)m_0}
 <\frac{L(x)}{4d(p+2)},\qquad
 L(x)=\frac{(1+xs^2)^2}{1+xz}\,[1+(x-1)d]\left(1+\frac{22z}{x}\right).
\]
Thus it suffices to prove
\begin{equation}\label{per:scalar}
 \frac{L(x)}d<\frac{4(p+2)}{\max\{1,4d/(d+6)\}}
 =\min\left\{4(d+3),\,9+d+\frac{18}{d}\right\}.
\end{equation}

We first reduce~\eqref{per:scalar} to the endpoints of $[1,2]$. Logarithmic differentiation gives
\[
 \frac{xL'(x)}{L(x)}
 =\frac{2xs^2}{1+xs^2}-\frac{xz}{1+xz}
   +\frac{xd}{1+(x-1)d}+\frac{x}{x+22z}-1.
\]
For $d\ge1$ we have $s^2\ge z$ and the third term is at least one, so $L$ is increasing. For $1/2<d\le1$ we have $s^2\le z\le2s^2$, whence
\[
 \frac{2s^2}{(1+xs^2)^2}-\frac{z}{(1+xz)^2}\ge0 .
\]
The third and fourth terms are also nondecreasing in this range of $d$. Hence $\log L$ is convex as a function of $\log x$, and again the maximum occurs at an endpoint.

At $x=1$ we need only consider $d\le1$, or equivalently $1/3<s\le1/2$. As $4s^2(1-s)<1+s^2$, the function $(1+s^2)^2(1-s)/s$ is decreasing. Using $z\le1/4$ we obtain
\[
 \frac{L(1)}d=\frac{(1+s^2)^2(1-s)}s\,\frac{1+22z}{1+z}
 \le\frac{200}{81}\cdot\frac{26}{5}<13 .
\]
Both bounds on the right of~\eqref{per:scalar} exceed $13$.

At $x=2$ we have
\[
 \frac{L(2)}d=\frac{(1+2s^2)^2}{s}\,\frac{1+11z}{1+2z}
 \le\frac52\left(\frac1s+4s+4s^3\right)<9+10s .
\]
Indeed, $5/(2s)+10s^3$ is convex on $[1/3,4/5]$ and its endpoint values are $15/2+10/27$ and $25/8+128/25$, both less than $9$. Finally,
\[
 4(d+3)-(9+10s)=\frac{4d^2-3d+3}{1+d}>0,\qquad
 9+10s\le17<9+2\sqrt{18}\le9+d+\frac{18}{d}.
\]
This proves~\eqref{per:scalar}. It follows from~\eqref{per:comparison} that $\|J\|_2\le\Lambda\|R\|_2$, contradicting~\eqref{per:shift-upper}.

We have excluded every positive nonconstant $T$-periodic solution with $T\le T_*$. The only positive constant solution is $c_0$. Together with the construction in Section~\ref{sec:prescribing}, this completes the proof of Theorem~\ref{thm:exist}.\hfill$\square$

\section{Classification for \texorpdfstring{$0<\alpha<2$}{0 < alpha < 2}}\label{sec:weighted}

We prove Theorem~\ref{thm:class}\textup{(i)}, which concerns $0<\alpha<2$. By Theorem~\ref{thm:exist}\textup{(i)}, there is a periodic solution for every prescribed minimum in $(0,c_0)$. To show that these solutions exhaust the nonconstant profiles in~\eqref{cl:profile}, we first prove uniqueness at a common minimum. In Section~\ref{sec:rigidity} we use the energy to show that the infimum is attained.

We begin with the equation for the difference of two profiles. The identity is valid for every $0<\alpha<n$ and will also be used in Section~\ref{sec:classification}.
We interpolate both the profiles and the potentials so that the same coefficient multiplies the difference of the potentials and appears inside the convolution. Let \((v_i,W_i)\), \(i=1,2\), satisfy~\eqref{cl:profile}. Write \(h=v_1-v_2\), \(\eta=W_1-W_2\) and set
\begin{align*}
 V_s&=(1-s)v_2+sv_1,\qquad U_s=(1-s)W_2+sW_1,\\
 b&=\int_0^1 V_s^{p-1}\dd s,\qquad
 A=\beta^2-(p-1)\int_0^1 U_s V_s^{p-2}\dd s\,.
\end{align*}
Since \(\partial_s(V_s^p)=phV_s^{p-1}\), we have \(v_1^p-v_2^p=pbh\), including at zeros of \(h\). Similarly,
\begin{align*}
 W_1v_1^{p-1}-W_2v_2^{p-1}
 &=\int_0^1\left(\eta V_s^{p-1}+(p-1)U_sV_s^{p-2}h\right)\dd s\\
 &=b\eta+(\beta^2-A)h\,.
\end{align*}
Thus the differences satisfy
\begin{equation}\label{cl:sec}
 -h''+Ah=b\eta,\qquad \eta=K*(bh)\,.
\end{equation}
Here $U_s$ interpolates the two prescribed potentials. We have used the convolution formula only at the endpoints, since in general $pU_s\ne K*V_s^p$.
At a single profile $v$, the linearized coefficients are $b=v^{p-1}$ and $A=\beta^2-(p-1)Wv^{p-2}$. In this section and Section~\ref{sec:classification}, a Jacobi field means a radial field $h$ solving~\eqref{cl:sec} with these coefficients and $\eta=K*(v^{p-1}h)$.

For later use, if $h$ solves~\eqref{cl:sec} and $|h(t)|\le C(1+|t|)^N$, then
\begin{equation*}
 |\eta(t)|+|h''(t)|+|h'(t)|\le C'(1+|t|)^N.
\end{equation*}
Indeed, the exponential decay of $K$ and boundedness of $A,b$ give the first two estimates, and Taylor's formula on $[t,t+1]$ gives the third.

We now restrict to $0<\alpha<2$. There are two reasons for introducing exponential weights. On each half-line we must make a polynomially growing difference square integrable. On the whole line we also want the space with weight $e^{-\lambda|t|}$ to contain the two solutions $e^{\pm\beta t}$ of the free equation. The latter condition requires $\lambda>\beta$, whereas convolution with $K$ requires $\lambda<\gamma$. The interval is nonempty precisely because $\gamma-\beta=1-\alpha/2>0$.

Put \(a=\beta^2-A\), with \(A,b\) as in~\eqref{cl:sec}. For
\(0\le\tau\le1\) let
\begin{equation}\label{eq:deform}
 \mathcal J_\tau h=-h''+\beta^2 h-\tau ah-\tau^2 b\bigl(K*(bh)\bigr),
 \qquad \mathcal J=\mathcal J_1 .
\end{equation}
The factor \(\tau^2\) results from multiplying each occurrence of
\(b\) by \(\tau\). For a positive weight \(\varpi\) let
\[
 Y_\varpi=\{f:\varpi f\in L^2(\R)\},\qquad
 X_\varpi=\{h:h,h',h''\in Y_\varpi\},
\]
with the corresponding sum norms. Derivatives are understood in
the sense of distributions.

\begin{proposition}\label{prop:weighted-input}
Suppose \(0<\alpha<2\). For the coefficients of any two solutions of
\eqref{cl:profile}, including two identical solutions, the following
assertions hold.
\begin{enumerate}
\item There exists \(\lambda\in(\beta,\gamma)\), depending only on
\(n,\alpha\), such that \(\mathcal J_\tau:X_\varpi\to Y_\varpi\) is an isomorphism for
\(\varpi(t)=e^{\lambda t}\) and \(\varpi(t)=e^{-\lambda t}\). The inverse norms
are bounded uniformly in \(\tau\) and in pairs of profiles with common
positive lower and finite upper bounds.
\item Suppose both profiles attain the same global minimum at zero.
If \(h\) solves \(\mathcal J h=0\), has at most polynomial growth and
satisfies \(h(0)=h'(0)=0\), then \(h=0\).
\end{enumerate}
If $n\ge4$, or if $n=3$ and $\alpha\le4/5$, no assumption on the minima of the two profiles is needed. More precisely, if
\begin{equation*}
 \mathcal J h=0,\qquad |h(t)|\le C(1+|t|)^N,\qquad h(t_0)=h'(t_0)=0
\end{equation*}
for some $t_0\in\R$, then $h\equiv0$.
\end{proposition}

Part~\textup{(ii)} will identify a limit of translates along a minimizing sequence. Part~\textup{(i)} will allow us to compare that limit with the original profile in Section~\ref{sec:rigidity}. Both assertions follow from the same integral estimate, applied on the two half-lines for~\textup{(ii)} and on the whole line for~\textup{(i)}.

We first reduce~\textup{(i)} to an a priori estimate. Fix $\beta<\lambda<\gamma$. Until Section~\ref{sec:rigidity}, we use $u=e^{-\lambda t}h$ for the weighted unknown. Set
\begin{equation*}
 P_{\lambda,\tau} u=-e^{-\lambda t}\mathcal J_\tau(e^{\lambda t}u),\qquad
 \widetilde K_\lambda(t)=e^{-\lambda t}K(t)\,.
\end{equation*}
Since $\widetilde K_\lambda\in L^1(\R)$ and $a,b$ are bounded, we have
\begin{equation*}
 \|(P_{\lambda,\tau}-P_{\lambda,s})u\|_2
 \le |\tau-s|\big(\|a\|_\infty+2\|b\|_\infty^2\|\widetilde K_\lambda\|_1\big)\|u\|_2
 \qquad(0\le s,\tau\le1)\,.
\end{equation*}
Moreover, the symbol of $P_{\lambda,0}$ satisfies
\begin{equation*}
 |(i\xi+\lambda)^2-\beta^2|^2
 =\big(\xi^2+(\lambda-\beta)^2\big)\big(\xi^2+(\lambda+\beta)^2\big)\,.
\end{equation*}
Thus $P_{\lambda,0}:H^2(\R)\to L^2(\R)$ is an isomorphism. By the method of continuity it suffices to prove
\begin{equation}\label{wt:common}
 \|u\|_{H^1(\R)}\le C\|P_{\lambda,\tau} u\|_2,\qquad
 u\in H^2(\R),\quad 0\le\tau\le1\,,
\end{equation}
with $C$ independent of $\tau$. Indeed, solving for $u''$ gives
\begin{equation*}
 \|u''\|_2\le \|P_{\lambda,\tau} u\|_2+2\lambda\|u'\|_2+
 \big(\lambda^2-\beta^2+\|a\|_\infty+\|b\|_\infty^2\|\widetilde K_\lambda\|_1\big)\|u\|_2\,.
\end{equation*}
We may work with real functions by taking real and imaginary parts. Reflection of the two profiles gives the other weight.

To prove these estimates we need uniform bounds on $a$, $b$ and their derivatives. In particular, we shall use Proposition~\ref{prop:tangent} to bound $|b'|^2$ by a multiple of $a$ even when the minima of the two profiles are small.

\subsection{The weighted system}\label{sec:weights}

\subsubsection*{Bounds on the coefficients}

For the two profiles in~\eqref{cl:sec}, recall that $V_s=(1-s)v_2+sv_1$ and $U_s=(1-s)W_2+sW_1$. The coefficients of~\eqref{eq:deform} are
\[
 a=\beta^2-A=(p-1)\int_0^1 U_s V_s^{p-2}\dd s,\qquad
 b=\int_0^1 V_s^{p-1}\dd s.
\]
Set
\[
 d=\alpha/2,\quad \delta=1-d,\quad \ell=1+d=(p-1)\beta,\quad
 H=\beta+\ell,\quad M=\max\{1,\beta-d\}.
\]
With $J_0$ as in Proposition~\ref{prop:tangent} and $C_d=(d/(1+d))^d$, we claim that
\begin{equation}\label{wt:coefficients}
 |a'|\le 2Ma,\qquad |b'|\le \ell b,\qquad
 |b'|^2\le \frac{C_d H}{J_0}a,\qquad
 \|b\|_\infty^2\le \frac{H(\beta+1)}{J_0} .
\end{equation}
The estimates \(|V_s'|\le\beta V_s\), \(|U_s'|\le\gamma U_s\)
and \(\gamma+|p-2|\beta=2M\) imply the first two inequalities.
The last follows from the bound for the maximum of each profile in
Proposition~\ref{prop:tangent}.

For the third inequality put \(r_s=V_s'/(\beta V_s)\). At \(s=0,1\),
the comparison with a translated bubble in~\eqref{eq:tangent-W} implies
\[
 pU_s\ge J_0V_s^p(1-r_s^2)^{-d}.
\]
This estimate persists along the segment. Indeed, \(r_s\) is the average
of \(r_0,r_1\) with weights \((1-s)v_2/V_s,sv_1/V_s\). Applying convexity first to \(r\mapsto(1-r^2)^{-d/p}\) on \((-1,1)\) and then to the \(p\)-th power, we obtain
\[
 V_s^p(1-r_s^2)^{-d}
 \le \big[(1-s)v_2(1-r_0^2)^{-d/p}+sv_1(1-r_1^2)^{-d/p}\big]^p
 \le pU_s/J_0.
\]
In particular,
\[
 a\ge \frac{(p-1)J_0}p\int_0^1 V_s^{2p-2}(1-r_s^2)^{-d}\dd s .
\]
Applying the Cauchy--Schwarz inequality to
\(b'=\ell\int_0^1 V_s^{p-1}r_s\dd s\) yields
\[
 |b'|^2\le\frac{\ell H}{J_0}
 \max_{0\le x\le1}x(1-x)^d\, a
 =\frac{C_dH}{J_0}a.
\]
Using only \(|r_s|\le1\) would leave the larger coefficient \(\ell H/J_0\).

\subsubsection*{The convolution on the line and on the two half-lines}

We now expand $K$ in terms of the Green functions of $-\partial_t^2+q_j^2$, where $q_j=\gamma+2j$. With $(a)_j=\Gamma(a+j)/\Gamma(a)$, we have
\begin{equation}\label{cl:exp}
 K=\sum_{j=0}^\infty d_j G_{q_j},\qquad
 d_j=2q_j|\Sn|\frac{(\gamma)_j(1-\alpha/2)_j}{(\beta+1)_j\,j!}>0.
\end{equation}
For $|x|=z<1$, the spherical mean of $|x-\theta|^{-2\gamma}$ has a power series in $z^2$. Indeed, write $\theta_1=\cos\varphi$ and expand the two factors of $(1-ze^{i\varphi})^{-\gamma}(1-ze^{-i\varphi})^{-\gamma}$. The series converge uniformly on compact subintervals of $0\le z<1$, and the odd terms integrate to zero.

To find the coefficient of $z^{2j}$, apply $\Delta^j$ at zero. Since $\Delta |x|^a=a(a+n-2)|x|^{a-2}$ away from zero,
\begin{align*}
 \left.\Delta^j|x-\theta|^{-2\gamma}\right|_{x=0}
 &=4^j(\gamma)_j(1-\alpha/2)_j\,,\\
 \left.\Delta^j|x|^{2j}\right|_{x=0}
 &=4^j j!(n/2)_j\,.
\end{align*}
Taking the ratio and substituting $z=e^{-|t|}$ in~\eqref{eq:kernel} proves~\eqref{cl:exp} for $t\ne0$. Monotone convergence and $K\in L^1$ give convergence in $L^1$.

Fix $\beta<\lambda<\gamma$. For~\eqref{wt:common} on the line take $h\in C_c^\infty(\R)$ and $0\le\tau\le1$. For uniqueness translate the point in question to zero, take $\tau=1$ and let $h$ be a polynomially bounded solution of $\mathcal J h=0$ with $h(0)=h'(0)=0$. Then $h'$ and $h''$ also have polynomial growth by the observation following~\eqref{cl:sec}.

On the two half-lines use the outward coordinates $h_\pm(t)=h(\pm t)$ for $t>0$, and similarly for the coefficients. We take all convolutions on $\R$ before restriction. Integrals and squared norms then include both half-lines, and primes denote outward derivatives. In either setting put
\begin{equation*}
 D=\lambda^2-\beta^2,\qquad D_j=q_j^2-\lambda^2,\qquad
 a_\tau=\tau a,\qquad B=\tau\sqrt{d_0}\,b.
\end{equation*}
The factor $\sqrt{d_0}$ makes the two coupling coefficients equal. Since $q_0=\gamma$ is closest to $\lambda$, we separate the first term $w$ from the remainder $Z$ by setting
\begin{equation}\label{cp:normalization}
 \begin{aligned}
 u&=e^{-\lambda t}h,\qquad F=Bu,\qquad
 Z_j=e^{-\lambda t}\big[G_{q_j}*(Bh)\big],\\
 w&=Z_0,\qquad Z=\sum_{j\ge1}\frac{d_j}{d_0}Z_j,\qquad
 P_1=-e^{-\lambda t}\mathcal J_\tau h.
 \end{aligned}
\end{equation}
On the half-lines the weight is applied after restriction. By~\eqref{cl:exp},
\begin{equation}\label{cp:convolution}
 B(w+Z)=\tau^2e^{-\lambda t}b[K*(bh)],\qquad
 -Z_j''-2\lambda Z_j'+D_jZ_j=F.
\end{equation}
The expansion may be integrated term by term since $K*|bh|$ is finite. Taking $j=0$ in the second identity and using~\eqref{eq:deform}, we obtain
\begin{equation}\label{cp:system}
 \begin{aligned}
 P_1&=u''+2\lambda u'+(D+a_\tau)u+Bw+BZ,\\
 P_2&=w''+2\lambda w'-D_0w+Bu=0.
 \end{aligned}
\end{equation}

The functions $u,Z_j$ belong to $H^2$ in either setting, by the exponential decay of $G_{q_j}$ with $q_j>\lambda$ on the line and the polynomial bounds before weighting on the half-lines. At the two finite endpoints,
\begin{equation}\label{cp:traces}
 u_\pm(0)=u_\pm'(0)=0,\qquad
 Z_{j,+}(0)=Z_{j,-}(0),\qquad
 Z_{j,+}'(0)+Z_{j,-}'(0)=-2\lambda Z_{j,+}(0).
\end{equation}
The last two identities follow from continuity of the unweighted convolution and its first derivative. Thus the boundary terms $Z_j(0)(Z_j'(0)+\lambda Z_j(0))$ cancel upon summation. Testing the second equation in~\eqref{cp:convolution} by $Z_j$ gives
\begin{equation}\label{cp:young}
 \int Z_j F=\|Z_j'\|_2^2+D_j\|Z_j\|_2^2,\qquad
 D_j\|Z_j\|_2\le\|F\|_2.
\end{equation}
The full convolution and the sum with the first term removed are controlled by the respective moments
\begin{equation}\label{cp:moments}
 R_\lambda=\int_\R e^{-\lambda t}K(t)\dd t=\sum_{j\ge0}\frac{d_j}{D_j},
 \qquad Q=\sum_{j\ge1}\frac{d_j}{d_0D_j}
          =\frac{R_\lambda}{d_0}-\frac1{D_0}.
\end{equation}
It follows that $\sum_{j\ge1}(d_j/d_0)\|Z_j\|_2\le Q\|F\|_2$. By Cauchy--Schwarz and~\eqref{cp:young},
\begin{equation}\label{rot:remainder}
 \frac1Q\|Z\|_2^2\le\sum_{j\ge1}\frac{d_j}{d_0}D_j\|Z_j\|_2^2
 =\int ZF-\sum_{j\ge1}\frac{d_j}{d_0}\|Z_j'\|_2^2.
\end{equation}
Indeed, for finite sums the first inequality follows by using the weights $d_j/(d_0D_j)$. Both sums of squares converge since their sum is bounded by $Q\|F\|_2^2$ by~\eqref{cp:young}.

\subsubsection*{Reduction to an integral inequality}

Let $\Phi=(\Phi_1,\Phi_2)$, with each component a linear combination of $u,u',w,w'$ with coefficients depending only on $n,\alpha$. Since~\eqref{cp:young} with $j=0$ gives
\begin{equation*}
 \|w'\|_2^2+D_0\|w\|_2^2=\int wBu\le\|B\|_\infty\|w\|_2\|u\|_2,
\end{equation*}
we have $\|\Phi\|_2\le C\|u\|_{H^1}$ by~\eqref{wt:coefficients}. It suffices to choose $\lambda$ and $\Phi$ so that
\begin{equation}\label{cp:goal}
 \mathcal I:=\int (P_1,P_2)\cdot\Phi\ge \nu_*\|u\|_{H^1}^2,\qquad \nu_*=\nu_*(n,\alpha)>0.
\end{equation}
Indeed, $P_2=0$, so $\mathcal I\le C\|P_1\|_2\|u\|_{H^1}$. On the line $P_1=P_{\lambda,\tau}u$ and density gives~\eqref{wt:common}. On the two half-lines $P_1=0$ and hence $h=0$. The only test that will require a common global minimum is the one for $n=3$ and $4/5<\alpha<2$.

The choice of test depends on which of the two moments in~\eqref{cp:moments} we estimate. Set
\begin{equation*}
 \alpha_n=\begin{cases}4/5&\text{if }n=3,\\3/2&\text{if }n\ge4.\end{cases}
\end{equation*}
For $0<\alpha\le\alpha_n$ we estimate $w+Z$ using $R_\lambda$. For $\alpha_n<\alpha<2$ we retain the equation for $w$ and estimate $Z$ using $Q$. Appendix~\ref{app:whole} supplies the bounds for these choices.

\subsection{Testing the first equation}\label{sec:scalar}

Assume $0<\alpha\le\alpha_n$. For $M<k<2\lambda$ take $\Phi=(u'+ku,0)$.
For a related multiplier see the proof of~\cite[Lemma~3.2]{ADKRWY}. We shall use the last two bounds in~\eqref{wt:coefficients} to estimate the terms containing $B'$ and the boundary values of $Z_j'$.

For $q>\lambda$ put
\begin{equation*}
 \vartheta_\lambda(q)=
 \begin{cases}
  1/128&\text{if }q\le2\lambda\,,\\
  1/64&\text{if }q>2\lambda\,,
 \end{cases}
 \qquad
 T_\lambda=\sum_{j\ge0}\frac{d_j}{q_j^2}\vartheta_\lambda(q_j)\,.
\end{equation*}
Since $\sum_{j\ge0}d_j/q_j^2=\kappa$, we have $T_\lambda\le\kappa/64$.

By Appendix~\ref{app:whole} we may choose $\beta<\lambda<\gamma$ so that, with $k=17\lambda/9>M$,
\begin{align}
 4k(k-M)&>C_d H R_\lambda/J_0\,,\label{wt:line}\\
 (2\lambda-k)\lambda&>H(\beta+1)T_\lambda/J_0\,.\label{wt:half}
\end{align}
Using $Bu'=F'-B'u$ and integrating by parts in~\eqref{cp:system}, we find
\begin{align}
 \mathcal I
 ={}&(2\lambda-k)\|u'\|_2^2+kD\|u\|_2^2\notag\\
 &+\int(ka_\tau-a_\tau'/2)u^2+\int(w+Z)(kF+F'-B'u)\,.\label{wt:identity}
\end{align}
Combining~\eqref{cp:young} with Lemma~\ref{lem:weighted-trace} for $\eta=35/9=2+k/\lambda$, we get
\begin{equation*}
 \int Z_j(kF+F')\ge kD_j\|Z_j\|_2^2
 -\frac{\vartheta_\lambda(q_j)}{\lambda q_j^2}\|B\|_\infty^2\|u'\|_2^2.
\end{equation*}
Completing the square in $Z_j$ and summing with weights $d_j/d_0$ over $j\ge0$ yields in either setting
\begin{equation}\label{wt:complete}
 \begin{aligned}
 \int(w+Z)(kF+F'-B'u)
 &\ge-\frac{R_\lambda}{4kd_0}\|B'u\|_2^2
      -\frac{T_\lambda}{\lambda d_0}\|B\|_\infty^2\|u'\|_2^2\\
 &=-\tau^2\left(\frac{R_\lambda}{4k}\|b'u\|_2^2
      +\frac{T_\lambda}{\lambda}\|b\|_\infty^2\|u'\|_2^2\right).
 \end{aligned}
\end{equation}
The passage to the limit follows from~\eqref{cp:young} and $F\in H^1$. By~\eqref{wt:coefficients} and $\tau^2\le\tau$, the coefficients of $a_\tau u^2$ and $u'^2$ in the resulting lower bound for~\eqref{wt:identity} are at least
\begin{equation*}
 k-M-\frac{C_d H R_\lambda}{4kJ_0}
 \quad\text{and}\quad
 2\lambda-k-\frac{H(\beta+1)T_\lambda}{\lambda J_0},
\end{equation*}
respectively. Both are positive by~\eqref{wt:line} and~\eqref{wt:half}. Since $kD>0$, this proves~\eqref{cp:goal} without any assumption on the minima.

\subsection{Testing both equations}\label{sec:coupled}\label{sec:rotation}

Suppose $\alpha_n<\alpha<2$, with $\alpha_3=4/5$ and $\alpha_n=3/2$ for $n\ge4$. The difficulty with~\eqref{wt:complete} is that
\begin{equation*}
 R_\lambda\ge\frac{d_0}{\gamma^2-\lambda^2}
 \ge\frac{d_0}{\gamma^2-\beta^2}\longrightarrow\infty
 \qquad\text{as }\alpha\uparrow2.
\end{equation*}
We therefore keep $w$ in~\eqref{cp:system} and estimate only $Z$ by its moment $Q$. We choose
\begin{equation}\label{cp:lambda}
 \lambda^2=\frac{\beta^2+\gamma^2}{2},\qquad
 D=D_0=\frac{\gamma^2-\beta^2}{2}.
\end{equation}
The two diagonal terms $Du$ and $-Dw$ then cancel when we test the first equation by $w$ and the second by $u$.

\subsubsection*{Comparison of the two components}

We compare $W$ with $v$ after normalizing $v$ by the upper bound in~\eqref{eq:tangent-upper}. For either solution $(v,W)$ of~\eqref{cl:profile}, set
\begin{equation*}
 A_0^{2p-2}=\frac{H(\beta+1)}{J_0},\quad
 C_0=\sqrt{d_0/p}\,A_0^{p-1},\quad
 X=\frac{v}{A_0},\quad Y=\frac{W}{\sqrt{d_0/p}\,A_0}.
\end{equation*}
In particular, $C_0^2=\beta(\beta+1)d_0/J_0$. By Proposition~\ref{prop:tangent} and~\eqref{wt:coefficients},
\begin{equation}\label{cp:derivatives}
 0<X\le1,\quad 0\le B\le\sqrt p\,C_0,\quad
 |B'|\le\ell B,\quad |a_\tau'|\le 2M a_\tau.
\end{equation}
Writing $K_+=K-d_0G_\gamma$, we have
\begin{equation*}
 -X''+\beta^2X=C_0 YX^{p-1},\quad
  Y_\gamma=C_0G_\gamma*X^p,\quad
  Y-Y_\gamma=\frac{C_0}{d_0}K_+*X^p.
\end{equation*}
Integrating $X''-\beta^2X\le0$ from $t$ in both directions gives
$X(t+r)+X(t-r)\le2X(t)\cosh(\beta r)$ for $r\ge0$. Since $X^p\le X$ and $K_+$ is even,
\begin{equation}\label{cp:potential-tail}
 Y(t)-Y_\gamma(t)\le\frac{C_0 X(t)}{d_0}\int_\R K_+(r)\cosh(\beta r)\dd r
 \le C_0 Q X(t).
\end{equation}
For $0<\varrho\le1$ we compute
\begin{align*}
 &(-\partial_t^2+\gamma^2+\varrho C_0X^{p-1})(Y_\gamma-\varrho X)\\
 &\qquad=C_0(1-\varrho^2)X^p-\varrho(2DX+C_0X^{p-1}(Y-Y_\gamma)).
\end{align*}
The right side is nonpositive if $C_0(1-\varrho^2)\le2\varrho D$. In this case subtract $\epsilon\cosh(\gamma t)$ from $Y_\gamma-\varrho X$, apply the maximum principle on large intervals and let $\epsilon\downarrow0$. Since $Y_\gamma-\varrho X$ is bounded, we obtain
\begin{equation}\label{cp:comparison}
 Y_\gamma\le\varrho X\qquad\text{whenever }C_0(1-\varrho^2)\le2\varrho D\,.
\end{equation}
Taking $\varrho=1$ and using $pW\ge J_0v^p$ for the lower bound yields
\begin{equation}\label{cp:potential}
 \frac{\beta(\beta+1)}{C_0}X^p\le Y\le(1+C_0Q)X.
\end{equation}
Both inequalities pass by convexity to the interpolants
$X_s=V_s/A_0$ and $Y_s=U_s/(\sqrt{d_0/p}\,A_0)$. We use the equations for $X,Y$ only at the two endpoints.

\subsubsection*{The test for $n\ge4$}

Here $\beta\ge1$ and $0<\delta\le1/4$. We add a multiple of $w$ to the test for the first equation and the same multiple of $u$ to the test for the second. This cancels the terms in $Duw$ and gives positive terms in $Bu^2$ and $Bw^2$. Put
\begin{equation*}
 \chi=1/\beta,\qquad \nu=1-\chi,\qquad
 \theta=2-\chi,\qquad k=\beta\theta/2=\beta-1/2.
\end{equation*}
We take
\begin{equation*}
 \Phi=\big(u'+ku+\theta w,\ \theta u-(k+3/2)w\big).
\end{equation*}
To compare $\theta B(u^2+w^2)$ with the mixed term in $uw$, write
\begin{equation*}
 \sigma=\frac{a}{\sqrt{d_0}\,b},\qquad
 B_*=(\beta+1)\sqrt{H\gamma}.
\end{equation*}
Thus $a_\tau=\sigma B$ even at $\tau=0$. We first note that
\begin{equation}\label{cp:moment}
 \frac{d_0}{J_0}\le\gamma(\beta+1),\qquad
 Q\le Q_*:=\frac{3\delta}{5(\beta+1)}\,.
\end{equation}
By the formulas for $d_0$ and $J_0$,
\begin{equation*}
 \frac{d_0}{J_0\gamma(\beta+1)}
 =\frac{4^\delta\Gamma(\beta+2-\delta)}{\Gamma(\beta+2)\Gamma(1-\delta)}\,.
\end{equation*}
The right side is nonincreasing in $\beta$ by logarithmic convexity of the Gamma function. At $\beta=1$ it is $4^\delta(1-\delta)(1-\delta/2)\le1$ since $\log4<3/2$. The bound for $Q$ follows from~\eqref{rot:tail} with $\beta\ge1$ and $\delta\le1/4$.

By~\eqref{cp:derivatives} and~\eqref{cp:moment}, $B\le\sqrt p\, C_0\le B_*$. Moreover,~\eqref{cp:potential} gives
\begin{equation*}
 \frac{J_0}{p}V_s^p\le U_s\le\sqrt{d_0/p}\,(1+C_0Q)V_s .
\end{equation*}
Multiply by $(p-1)V_s^{p-2}$ and integrate in $s$. Since $\int_0^1V_s^{2p-2}\dd s\ge b^2$, we obtain
\begin{equation}\label{cp:sigma}
 \frac{\ell B}{H\gamma(\beta+1)}\le\sigma\le
 \frac{\ell}{\beta}\left(\frac1{\sqrt p}+\frac{B_*Q_*}{p}\right).
\end{equation}

By~\eqref{cp:traces}, the boundary terms from testing $P_2$ by $w$ cancel between the two half-lines. Integrating by parts and using $D=D_0$, we obtain
\begin{align}
 \mathcal I={}&\int\big[(2\lambda-k)u'^2+(k+3/2)w'^2-2\theta u'w'\big]
      +D\int\big[ku^2+(k+3/2)w^2\big]\notag\\
 &+\int\big[(ka_\tau-a_\tau'/2)u^2+\theta B(u^2+w^2)+(\theta\sigma-3/2)Buw\big]\notag\\
 &+\int Bu'w+\int Z\big[kF+B(u'+\theta w)\big].\label{cp:identity}
\end{align}
Completing the square in $Z$ at this stage would reduce the coefficient of $u'^2$ by $QB^2/(4k)$. For fixed $\delta$ the upper bound $Q_*B_*^2/(4k)$ grows like $\beta^2$, while $2\lambda-k$ grows only like $\beta$. In both integrals on the last line of~\eqref{cp:identity} we therefore write
\begin{equation}\label{cp:high}
 Bu'=\chi Bu'+\nu(F'-B'u).
\end{equation}
The terms with $F'$ combine to give $\nu\int(w+Z)F'$. Since $\nu\ge0$, we can use the lower bound
\begin{equation}\label{cp:reflection}
 \int(w+Z)F'\ge-\frac{2\lambda}{5}\sum_{j\ge0}\frac{d_j}{d_0}\|Z_j'\|_2^2
     -\frac{\kappa\|B\|_\infty^2}{16\lambda d_0}\|u'\|_2^2.
\end{equation}
This follows by summing~\eqref{wt:both-sides} with $\eta=12/5$, $\vartheta=1/16$ and weights $d_j/d_0$, since $\sum_{j\ge0}d_j/q_j^2=\kappa$. As $\lambda\le5\beta/4$ we have $k>2\nu\lambda/5$. Hence~\eqref{rot:remainder} gives
\begin{equation*}
 k\int ZF-\frac{2\nu\lambda}{5}\sum_{j\ge1}\frac{d_j}{d_0}\|Z_j'\|_2^2
 \ge\frac{k}{Q}\|Z\|_2^2.
\end{equation*}

It remains to complete the squares in $Z$ and $w'$. Put $\xi=b'/b$, so $B'=\xi B$. Write $m$ for the coefficient of $w'^2$ and $G$ for the coefficient of $u'^2$ left after completing the square in $w'$. Thus
\begin{equation}\label{cp:gradient}
 m=k+\frac32-\frac{2\nu\lambda}{5},\qquad
 G=2\lambda-k-\frac{\theta^2}{m}
       -\frac{\nu\kappa\|B\|_\infty^2}{16\lambda d_0}.
\end{equation}
Define the quadratic form
\begin{align}
 \mathcal Q(u,u',w)={}&G u'^2+B\big\{[\theta+(k-M)\sigma]u^2+\theta w^2
       +(\theta\sigma-3/2-\nu\xi)uw+\chi u'w\big\}\notag\\
 &-\frac{QB^2}{4k}(\chi u'+\theta w-\nu\xi u)^2.\label{cp:squares}
\end{align}
Using $ka_\tau-a_\tau'/2\ge(k-M)\sigma B$ and completing the squares in $Z$ and $w'$ gives
\begin{equation*}
 \mathcal I\ge D\int\big[ku^2+(k+3/2)w^2\big]
       +m\int(w'-\theta u'/m)^2+\int\mathcal Q(u,u',w).
\end{equation*}
Appendix~\ref{app:coupling} proves that $\mathcal Q$ is nonnegative and that the coefficient of $u'^2$ is bounded below by a positive constant depending only on $n,\alpha$. Completing the square in $u'$ therefore gives $\mathcal Q\ge \nu_*(u'+b_1u+b_2w)^2$ for some $\nu_*>0$, with $b_1,b_2$ bounded by~\eqref{cp:derivatives} and~\eqref{cp:sigma}. The term multiplied by $D$ controls $u$ and $w$ in $L^2$. This proves~\eqref{cp:goal}.

\subsubsection*{The test for $n=3$}

Here $\beta=1/2$, $0<\delta<3/5$, $p=5-2\delta$ and $D=\delta(1+\delta)/2$. The preceding choice would give $k=\theta=0$ and $\nu=-1$. In particular, multiplying~\eqref{cp:reflection} by $\nu$ would give an upper bound where we need a lower bound. We instead choose a test for which the boundary terms containing $w'(0)$ cancel.

The choice of coordinates is suggested by the limiting case $\alpha=2$. In that case $d_0=2\beta|\Sn|$ and the proportionality $W=\sqrt{d_0/p}\,v$ gives $\sqrt{d_0}\,G_\beta*(bh)=h/\sqrt p$ for differences of solutions (see Section~\ref{cl:alpha-two}). We take $(\sqrt p,1)$ as the first coordinate direction. Put
\begin{equation*}
 f=\frac{p}{p+1},\qquad g=\frac1{p+1},\qquad \zeta=f-g,\qquad
 e=(\sqrt f,\sqrt g),\quad e_*=(-\sqrt g,\sqrt f).
\end{equation*}
Write $(u,w)=xe+ye_*$. Since $u=\sqrt f\,x-\sqrt g\,y$, on each half-line~\eqref{cp:traces} gives
\begin{equation}\label{rot:half}
 x(0)=y(0)/\sqrt p,\qquad x'(0)=y'(0)/\sqrt p.
\end{equation}
We take
\begin{equation*}
 \Phi=e(x'+x)-e_*(y+y'/p).
\end{equation*}
By~\eqref{rot:half} the boundary term $-(x'(0)^2-y'(0)^2/p)/2$ vanishes on each half-line. Testing the differential terms by $x$ and $-y$ leaves at zero
\begin{equation*}
 -x(x'+\lambda x)+y(y'+\lambda y)=\zeta w(w'+\lambda w).
\end{equation*}
The sum of these two endpoint contributions vanishes by~\eqref{cp:traces}.

It remains to control the mixed terms in the interior. Since $D=D_0$, the matrix of the local terms of order zero in~\eqref{cp:system} is
\[
 \begin{pmatrix}D+a_\tau&B\\ B&-D\end{pmatrix}.
\]
In the basis $e,e_*$ its entries are
\begin{equation}\label{rot:matrix}
 \begin{aligned}
 B_{11}&=\zeta D+fa_\tau+2\sqrt{fg}\,B,\qquad B_{22}=-\zeta D+ga_\tau-2\sqrt{fg}\,B,\\
 B_{12}&=-2\sqrt{fg}\,D+\zeta B-\sqrt{fg}\,a_\tau.
 \end{aligned}
\end{equation}
The coefficient of $x^2$ after integration by parts is $B_{11}-B_{11}'/2$. By~\eqref{cp:derivatives} with $M=1$ and $\ell\le2$ we have
\[
 B_{11}-B_{11}'/2\ge\zeta D.
\]
Since $D\to0$ as $\alpha\uparrow2$, we need a corresponding bound on $B_{12}$. The cancellation between $\zeta B$ and $\sqrt{fg}\,a_\tau$ depends on how close $Y$ is to $X$. We therefore sharpen~\eqref{cp:potential}.
In Appendix~\ref{app:orthogonal} we prove the bounds
\begin{equation}\label{rot:scalar}
 C_0^2\le\frac3\pi<1,\qquad C_0\le\frac34(1+2\delta),\qquad Q\le\frac34D\,.
\end{equation}
In particular, $C_0Q\le Q\le9/25<3/8$. It follows that
\begin{equation*}
 \frac{C_0^2Q(2-C_0Q)}{1-C_0Q}=C_0^2Q\left(1+\frac1{1-C_0Q}\right)
 <\frac{3D}{4}\left(1+\frac85\right)<2D\,.
\end{equation*}
We can therefore take $\varrho=1-C_0Q$ in~\eqref{cp:comparison}. Adding~\eqref{cp:potential-tail} gives $Y\le X$.

For the reverse estimate set
\begin{equation*}
 s_*=(1+2\delta)^2,\qquad k_*=\frac1{1+2\delta}-\frac{C_0Q}2>0\,.
\end{equation*}
Then~$s_*\beta^2=\gamma^2$ and~$s_*k_*(k_*+C_0Q)\le1$. Differentiating~$X^{s_*}$ and discarding~$-s_*(s_*-1)X^{s_*-2}|X'|^2$, we find
\begin{equation*}
 (-\partial_t^2+\gamma^2)X^{s_*}\le s_*C_0X^{p+s_*-2}Y\,.
\end{equation*}
On the open set where~$k_* X^{s_*}>Y_\gamma$ we have~$Y\le(k_*+C_0Q)X$. Hence
\begin{equation*}
 (-\partial_t^2+\gamma^2)(k_*X^{s_*}-Y_\gamma)
 \le C_0X^p\big[s_*k_*(k_*+C_0Q)X^{s_*-1}-1\big]\le0\,.
\end{equation*}
The same maximum principle gives~$Y_\gamma\ge k_*X^{s_*}$. Together with~$pW\ge J_0v^p$ this proves
\begin{equation}\label{rot:comparison}
 \max\left\{\frac{3}{4C_0}X^p,\,k_*X^{s_*}\right\}\le Y\le X\,.
\end{equation}

Again~\eqref{rot:comparison} holds for $X_s,Y_s$ by convexity. For $s\in[0,1]$ put
\begin{equation*}
 z=\tau C_0 X_s^{p-1},\qquad L=Y_s/X_s,\qquad
 \langle\,\cdot\,\rangle=\int_0^1(\,\cdot\,)\dd s.
\end{equation*}
Then
\begin{equation}\label{rot:averages}
 B=\sqrt p\,\langle z\rangle,\qquad
 a_\tau=(p-1)\langle Lz\rangle.
\end{equation}
Substituting~\eqref{rot:averages} gives
\begin{equation}\label{rot:smallratio}
 \mu=\zeta z(1-L),\qquad B_{12}=\sqrt p\,\langle\mu-2gD\rangle,\qquad
 -B_{22}=\langle\zeta D+z+\mu\rangle.
\end{equation}
Hence it suffices to estimate $z(1-L)$. Set $\eta_*=(s_*-1)/(p-1)=2\delta(1+\delta)/(2-\delta)$. Since $\tau\le1$,~\eqref{rot:comparison} gives
\begin{equation}\label{rot:domain}
 0\le z\le C_0,\qquad
 \max\left\{\frac{3z}{4C_0^2},\,k_*(z/C_0)^{\eta_*}\right\}
  \le L\le 1.
\end{equation}
We claim that
\begin{equation}\label{rot:gap}
 0\le z(1-L)\le \frac32\delta+\frac38D\,.
\end{equation}
Indeed, put~$k=\min\{k_*,1/(1+\eta_*)\}$. Since~$x(1-kx^{\eta_*})$ is increasing on~$[0,1]$, we find
\begin{equation*}
 z(1-L)\le C_0(1-k)=\max\left\{\frac{2C_0\delta}{1+2\delta}+\frac{C_0^2 Q}{2},\frac{C_0\eta_*}{1+\eta_*}\right\}\,.
\end{equation*}
For the first term use~\eqref{rot:scalar}. For the second use~$\eta_*/(1+\eta_*)=2\delta(1+\delta)/(2+\delta+2\delta^2)\le4\delta/3$ and~$C_0<1$.

Since $\zeta\le2/3$, estimate~\eqref{rot:gap} gives $0\le\mu\le\delta+D/4$. In particular $|B_{12}|\le C D$ uniformly in $z$.

Set $a_*=B_{11}(0)$ on the half-lines and $a_*=0$ on the line. Integration by parts in $\int B_{11}xx'$ leaves the boundary contribution
\begin{equation*}
 -\frac12 B_{11}(0)x(0)^2
 =-\frac{a_*}{2p}y(0)^2=\frac{a_*}{p}\int_0^\infty yy'\dd t
\end{equation*}
on each half-line. Keeping $-B_{22}yy'/p$ without integration by parts, we obtain
\begin{align}
 \mathcal I={}&\int\Big[(2\lambda-1)x'^2+(1-2\lambda/p)y'^2
 +(B_{11}-B_{11}'/2)x^2-B_{22}y^2\notag\\
 &\hspace{14mm}+B_{12}(x'y-xy'/p)+(a_*-B_{22})yy'/p\Big]\dd t\notag\\
 &+\int Z\big[F+B(\sqrt f\,x'+2\sqrt g\,y+\sqrt g\,y'/p)\big]\dd t.\label{rot:lower}
\end{align}
Using $B_{11}-B_{11}'/2\ge\zeta D$ as above, we are left with the integral containing $Z$. By~\eqref{rot:remainder} it is bounded below by
\begin{equation*}
 -\frac{Q}{4}\int B^2(\sqrt f\,x'+2\sqrt g\,y+\sqrt g\,y'/p)^2\dd t.
\end{equation*}
Define the quadratic form
\begin{align}
 \mathcal P_{z,L}={}&\zeta D x^2+(2\lambda-1)x'^2+(1-2\lambda/p)y'^2
       +(\zeta D+z+\mu)y^2\notag\\
 &+\sqrt p\,(\mu-2gD)(x'y-xy'/p)
       +(a_*+\zeta D+z+\mu)yy'/p\notag\\
 &-\frac{fQz^2}{4}(\sqrt p\,x'+2y+y'/p)^2.\label{rot:form}
\end{align}
By $B^2\le p\langle z^2\rangle$ and~\eqref{rot:smallratio}, we obtain $\mathcal I\ge\int\langle\mathcal P_{z,L}\rangle\dd t$.

\begin{lemma}\label{lem:rot-arithmetic}
For $0<\delta\le3/5$ and $(z,L)$ as in~\eqref{rot:domain}, the form~\eqref{rot:form} is positive definite in $(x,x',y,y')$ provided
\begin{equation}\label{rot:positive}
 0\le a_*\le\zeta D+\min\{pz,f(3+\delta)/2\}.
\end{equation}
\end{lemma}

The proof is given in Appendix~\ref{app:orthogonal}. On the line $a_*=0$, so~\eqref{rot:positive} is automatic. On the two half-lines we must bound the value of $B_{11}$ at zero in terms of $z$ at every point. This is where we use the common global minimum $c$ of $v_1,v_2$ at zero. Since $\tau=1$ and $V_s\ge c$, we have
\begin{equation*}
 z\ge z_{\min}:=\sqrt{d_0/p}\,c^{p-1}
 \qquad\text{for all }s,t.
\end{equation*}
By~\eqref{cl:profile}, $v_i''(0)\ge0$ and $\kappa\ge d_0/\gamma^2$,
\begin{equation*}
 \frac14\ge W_i(0)c^{p-2}\ge
 \frac{\kappa}{p}c^{2p-2}\ge \frac{z_{\min}^2}{\gamma^2}.
\end{equation*}
Thus $z_{\min}\le\gamma/2$. By~\eqref{rot:comparison}, $W_i(0)c^{p-2}\le z_{\min}$. Hence $a(0)\le(p-1)\min\{z_{\min},1/4\}$ and $B(0)=\sqrt p\,z_{\min}$. Formula~\eqref{rot:matrix} yields
\begin{equation*}
 a_*-\zeta D\le f\big[(p-1)\min\{z_{\min},1/4\}+2z_{\min}\big]
 \le\min\{pz_{\min},f(3+\delta)/2\}.
\end{equation*}
This proves~\eqref{rot:positive} for each $s,t$. For fixed $\delta>0$ the parameters in~\eqref{rot:domain} and~\eqref{rot:positive} vary in a compact set. Lemma~\ref{lem:rot-arithmetic} and orthogonality give, for some $\nu_\delta>0$,
\begin{equation*}
 \mathcal I\ge \nu_\delta\int(x^2+x'^2+y^2+y'^2)
 =\nu_\delta\big(\|u\|_{H^1}^2+\|w\|_{H^1}^2\big).
\end{equation*}
This proves~\eqref{cp:goal} also in dimension three and completes the proof of Proposition~\ref{prop:weighted-input}.\qed

\subsection{Classification by the minimum}\label{sec:rigidity}

Suppose $v$ is a nonconstant solution of~\eqref{cl:profile} with $0<\alpha<2$. If it attains its infimum, Proposition~\ref{prop:weighted-input}\textup{(ii)} identifies it, up to translation, with the periodic solution of the same minimum. In general this argument applies only to a limit of translates along a minimizing sequence. To compare $v$ with this limit we prove local uniqueness at fixed energy, following Jin, Liao and Xiong~\cite{JLX} and the integral formulation in~\cite[Section~3.1]{ADKRWY}.

We return to the difference equation~\eqref{cl:sec},
\[
 \mathcal J h=-h''+Ah-b\big(K*(bh)\big)=0.
\]
Both coefficients vary with the pair of profiles. We therefore need compactness for normalized differences as the two profiles approach one another.

\subsubsection*{Dimension and compactness of the weighted kernel}

Choose $\lambda$ as in Proposition~\ref{prop:weighted-input}. For the two-sided weights $\varpi(t)=e^{\pm\lambda|t|}$ denote the spaces $Y_\varpi,X_\varpi$ by $Y_\pm,X_\pm$, respectively. Their norms are
\[
 \|f\|_{Y_\pm}=\|e^{\pm\lambda|\cdot|}f\|_2,\qquad
 \|h\|_{X_\pm}=\sum_{i=0}^2\|h^{(i)}\|_{Y_\pm}.
\]
For these weights and for $\varpi(t)=e^{\pm\lambda t}$ we have
\begin{equation*}
 \frac{\varpi(t)}{\varpi(s)}\le e^{\lambda|t-s|},\qquad
 \|K*h\|_{Y_\varpi}\le\|e^{\lambda|\cdot|}K\|_1\|h\|_{Y_\varpi}.
\end{equation*}
The last kernel norm is finite by Lemma~\ref{lem:hartree-kernel}.

We shall divide differences of nearby profiles by their \(X_-\) norms. Local convergence alone could leave a zero limit if the mass of the normalized differences escaped to infinity. The compactness assertion below rules this out.

\begin{lemma}\label{lem:twodim}
The operator \(\mathcal J:X_-\to Y_-\) is onto and has a two-dimensional kernel.
Suppose two sequences of profiles with common positive lower and finite
upper bounds converge locally in \(C^2\). Let \(\mathcal J^{(j)}\) denote the operators
formed from the corresponding pairs and let \(\mathcal J\) be the operator formed from the two limiting profiles.
Every sequence \(h_j\in\ker \mathcal J^{(j)}\) of norm one in \(X_-\) has a subsequence
converging in \(X_-\) to a norm-one element of \(\ker \mathcal J\).
\end{lemma}

\begin{proof}
We first show that the operators $\mathcal J_\tau$ of~\eqref{eq:deform} are onto for the decaying weight. For $f\in Y_-$ split $f$ at zero. The part supported on the right
belongs to \(Y_{e^{-\lambda t}}\), the other to \(Y_{e^{\lambda t}}\).
Solve for the two parts by Proposition~\ref{prop:weighted-input}\textup{(i)}.
Both one-sided solution spaces embed into $X_-$. Adding the solutions gives surjectivity of $\mathcal J_\tau:X_-\to Y_-$ for every $\tau\in[0,1]$.

Choose a smooth function \(\chi\) equal to zero on \((-\infty,-1]\)
and to one on \([1,\infty)\). Write $[\mathcal J_\tau,\chi]h=\mathcal J_\tau(\chi h)-\chi\mathcal J_\tau h$. Applying the estimates of Proposition~\ref{prop:weighted-input}\textup{(i)} to \(\chi h\) with weight \(e^{-\lambda t}\) and to \((1-\chi)h\) with weight \(e^{\lambda t}\), we obtain
\begin{equation}\label{eq:cut}
 \|h\|_{X_-}\le C\bigl(\|\mathcal J_\tau h\|_{Y_-}
                    +\|[\mathcal J_\tau,\chi]h\|_{Y_+}\bigr).
\end{equation}
We claim that $[\mathcal J_\tau,\chi]:X_-\to Y_+$ is compact. For a kernel $R$ write
\begin{equation*}
 I_Rh(t)=b(t)\int_\R R(t-s)\big(\chi(t)-\chi(s)\big)b(s)h(s)\dd s\,.
\end{equation*}
Then $[\mathcal J_\tau,\chi]h=-2\chi'h'-\chi''h+\tau^2 I_Kh$. The first two terms are compact by the local compact embedding of $H^2$ into $H^1$. If $\chi(t)\ne\chi(s)$, then $|t|+|s|\le |t-s|+2$. Hence
\begin{align*}
 e^{\lambda|t|}|I_Rh(t)|
 &\le C\int_\R e^{\lambda|t-s|}|R(t-s)|e^{-\lambda|s|}|h(s)|\dd s\,,\\
 \|I_Rh\|_{Y_+}&\le C\|e^{\lambda|\cdot|}R\|_1\|h\|_{Y_-}\,.
\end{align*}
For $R\in C_c^\infty(\R)$ the integral kernel is bounded and supported in a bounded square. Approximating $K$ by such kernels in the last estimate proves the claim.

By compactness of the commutator and~\eqref{eq:cut}, the closed unit ball of the kernel is compact. Thus $\mathcal J_\tau:X_-\to Y_-$ is Fredholm. Since the operators are onto and depend continuously on $\tau$,
\begin{equation*}
 \dim\ker_{X_-}\mathcal J=\operatorname{ind}\mathcal J_0
 =\dim\operatorname{span}\{e^{\beta t},e^{-\beta t}\}=2\,.
\end{equation*}
Here we used $\lambda>\beta$.

For the second assertion the coefficients $a_j,b_j$ are uniformly bounded and converge locally uniformly. The same approximation shows that $[\mathcal J^{(j)},\chi]\to[\mathcal J,\chi]$ in operator norm. Pass to a subsequence with $h_j\rightharpoonup h$ in $X_-$. For $\zeta\in C_c^\infty(\R)$ we have
\begin{equation*}
 \int_\R\zeta b_j[K*(b_jh_j)]\dd t
 =\int_\R h_j b_j[K*(b_j\zeta)]\dd t,\qquad
 |b_j[K*(b_j\zeta)](t)|\le C_\zeta e^{-\gamma|t|}\,.
\end{equation*}
Since $\lambda<\gamma$, the second factor on the right converges in $Y_+$ by dominated convergence. Passing to the limit in $\mathcal J^{(j)}h_j=0$ gives $\mathcal J h=0$.

For fixed $h$, the weighted convolution bound and dominated convergence give $\mathcal J^{(j)}h\to\mathcal J h$ in $Y_-$. Applying~\eqref{eq:cut} to $h_j-h$ and using compactness of the limiting commutator, we obtain
\begin{equation*}
 \|h_j-h\|_{X_-}
 \le C\big(\|\mathcal J^{(j)}h\|_{Y_-}
       +\|[\mathcal J^{(j)},\chi](h_j-h)\|_{Y_+}\big)\longrightarrow0\,.
\end{equation*}
\end{proof}

\subsubsection*{Jacobi fields that preserve the energy to first order}
At a nonconstant profile the two-dimensional kernel contains $v'$. We show that the first variation of the energy is nonzero in every direction in the kernel independent of $v'$. The ordinary Wronskian need not be constant for a nonlocal equation, so we add the interaction across $t$. For related identities see Ao et al.~\cite{ODE}.

Let the two profiles coincide with $v$. Then $b=v^{p-1}$. Since $(v^p)'=pbv'$ is bounded, differentiation under the integral gives
\begin{equation*}
 W'=K*(bv'),\qquad \mathcal Jv'=0.
\end{equation*}
The equation for $v'$ and the bounds in~\eqref{cl:profile} show that $v'''$ is bounded. Thus $v'\in X_-$. For $u,h\in X_-$ set
\begin{align}
 \Omega_t(u,h)={}&u(t)h'(t)-u'(t)h(t) \notag\\
 &+\iint_{s<t<r}K(r-s)b(s)b(r)
       \bigl(u(s)h(r)-h(s)u(r)\bigr)\dd s\dd r .\label{eq:alternating}
\end{align}
The local Sobolev inequality gives $|u(s)|+|u'(s)|\le C e^{\lambda|s|}\|u\|_{X_-}$. Since $|s|+|r|\le r-s+2|t|$ for $s<t<r$, the absolute value of the integral in~\eqref{eq:alternating} is bounded by
\begin{equation*}
 C_t\|u\|_{X_-}\|h\|_{X_-}\int_0^\infty \ell e^{\lambda\ell}K(\ell)\dd\ell<\infty .
\end{equation*}

To define \(dE_v\), fix \(t\) in the right hand side of~\eqref{eq:sing-energy} and differentiate at \(v\) in a smooth, compactly supported direction. The resulting linear functional extends continuously to \(X_-\), as shown below. On the kernel of \(\mathcal J\) this extension is independent of the choice of \(t\).

\begin{lemma}\label{lem:pair}
On $\ker_{X_-}\mathcal J$ the form $\Omega_t$ is independent of $t$ and nondegenerate. For each fixed $t$, the first variation of~\eqref{eq:sing-energy} satisfies
\begin{equation}\label{eq:variation}
 dE_v(h)=\Omega_t(v',h).
\end{equation}
Consequently, at a nonconstant profile the only fields in this kernel
with \(dE_v(h)=0\) are multiples of \(v'\).
\end{lemma}

\begin{proof}
For $u,h\in X_-$ and $a_1<a_2$, integration by parts gives
\begin{equation}\label{eq:omega-integrated}
 \Omega_{a_2}(u,h)-\Omega_{a_1}(u,h)
 =\int_{a_1}^{a_2}(h\mathcal Ju-u\mathcal Jh)\dd t .
\end{equation}
Indeed, in the nonlocal term on the right the integral over $[a_1,a_2]^2$ vanishes by antisymmetry. The two remaining integrals give the difference of the interaction terms in~\eqref{eq:alternating} by Fubini's theorem. Thus on the kernel we may write $\Omega=\Omega_t$.

To prove nondegeneracy we use the pairing $\langle F,z\rangle=\int_\R Fz\,\dd t$ between $Y_+$ and $Y_-$. Let $u,h\in\ker_{X_-}\mathcal J$ and let $\chi$ be the cutoff used in~\eqref{eq:cut}. Since $\mathcal J(\chi u)=[\mathcal J,\chi]u\in Y_+$, we can pair this function with $h$. Integration by parts gives
\[
 \langle \mathcal J(\chi u),h\rangle=\int_\R\chi'(t)\Omega_t(u,h)\dd t
 =\Omega(u,h).
\]
For the integral term interchange \(s,r\) in one half of the double
integral and use \(\chi(r)-\chi(s)=\int_s^r\chi'(t)\dd t\) for \(s<r\).

Suppose \(\Omega(u,h)=0\) for all \(h\) in the kernel.
Then $F=\mathcal J(\chi u)$ annihilates the kernel.
Since $\mathcal J:X_-\to Y_-$ is onto, the functional $\mathcal Jz\mapsto\langle F,z\rangle$ is well defined and bounded by the open mapping theorem. Thus there is $q\in Y_+$ such that
\begin{equation*}
 \langle q,\mathcal Jz\rangle=\langle F,z\rangle\qquad(z\in X_-)\,.
\end{equation*}
By symmetry, $\mathcal J q=F$ in distributions. The weighted convolution estimate gives $q''\in Y_+$. The local $H^2$ estimate on intervals of length two, summed with the weights, gives $q'\in Y_+$ as well.

We can now use both weights in Proposition~\ref{prop:weighted-input}\textup{(i)}. First,
\begin{equation*}
 \chi u-q\in X_{e^{-\lambda t}},\qquad
 \mathcal J(\chi u-q)=0,\qquad\text{so }\chi u=q\,.
\end{equation*}
It follows that $u=q+(1-\chi)u\in X_{e^{\lambda t}}$. Injectivity for this weight gives $u=0$.

To verify~\eqref{eq:variation} at fixed $t$, write $f=v^p$ and $g=pbh$.
The variation of \(\Pi(t)\) in~\eqref{eq:sing-energy} is
\[
 \dot\Pi(t)=-\iint_{s<t<r}K'(r-s)
       \bigl(g(s)f(r)+f(s)g(r)\bigr)\dd s\dd r .
\]
For general $h\in X_-$ we use only this linear expression, since $v+\epsilon h$ may change sign far from $t$. In~\eqref{eq:alternating} we have $f'=pbv'$ and $g=pbh$. Integrating the term with $f'(s)$ in $s$ and the term with $f'(r)$ in $r$, we obtain
\begin{align*}
 &p^2\big(\Omega_t(v',h)-v'h'+v''h\big)\\
 &\quad=\iint_{s<t<r}K(r-s)\big(f'(s)g(r)-g(s)f'(r)\big)\dd s\dd r\\
 &\quad=f(t)(K*g)(t)
 +\iint_{s<t<r}K'(r-s)\big(f(s)g(r)+g(s)f(r)\big)\dd s\dd r\\
 &\quad=f(t)(K*g)(t)-\dot\Pi(t)\,.
\end{align*}
The terms at $s=t$ and $r=t$ give the two halves of the convolution. Since the variation of $W$ is $K*g/p$ and $v''=\beta^2v-Wb$, we conclude that
\begin{equation*}
 dE_v(h)=v'h'-\beta^2vh+Wbh+
 \frac{f(t)(K*g)(t)-\dot\Pi(t)}{p^2}=\Omega_t(v',h)\,.
\end{equation*}
To justify the integrations one may first restrict to \(r-s>\epsilon\).
The extra boundary has size \(O(\epsilon K(\epsilon))=o(1)\).
At infinity the exponential bound on $h$ and $\lambda<\gamma$ give absolute convergence. Together with~\eqref{eq:kernel-moment} near zero, these estimates bound the variation by $C_t\|h\|_{X_-}$. This proves~\eqref{eq:variation} on $X_-$ by density. For a nonconstant profile $v'\ne0$ in $\ker_{X_-}\mathcal J$. By Lemma~\ref{lem:twodim} and nondegeneracy of $\Omega$, the nullspace of $\Omega(v',\cdot)$ in this kernel is exactly $\operatorname{span}\{v'\}$.
\end{proof}

\subsubsection*{Local uniqueness at fixed energy}

The variation formula also applies to differences of two profiles. Suppose $v_{1,j},v_{2,j}$ converge locally in $C^2$ to the same solution $v$ of~\eqref{cl:profile} and, for some sequence $r_j>0$, we have $h_j=(v_{1,j}-v_{2,j})/r_j\to h$ in $X_-$. Then
\begin{equation}\label{eq:energy-difference}
 \frac{E(v_{1,j})-E(v_{2,j})}{r_j}\longrightarrow dE_v(h).
\end{equation}
Indeed, with $b_j$ the coefficient of the pair in~\eqref{cl:sec}, we have
\begin{equation*}
 g_j=\frac{v_{1,j}^p-v_{2,j}^p}{r_j}=pb_jh_j\longrightarrow pbh
 \quad\text{locally uniformly},\qquad |g_j(s)|\le C e^{\lambda|s|}.
\end{equation*}
Since $K e^{\lambda|\cdot|}\in L^1(\R)$, the potential difference divided by $r_j$ converges at each $t$ to $K*(bh)(t)$. For the interaction term, split the difference of the products into
\begin{equation*}
 g_j(s)v_{1,j}(r)^p+v_{2,j}(s)^p g_j(r)
\end{equation*}
after division by $r_j$. With $\ell=r-s$, integration in $s\in(t-\ell,t)$ gives the integrable majorant $C_t\ell e^{\lambda\ell}|K'(\ell)|$ by~\eqref{eq:kernel-moment} and exponential decay. This proves~\eqref{eq:energy-difference} by dominated convergence and local $C^1$ convergence of $h_j$.

\begin{lemma}\label{lem:equal-near}
Let $v_{1,j}$ and $v_{2,j}$ be solutions of~\eqref{cl:profile} converging locally in $C^2$ to a nonconstant solution $v$ of~\eqref{cl:profile}. If $E(v_{1,j})=E(v_{2,j})$ for every $j$, then for all large $j$ the two profiles differ by a translation tending to zero.
\end{lemma}

\begin{proof}
By Proposition~\ref{lem:profile-bound} and Lemma~\ref{lem:physical-energy}, both sequences are uniformly bounded and their energies tend to $E(v)<0$. They have a common positive lower bound. Indeed, if some translates along a subsequence tended to zero at the origin, \eqref{eq:profile-shift} would give local uniform convergence to zero. Since $|v_{i,j}'|\le\beta v_{i,j}$, the convergence would also hold in $C^1_{\mathrm{loc}}(\R)$. Their energies would tend to zero, a contradiction.

Choose $t_0$ with $v'(t_0)\ne0$. Local $C^1$ convergence allows us to translate each profile by a quantity tending to zero so that $v_{1,j}(t_0)=v_{2,j}(t_0)=v(t_0)$. If the translated profiles differ along a subsequence, put
\begin{equation*}
 r_j=\|v_{1,j}-v_{2,j}\|_{X_-},\qquad h_j=(v_{1,j}-v_{2,j})/r_j.
\end{equation*}
By~\eqref{cl:sec} and Lemma~\ref{lem:twodim}, a subsequence converges in $X_-$ to a norm-one element $h$ of $\ker\mathcal J$ with $h(t_0)=0$. Translation preserves energy, so~\eqref{eq:energy-difference} gives $dE_v(h)=0$. By Lemma~\ref{lem:pair}, $h$ is a multiple of $v'$, contrary to $v'(t_0)\ne0$ and $\|h\|_{X_-}=1$.
\end{proof}

\subsubsection*{Attainment of the infimum}

\begin{proposition}\label{prop:energy-orbit}
Let $0<\alpha<2$ and let $v$ be a nonconstant solution of~\eqref{cl:profile}. Then $c=\inf_{\R}v$ belongs to $(0,c_0)$ and $v$ is a translate of any solution $v_c$ given by Theorem~\ref{thm:exist}\textup{(i)} with $v_c(0)=\min_\R v_c=c$.
\end{proposition}

\begin{proof}
Lemma~\ref{lem:constant-order} gives $0<c<c_0$. Take $t_j$ such that $v(t_j)\to c$. By Corollary~\ref{cor:profile-compactness} and Lemma~\ref{lem:physical-energy}, after passing to a subsequence,
\begin{equation*}
 v(t_j+\cdot)\longrightarrow w\quad\text{in } C^2_{\mathrm{loc}}(\R),
 \qquad w(0)=\min_{\R}w=c,\qquad E(w)=E(v).
\end{equation*}
Both $w$ and $v_c$ have global minimum $c$ at zero. Their bounded difference solves~\eqref{cl:sec} and vanishes to first order there. By Proposition~\ref{prop:weighted-input}\textup{(ii)} it vanishes identically. In particular $w$ is nonconstant. Apply Lemma~\ref{lem:equal-near} to $v(t_j+\cdot)$ and $w$. For all sufficiently large $j$ there exists $\theta_j\to0$ such that
\begin{equation*}
 v(t_j+t)=w(t+\theta_j)=v_c(t+\theta_j)\qquad(t\in\R).
\end{equation*}
This proves the assertion.
\end{proof}

\section{Classification for even orders}\label{sec:classification}

We prove parts \textup{(ii)} and \textup{(iii)} of Theorem~\ref{thm:class}. Here $\alpha$ is even and the potential satisfies a differential equation of order $\alpha$. For $\alpha=2$ the profile and the potential are proportional. For higher even orders the values of $v$ and $v'$ at a point leave the initial data of the potential undetermined. We recover uniqueness by using the growth of solutions at both ends of the line. Reflection about critical points then gives periodicity.

Let $j_0$ be a positive integer with $\alpha=2j_0<n$. Write $D=d/dt$ and $q_j=\gamma+2j$ for $0\le j<j_0$. Set
\begin{equation*}
 C_\alpha=\frac{4^{j_0}\pi^{n/2}\Gamma(j_0)}{\Gamma(\gamma)},\qquad
 \mathcal D=\prod_{j=0}^{j_0-1}(-D^2+q_j^2).
\end{equation*}
In~\eqref{eq:multiplier} the two arguments $(\gamma+i\xi)/2$ and $(\gamma+\alpha+i\xi)/2$ differ by $j_0$. The recurrence for $\Gamma$ gives
\begin{equation}\label{cl:even-kernel}
 \widehat K_\alpha(\xi)=C_\alpha\prod_{j=0}^{j_0-1}(\xi^2+q_j^2)^{-1}.
\end{equation}
Since $\widehat G_q(\xi)=(\xi^2+q^2)^{-1}$, uniqueness of the Fourier transform yields
\begin{equation*}
 K_\alpha=C_\alpha G_{q_0}*\cdots*G_{q_{j_0-1}},\qquad
 \mathcal D W=\frac{C_\alpha}{p}v^p.
\end{equation*}
For bounded $v$ the convolution gives the unique bounded solution for $W$, since no nonzero linear combination of $e^{\pm q_jt}$ is bounded at both ends.

We shall use the following uniqueness result both here and in Section~\ref{sec:energy}.
\begin{proposition}\label{prop:two-data}
Suppose $\alpha=2$ or $\alpha=2j_0\ge4$ with $n\ge\alpha+4$. Two solutions of~\eqref{cl:profile} with the same value and first derivative at one point coincide on $\R$. At any such solution a radial Jacobi field of polynomial growth with $h(t_0)=h'(t_0)=0$ vanishes identically.
\end{proposition}

\subsection{The case \texorpdfstring{$\alpha=2$}{alpha = 2}}\label{cl:alpha-two}

Here $\gamma=\beta$ and~\eqref{cl:even-kernel} gives $K_2=C_2G_\beta$ with $C_2=(n-2)|\Sn|$. Put $a_n=(C_2/p)^{1/2}$ and $L_\beta=-D^2+\beta^2$. The equations
\begin{equation*}
 L_\beta v=Wv^{p-1},\qquad L_\beta W=a_n^2v^p
\end{equation*}
imply
\begin{equation*}
 (L_\beta+a_n v^{p-1})(W-a_n v)=0.
\end{equation*}
Fix $t_0$ and let $d$ be any solution of this homogeneous equation of at most polynomial growth. For $R>0$, set $M_R=\max\{|d(t_0-R)|,|d(t_0+R)|\}$ and $B_R(t)=M_R\cosh(\beta(t-t_0))/\cosh(\beta R)$. Then $B_R\ge |d|$ at the endpoints, and in the interval
\begin{equation*}
 (L_\beta+a_n v^{p-1})(B_R\pm d)=a_n v^{p-1}B_R\ge0\,.
\end{equation*}
By comparison, $|d(t_0)|\le M_R/\cosh(\beta R)\to0$. Taking $d=W-a_n v$, which is bounded, we conclude that $W=a_n v$. The identities $W=r^\beta V[u]$ and $v=r^\beta u$ then imply $V[u]=a_n u$. Thus $-\Delta u=a_n u^p$.

To obtain the same reduction for a polynomially bounded Jacobi field $h$, write $\eta=K*(v^{p-1}h)$ for the variation of $W$. At $W=a_n v$ the linearized system reads
\begin{equation*}
 L_\beta h=(p-1)a_n v^{p-1}h+v^{p-1}\eta,\qquad
 L_\beta\eta=pa_n^2v^{p-1}h\,.
\end{equation*}
Subtract $a_n$ times the first equation from the second. Then $(L_\beta+a_nv^{p-1})(\eta-a_n h)=0$. Since $h,\eta$ grow at most polynomially by the observation after~\eqref{cl:sec}, the same comparison implies $\eta=a_n h$. Uniqueness for the scalar initial value problems $L_\beta v=a_n v^p$ and $L_\beta h=pa_n v^{p-1}h$ proves Proposition~\ref{prop:two-data} for $\alpha=2$.

Put $U(s)=-\beta^2s^2/2+a_ns^{p+1}/(p+1)$. Multiplication of the scalar equation by $v'$ gives the first integral
\begin{equation}\label{cl:scalar-integral}
 \mathcal H:=\frac12(v')^2+U(v)=\mathrm{const}.
\end{equation}
Here $c_0=(\beta^2/a_n)^{1/(p-1)}$. Since $U'(s)=s(a_n s^{p-1}-\beta^2)$, the function $U$ decreases on $(0,c_0)$ and increases on $(c_0,\infty)$, with its unique minimum at $c_0$.

Suppose $v$ is nonconstant. By Lemma~\ref{lem:constant-order}, $0<c=\inf_\R v<c_0$. A limit of translates along a minimizing sequence has a minimum at zero by Corollary~\ref{cor:profile-compactness}. Passing to the limit in~\eqref{cl:scalar-integral} at zero gives
\begin{equation*}
 U(c_0)<\mathcal H=U(c)<U(0)=0.
\end{equation*}
Thus $U(M)=\mathcal H$ for a unique $M>c_0$ and $c\le v\le M$. On each arc where $c<v<M$ the derivative has constant sign, and the travel time between values $s_1<s_2$ is
\[
 \int_{s_1}^{s_2}\frac{\dd s}{\sqrt{2(U(c)-U(s))}}
 \qquad (c<s_1<s_2<M).
\]
Since $U'(c)<0<U'(M)$, the integrand is of order $(s-c)^{-1/2}$ at $c$ and $(M-s)^{-1/2}$ at $M$. Both endpoints are therefore reached in finite time. At each turning time $t_*$, $v''(t_*)=-U'(v(t_*))\ne0$. By uniqueness for the scalar equation, $v(t_*+s)$ and $v(t_*-s)$ coincide. The solution thus returns to $(c,0)$ after time
\[
 T(c)=\sqrt{2}\int_c^M\frac{\dd s}{\sqrt{U(c)-U(s)}} .
\]
There are no other turning points between successive visits to $c$, apart from the single maximum $M$. Hence $T(c)$ is the least period. After translating a minimum to zero we obtain the solution of Theorem~\ref{thm:exist}\textup{(i)} by Proposition~\ref{prop:two-data}.

\subsection{The case \texorpdfstring{$\alpha=2j_0\ge4$ and $n\ge\alpha+4$}{alpha = 2j0 >= 4 and n >= alpha + 4}}\label{cl:even}

We now assume $j_0\ge2$ and $n\ge\alpha+4$, so $1<p\le2$. We first prove Proposition~\ref{prop:two-data} under these assumptions.

\subsubsection*{The local system}
For two solutions $(v_i,W_i)$ of~\eqref{cl:profile}, recall the interpolants $V_s=(1-s)v_2+sv_1$ and $U_s=(1-s)W_2+sW_1$. The coefficients in~\eqref{cl:sec} are
\[
 A=\beta^2-(p-1)\int_0^1 U_s V_s^{p-2}\dd s,\qquad
 b=\int_0^1 V_s^{p-1}\dd s.
\]
We treat the difference $h=v_1-v_2$ and, when the profiles coincide, a Jacobi field $h$ in the same way. In both cases $\eta=K*(bh)$. Applying $\mathcal D$ to this identity gives the local system
\begin{equation}\label{cl:Q}
 -h''+Ah=b\eta,\qquad \mathcal D\eta=C_\alpha bh .
\end{equation}
The coefficient $A$ may change sign. We shall factor $-D^2+A$ into first order operators and use the resulting system to exclude any nonzero polynomially bounded solution with $h(t_0)=h'(t_0)=0$.

\subsubsection*{A positive supersolution}
To find a positive solution of $-\rho''+A\rho=0$ on the line, we first construct a supersolution from the two profiles. Put $S_i=W_i v_i^{p-2}$ and $w=\sqrt{v_1v_2}$. The bounds $V_s\ge sv_1$, $V_s\ge (1-s)v_2$ and the assumption $p-2\le0$ imply, for $0<s<1$,
\[
 U_s V_s^{p-2}=(1-s)W_2V_s^{p-2}+sW_1V_s^{p-2}
 \le (1-s)^{p-1}S_2+s^{p-1}S_1.
\]
Integration in $s$ gives $\beta^2-A\le(p-1)(S_1+S_2)/p$. Since $(p-1)/p\le1/2$, we compare this bound with the arithmetic mean of $S_1$ and $S_2$ that occurs in $w''/w$. Indeed, for $r_i=v_i'/v_i$ we have $w'/w=(r_1+r_2)/2$, so
\begin{equation*}
 \frac{w''}{w}
 =\tfrac12\left(\frac{v_1''}{v_1}+\frac{v_2''}{v_2}\right)
    -\tfrac14(r_1-r_2)^2
 =\beta^2-\tfrac12(S_1+S_2)-\tfrac14(r_1-r_2)^2\,.
\end{equation*}
Combining this identity with the lower bound for $A$, we obtain
\begin{equation}\label{cl:gs}
 \frac{-w''+Aw}{w}\ge \frac{2-p}{2p}(S_1+S_2)
                 +\tfrac14(r_1-r_2)^2\ge0\,.
\end{equation}
At $p=2$ with $v_1=v_2$ the right side can vanish identically. On any bounded interval $I$, however, the first Dirichlet eigenvalue is strictly positive. Indeed, for $f=w\psi$, we integrate by parts and apply the Poincar\'e inequality to obtain
\begin{align*}
 \int_I (|f'|^2+Af^2)
 &=\int_I w^2|\psi'|^2+\int_I\frac{-w''+Aw}{w}f^2\\
 &\ge \frac{\min_{\bar I} w^2}{\max_{\bar I} w^2}
       \frac{\pi^2}{|I|^2}\int_I f^2,\qquad f\in H^1_0(I).
\end{align*}
The Dirichlet problem $-\rho_j''+A\rho_j=0$ on $(-j,j)$ with boundary values one therefore has a unique solution, positive by the maximum principle. Normalize by $\rho_j(0)$. On each fixed bounded interval containing zero, the interior Harnack inequality bounds the normalized solutions above and away from zero uniformly for large $j$. The identity \(\rho_j''=A\rho_j\) then bounds the derivatives locally. A diagonal subsequence converges to a positive entire solution $\rho$ with $\rho(0)=1$.

To control the coefficients in the factorization, set $R=\rho'/\rho$. Then $R'+R^2=A\leq\beta^2$. If $R(t_1)<-\beta$, comparison with $y'=\beta^2-y^2$ starting at $R(t_1)$ would force $R$ to diverge to $-\infty$ in finite forward time. Applying the same argument to $-R(-t)$ excludes $R(t_1)>\beta$. Thus
\begin{equation*}
 -D^2+A=-(D+R)(D-R),\qquad |R|\le\beta\,.
\end{equation*}

\subsubsection*{A cyclic system and a conserved form}
The factorization of $-D^2+A$ gives two first order equations. Factoring $\mathcal D$ gives another $2j_0$. Set \(m=j_0+1\), \(N=2m\) and $F_{2j}=D-q_j$, $F_{2j+1}=D+q_j$ for $0\le j<j_0$. We order the coordinates so that only the last coupling can be negative. Set
\begin{equation*}
 x_1=h,\qquad x_2=(D-R)h,\qquad x_3=-\eta,\qquad
 x_{i+4}=F_i x_{i+3}\quad (0\le i\le 2j_0-2)\,.
\end{equation*}
In particular $(D+R)x_2=b x_3$. The last factor satisfies
\begin{equation*}
 F_{2j_0-1}x_N=
 (F_{2j_0-1}\cdots F_0)(-\eta)
 =(-1)^{j_0+1}\mathcal D\eta=(-1)^m C_\alpha bx_1.
\end{equation*}
Set
\begin{align*}
 (a_1,\ldots,a_N)&=(R,-R,q_0,-q_0,\ldots,q_{j_0-1},-q_{j_0-1}),\\
 (e_1,\ldots,e_N)&=(1,b,1,\ldots,1,C_\alpha b).
\end{align*}
Only the final coupling has a sign that depends on $m$. The resulting first order system is
\begin{equation}\label{cl:cycle}
 x_i'=a_ix_i+e_ix_{i+1}\quad(i<N),\qquad
 x_N'=a_Nx_N+(-1)^me_Nx_1\,.
\end{equation}
By~\eqref{cl:profile} there are constants $a^*,e_*,e^*$, depending on the chosen profiles, such that
\begin{equation*}
 \max_i |a_i(t)|\le a^*,\qquad 0<e_*\le e_i(t)\le e^*<\infty
 \quad(t\in\mathbb R).
\end{equation*}
For fixed $bh$, the potential equation in~\eqref{cl:Q} allows homogeneous exponential terms. In~\eqref{cl:sec} the potential is prescribed by
\begin{equation*}
 \eta=C_\alpha G_{q_0}*\cdots*G_{q_{j_0-1}}*(bh).
\end{equation*}
Distribute up to $2j_0-1$ derivatives among the factors, with at most two on each. Both \(G_q\) and \(G_q'\) decay exponentially, and $G_q''=q^2G_q-\delta_0$ is a finite signed measure with all polynomial moments. A polynomial bound of degree $d$ for $h,h'$ thus extends to all $x_i$.

The evolution matrix \(P(t,s)\) of~\eqref{cl:cycle}, defined by \(x(t)=P(t,s)x(s)\) and \(P(s,s)=I\), preserves a fixed nondegenerate skew form. We will use this form to relate the growth of solutions at the two ends of the line. Write $\mathcal D=\sum_{j=0}^{j_0}\mathfrak a_j D^{2j}$ and set
\begin{equation*}
 [f,g]_{\mathcal D}=\sum_{j=1}^{j_0}\mathfrak a_j\sum_{i=0}^{2j-1}(-1)^if^{(i)}g^{(2j-1-i)}.
\end{equation*}
When we differentiate the summand indexed by $j$, the interior terms cancel, leaving $\mathfrak a_j(fg^{(2j)}-f^{(2j)}g)$. For two solutions $(h_i,\eta_i)$ we thus have
\begin{align*}
 (h_1'h_2-h_1h_2')'&=b(h_1\eta_2-\eta_1h_2),\\
 C_\alpha^{-1}[\eta_1,\eta_2]_{\mathcal D}'&=b(\eta_1h_2-h_1\eta_2).
\end{align*}
The right sides cancel. Replacing $h'$ by $h'-Rh$ in the first form leaves it unchanged. In the coordinates $(\eta,\ldots,\eta^{(2j_0-1)})$ the matrix of $[\cdot,\cdot]_{\mathcal D}$ is invertible, since its antidiagonal entries are $(-1)^i\mathfrak a_{j_0}=(-1)^{i+j_0}$, $0\le i<2j_0$, with zeros beyond the antidiagonal. The change to $(x_3,\ldots,x_N)$ is constant, triangular and invertible. Thus for a fixed invertible skew matrix $J$ the evolution $P(t,s)$ of~\eqref{cl:cycle} satisfies
\begin{equation}\label{cl:skew-form}
 P(t,s)^tJ P(t,s)=J\qquad(s,t\in\mathbb R).
\end{equation}

\subsubsection*{Ordered minors and growth at both ends}
In the system~\eqref{cl:cycle} of dimension $2m$, the data $h(0)=h'(0)=0$ fix only $x_1(0)$ and $x_2(0)$. Polynomial growth at $-\infty$ will confine $x(0)$ to a subspace of dimension $m+1$. The two zero coordinates will then leave $m-1$ unknowns. Growth at $+\infty$ will impose $m-1$ orthogonality conditions. To show that these conditions determine the remaining unknowns, we need the signs of the minors of orders $m+1$ and $m-1$ of the evolution matrix.

\begin{lemma}\label{cl:exterior-positive}
For $k=m-1$ or $m+1$ there are constants $0<l<L$ independent of $s$ such that every minor formed from $k$ rows and $k$ columns of $P(s+1,s)$ in increasing order lies in $[l,L]$.
\end{lemma}

\begin{proof}
Let $M(t)$ be the matrix in~\eqref{cl:cycle} and $\mathbf e_1,\ldots,\mathbf e_N$ the standard basis. For $I=(i_1<\cdots<i_k)$ set $\mathbf e_I=\mathbf e_{i_1}\wedge\cdots\wedge\mathbf e_{i_k}$. In this basis the entries of $\bigwedge^k P(t,s)$ are the ordered minors in the statement, and its generator acts by
\begin{equation*}
 M^{[k]}\mathbf e_I
 =\sum_{\nu=1}^{k}\mathbf e_{i_1}\wedge\cdots\wedge
 (M\mathbf e_{i_\nu})\wedge\cdots\wedge\mathbf e_{i_k}.
\end{equation*}
The diagonal entry is $\sum_{\nu}a_{i_\nu}$. For $i>1$ the off-diagonal term in $M\mathbf e_i$ is $e_{i-1}\mathbf e_{i-1}$. Replacing $i$ by $i-1$ annihilates the wedge if the index is occupied. Otherwise the new wedge is in increasing order with coefficient $e_{i-1}>0$. For $i=1$ the replacement is $(-1)^m e_N\mathbf e_N$. Moving the new factor past the other $k-1$ factors leaves the coefficient
\begin{equation*}
 (-1)^m(-1)^{k-1}e_N=e_N,\qquad k=m-1,\ m+1.
\end{equation*}
Thus every allowed transition has coefficient at least $e_*$.

Identify each vertex with a circular binary word of length $N$ with $k$ occupied sites. An edge moves an occupied site one step back if the preceding site is vacant. Adjacent exchanges connect all words in the underlying undirected graph. The in-degree and out-degree count the $10$ and $01$ pairs and hence agree at each vertex. Contract the strongly connected components. Summing the degree balance over a source component shows that it has no outgoing edges in the resulting finite acyclic graph. Weak connectivity forces a single component.

Let $A_k$ be the adjacency matrix, with entry $(I,J)$ recording $J\to I$. Put $d_k=ka^*$ and $B_k(t)=M^{[k]}(t)+d_k\operatorname{Id}$. Then $B_k$ is nonnegative and $B_k(t)\ge e_*A_k$ entrywise. Comparing the terms in the iterated integral expansion of its evolution, we obtain
\begin{align*}
 e^{d_k}\bigwedge\nolimits^k P(s+1,s)
 &=\operatorname{Id}
   +\sum_{j\ge1}\int_{s<t_1<\cdots<t_j<s+1}
        B_k(t_j)\cdots B_k(t_1)\,dt_1\cdots dt_j\\
 &\ge\sum_{j\ge0}\frac{(e_* A_k)^j}{j!}
   =\exp(e_*A_k)\qquad\text{entrywise}.
\end{align*}
Strong connectivity makes every entry of the last matrix strictly positive. Its smallest entry times $e^{-d_k}$ is a uniform lower bound. For the upper bound we use $\|\bigwedge^k P(s+1,s)\|\le\exp(\sup_t\|M^{[k]}(t)\|)$ and the uniform coefficient bounds. We may take the same $l,L$ for both orders.
\end{proof}

The next lemma shows that $m-1$ singular values grow exponentially and $m-1$ decay exponentially. We need no estimate of this kind for the two middle singular values.

\begin{lemma}\label{cl:singular-gaps}
There are $C\ge1$ and $0<\theta<1$ such that, for each positive integer $r$ and each real $s$, the singular values $s_1\ge\cdots\ge s_N$ of $P(s+r,s)$ satisfy
\begin{equation*}
 s_{m-1}\ge C^{-1}\theta^{-r},\qquad s_{m+2}\le C\theta^r.
\end{equation*}
\end{lemma}

\begin{proof}
In either exterior power the evolution over $r$ units of time is a product of matrices with entries in $[l,L]$ by Lemma~\ref{cl:exterior-positive}. For one such factor $B$ and positive vectors $u,v$, we have
\begin{equation*}
 w_{ij}:=\frac{B_{ij}v_j}{\sum_a B_{ia}v_a}
       \ge\frac{l}{L}\frac{v_j}{\sum_a v_a},\qquad
 \frac{(Bu)_i}{(Bv)_i}=\sum_j w_{ij}\frac{u_j}{v_j}.
\end{equation*}
Subtract the common measure of mass $l/L$ from every row of weights. Each remainder is nonnegative with mass $\theta=1-l/L$. Hence the oscillation (maximum minus minimum) of the new quotients is at most $\theta$ times that of the original quotients.

Write $B_r\cdots B_1=M_r$ and let $w$ be its first column. After one factor the ratios of column $j$ to column $1$ lie in $[l/L,L/l]$ for every $j$. Applying the remaining $r-1$ factors leaves an oscillation of at most $(L/l)\theta^{r-1}$. For each $j$ choose $a_j$ between the extreme ratios. In dimension $d=\binom Nk$ the rank-one approximation $wa^t$ then satisfies
\begin{align*}
 |(M_r-wa^t)_{ij}|&\le (L/l)\theta^{r-1}w_i,\\
 s_2(M_r)&\le\|M_r-wa^t\|
 \le\sqrt d\,(L/l)\theta^{r-1}\|w\|
 \le C'\theta^{r-1}s_1(M_r).
\end{align*}
The second line follows from the minimax principle, the Frobenius norm bound and $\|w\|\le \|M_r\|$. For $P=P(s+r,s)$, the singular value decomposition on exterior powers implies
\begin{equation*}
 s_1(\bigwedge\nolimits^k P)=s_1\cdots s_k,\qquad
 s_2(\bigwedge\nolimits^k P)=s_1\cdots s_{k-1}s_{k+1}.
\end{equation*}
Taking $k=m-1$ and dividing the second equality by the first gives $s_m/s_{m-1}\le C'\theta^{r-1}$.

To estimate the singular values themselves, recall from~\eqref{cl:skew-form} that $P^{-1}=J^{-1}P^tJ$. With $C_J=\|J\|\|J^{-1}\|$, multiplication on the two sides by $J^{\pm1}$ changes each singular value by a factor in $[C_J^{-1},C_J]$. Thus
\begin{equation*}
 C_J^{-1}s_i(P)\le s_i(P^{-1})=\frac1{s_{N+1-i}(P)}
                  \le C_Js_i(P).
\end{equation*}
Since $N=2m$ and $s_m\ge s_{m+1}$, we have $s_m\ge C_J^{-1/2}$. By the ratio estimate, $s_{m-1}\ge C^{-1}\theta^{-r}$. The displayed inequality for $s_{m-1}$ then implies $s_{m+2}\le C\theta^r$ after enlarging $C$.
\end{proof}

\begin{lemma}\label{cl:cycle-zero}
Every polynomially bounded entire solution of~\eqref{cl:cycle} with $x_1(0)=x_2(0)=0$ vanishes.
\end{lemma}

\begin{proof}
For each positive integer $r$ set $P_-=P(0,-r)$ and $P_+=P(r,0)$. Let $U_r$ be the span of the first $m+1$ \emph{left} singular vectors of $P_-$ and $V_r$ the span of the first $m-1$ \emph{right} singular vectors of $P_+$. Expand $x(-r)$ in the right singular basis of $P_-$ and $x(0)$ in that of $P_+$. From $x(0)=P_-x(-r)$ and $x(r)=P_+x(0)$ we have
\begin{align*}
 \operatorname{dist}(x(0),U_r)
      &\le s_{m+2}(P_-)|x(-r)|\le C\theta^r |x(-r)|,\\
 |\operatorname{proj}_{V_r}x(0)|
      &\le s_{m-1}(P_+)^{-1}|x(r)|\le C\theta^r |x(r)|,
\end{align*}
by Lemma~\ref{cl:singular-gaps}. Along a common subsequence the orthogonal projections onto $U_r,V_r$ converge to projections onto planes $U,V$ of dimensions $m+1,m-1$. Both right sides tend to zero because the solution grows at most polynomially at either end. Hence
\begin{equation*}
 x(0)\in U,\qquad x(0)\perp V.
\end{equation*}

The dimensions alone do not settle whether a nonzero vector in $U\cap V^\perp$ can have its first two coordinates zero. We claim that $U$ and $V$ admit oriented bases for which all ordered maximal minors of the corresponding basis matrices are positive. Consider
\begin{equation*}
 M=\bigwedge\nolimits^k P_-\quad(k=m+1),\qquad
 M=\bigwedge\nolimits^k P_+\quad(k=m-1),
\end{equation*}
respectively. In either case write $M=B_r\cdots B_1$ as in Lemma~\ref{cl:singular-gaps}. Since $M^tM$ and $MM^t$ are strictly positive entrywise, the Perron theorem gives positive unit right and left singular vectors $v,w$ corresponding to $s_1(M)$. By the singular value decomposition on exterior powers, $w$ in the first case and $v$ in the second are the unit wedges representing $U_r$ and $V_r$, up to orientation.

To pass to the limit, let $z=B_{r-1}\cdots B_1v$ (with $z=v$ if $r=1$). Since each entry of $B_r$ lies in $[l,L]$,
\begin{equation*}
 l\sum_i z_i\le (B_rz)_j\le L\sum_i z_i,\qquad
 \min_j w_j\ge\frac lL\max_j w_j\ge\frac lL\binom Nk^{-1/2}\,.
\end{equation*}
Applying the same estimate to $M^t$ gives the lower bound for $v$. Taking a common subsequence of the unit wedges, we obtain the asserted orientations of $U,V$.

Let $S=\{3,\ldots,N\}$ and suppose $x_1(0)=x_2(0)=0$. The first two rows of an oriented basis matrix for $U$ are independent, since every maximal minor containing both is positive. An orientation-preserving change of basis puts these rows in the form $[I_2\mid 0]$. To do this, choose preimages of the two standard vectors under projection to the first two coordinates and complete them by a suitably oriented basis of the kernel. Write
\begin{equation*}
 B_U=\begin{pmatrix} I_2&0\\ \ast&C_U\end{pmatrix},\qquad
 B_V=\begin{pmatrix} \ast\\ C_V\end{pmatrix},
\end{equation*}
where $B_V$ is any oriented basis matrix for $V$ and the lower blocks correspond to $S$. The matrix $C_U$ has $m-1$ columns, as does $C_V$. For every increasing $I\subset S$ with $|I|=m-1$, block triangularity implies
\begin{equation*}
 \det(C_U|_I)=\det(B_U|_{\{1,2\}\cup I})>0,\qquad
 \det(C_V|_I)=\det(B_V|_I)>0.
\end{equation*}
Rows 1 and 2 precede every row in $I$, so no sign change occurs. By Cauchy--Binet,
\begin{equation*}
 \det(C_V^tC_U)=\sum_{I\subset S,\ |I|=m-1}\det(C_V|_I)\det(C_U|_I)>0\,.
\end{equation*}
Since $x(0)\in U$ and its first two coordinates vanish, $x(0)=(0,0,C_Uz)$ for some $z$. Orthogonality $x(0)\perp V$ implies $C_V^tC_Uz=0$, hence $z=0$. Thus $x(0)=0$ and by uniqueness for~\eqref{cl:cycle}, $x\equiv0$.
\end{proof}

\begin{proof}[Proof of Proposition~\ref{prop:two-data} for $\alpha\ge4$]
In~\eqref{cl:sec} take either $h=v_1-v_2$ or a Jacobi field of polynomial growth at $v_1=v_2$. In both cases $x$ has polynomial growth. If $h(t_0)=h'(t_0)=0$, then $x_1=h$ and $x_2=h'-Rh$ vanish at $t_0$. Translating $t_0$ to zero preserves the bounds on the coefficients of~\eqref{cl:cycle}. Lemma~\ref{cl:cycle-zero} gives $x\equiv0$, hence $h\equiv0$.
\end{proof}

The restriction $p\le2$ enters in~\eqref{cl:gs}. At the constant profile $A=(2-p)\beta^2$. For $p>2$ every nonzero solution of $-\rho''+(2-p)\beta^2\rho=0$ changes sign, so even at this profile the positive solution needed for~\eqref{cl:cycle} is unavailable.

\subsubsection*{Periodicity by reflection}

We now apply uniqueness to the nonlinear problem. Let $v$ be a nonconstant solution of~\eqref{cl:profile}. We claim that $v$ has at least two critical points. Otherwise $v$ is monotone near each end of the line. Both limits are positive and hence equal to $c_0$ by Corollary~\ref{cor:profile-compactness}. If $v'$ does not change sign, $v$ is constant. If it changes sign only once, $v$ lies on one side of $c_0$ on the whole line, again contradicting Lemma~\ref{lem:constant-order}.

For a critical point $a$ set $v_a(t)=v(2a-t)$. Evenness of $K$ gives
\[
 \frac1p\int_{\R}K(t-s)v_a(s)^p\dd s
 =\frac1p\int_{\R}K(2a-t-y)v(y)^p\dd y=W(2a-t).
\]
Thus $(v_a(t),W(2a-t))$ satisfies~\eqref{cl:profile}. Its first component agrees with $v$ in value and first derivative at $a$. By Proposition~\ref{prop:two-data}, $v_a=v$ on $\R$. Composing the reflections about two critical points $a<b$, we obtain
\[
 v(t)=v(2a-t)=v\bigl(2b-(2a-t)\bigr)=v(t+2(b-a))\qquad(t\in\R).
\]
In particular $v$ attains its minimum $c\in(0,c_0)$, where the strict upper bound follows from Lemma~\ref{lem:constant-order}. Translate a minimum to zero. The translated profile and the solution in Theorem~\ref{thm:exist}\textup{(i)} have the same data $(c,0)$. Proposition~\ref{prop:two-data} identifies them.

\medskip
\begin{proof}[Completion of the proof of Theorem~\ref{thm:class}]
Suppose first that the singularity is removable. By~\cite[Theorem~1.1]{AFPY}, $u$ is a bubble. To check the normalization and the converse, set $B(x)=(1+|x|^2)^{-\beta}$. The stereographic calculation in the proof of~\eqref{eq:bubble-convolution} gives
\begin{equation*}
 \int_{\R^n}\frac{B(y)^p}{|x-y|^{n-\alpha}}\dd y
 =\frac{2^{-\alpha}J_0}{(1+|x|^2)^\gamma},
 \qquad J_0=\frac{2^\alpha\pi^{n/2}\Gamma(\alpha/2)}{\Gamma((n+\alpha)/2)}.
\end{equation*}
Since $-\Delta B=n(n-2)(1+|x|^2)^{-\beta-2}$ and $\gamma+(p-1)\beta=\beta+2$, the identity $A_{n,\alpha}^{2p-2}=2^\alpha pn(n-2)/J_0$ shows that $A_{n,\alpha}B$ solves~\eqref{eq:hartree}. Translation and dilation give~\eqref{eq:intro-bubble}.

For a nonremovable singularity, Theorem~\ref{thm:sing} reduces the problem to~\eqref{cl:profile}. The only constant profile is $c_0$. For nonconstant profiles, Proposition~\ref{prop:energy-orbit} covers $0<\alpha<2$, Section~\ref{cl:alpha-two} covers $\alpha=2$, and the reflection argument in Section~\ref{cl:even} covers the higher even orders in the theorem. In all three cases, translating a minimum to zero gives the unique profile $v_c$ with that minimum at zero. Every $c\in(0,c_0)$ occurs by Theorem~\ref{thm:exist}\textup{(i)}.

The profile chosen in Theorem~\ref{thm:exist}\textup{(i)} is even and strictly increasing on the first half-period. By Corollary~\ref{cor:strict-half} it has exactly one minimum and one maximum per least period, both nondegenerate. If $v(t_0)=\min_\R v$, then $v(t)=v_c(t-t_0)$ and~\eqref{eq:intro-ef} gives~\eqref{eq:intro-fowler} with $\tau=-t_0$. The possible values of $t_0$ differ by integer multiples of $T(c)$. The converse follows from Remark~\ref{rem:inverse-ef}.
\end{proof}

\section{Energy parametrization and nondegeneracy}
\label{sec:energy}

We return to all three cases of Theorem~\ref{thm:class}. For each $0<c<c_0$ let $v_c$ be the unique profile with $v_c(0)=\min_\R v_c=c$, and let $T(c)$ be its least period. We first vary the minimum and the period together to obtain a second radial Jacobi field. We use this field to prove the strict decrease of the energy and to identify all Jacobi fields of polynomial growth. Finally we show that only finitely many orbits have a prescribed least period.

\subsection{Analytic dependence on the minimum}\label{sec:minimum-dependence}

Fix \(c\in(0,c_0)\), write \(v=v_c\), \(T=T(c)\), and set
\[
 \phi=v',\qquad b=v^{p-1},\qquad A=\beta^2-(p-1)Wv^{p-2}.
\]
Then \(\phi\) lies in the kernel of the radial Jacobi operator
\(Lh=-h''+Ah-b(K*(bh))\), with \(\phi(0)=0\) and \(\phi'(0)>0\).
At a minimum the map $h\mapsto(h(0),h'(0))$ is injective on radial Jacobi fields of polynomial growth. For $0<\alpha<2$ this follows from Proposition~\ref{prop:weighted-input}\textup{(ii)} with $v_1=v_2=v$, and for even orders from Proposition~\ref{prop:two-data}. Thus an even field of polynomial growth vanishes if $h(0)=0$, and
\begin{equation}\label{eq:energy-jacobi-dimension}
 \dim\{h:Lh=0,\quad |h(t)|+|h'(t)|=O((1+|t|)^N)
                  \text{ for some } N\ge0\}\le2 .
\end{equation}

The period may vary with the minimum. To work on the fixed circle $\mathbb T_T=\R/T\mathbb Z$, write the new period as $\rho T$ with $\rho>0$. We fix the phase by evenness. For a positive $w\in H^2_{\mathrm{even}}(\mathbb T_T)$ set $v_{\mathrm{new}}(t)=w(t/\rho)$ and $K^{(\rho)}(y)=\rho K(\rho y)$. Then
\[
 (K*v_{\mathrm{new}}^p)(\rho x)
  =\int_{\R}K(s)w(x-s/\rho)^p\dd s
  =(K^{(\rho)}*w^p)(x).
\]
We impose the equation and the value at zero by means of the map
\begin{equation}\label{eq:energy-fixed-circle}
 \mathcal F(w,\rho)=-\rho^{-2}w''+\beta^2w
         -p^{-1}w^{p-1}(K^{(\rho)}*w^p),\qquad
 \mathcal G(w,\rho)=(\mathcal F(w,\rho),w(0)).
\end{equation}
By \(H^2\hookrightarrow C^1\), every \(w\) in a small \(H^2\) neighborhood of \(v\) satisfies \(w\ge\frac12\min v>0\). The two power maps in~\eqref{eq:energy-fixed-circle} are real analytic on this neighborhood because \(H^2(\mathbb T_T)\) is a Banach algebra.

For even $\alpha$, the Fourier multiplier $\widehat K^{(\rho)}(\xi)=\widehat K(\xi/\rho)$ is given by~\eqref{cl:even-kernel} at $\xi/\rho$. For $0<\alpha<2$,~\eqref{cl:exp} gives, with $q_j=\gamma+2j$,
\[
 \widehat K^{(\rho)}(\xi)=\sum_{j\ge0}\frac{d_j}{q_j^2+\rho^{-2}\xi^2},
 \qquad \sum_{j\ge0}\frac{d_j}{q_j^2}=\kappa .
\]
In a complex neighborhood of any positive \(\rho\) we have \(\operatorname{Re}(\rho^{-2})>0\). Both multipliers are holomorphic there and uniformly bounded in \(\xi\). Cauchy's estimates imply analyticity in operator norm on \(L^2(\mathbb T_T)\). Thus \(\mathcal G\) is real analytic with values in \(L^2_{\mathrm{even}}(\mathbb T_T)\times\R\).

At $(v,1)$ we have $D_w\mathcal F=L$. Differentiation in $\rho$ under the integral is justified by the integrable bound $C|s|K(s)$ for $\rho$ near one. Since $(v^p)'=pb\phi$ and $L\phi=0$, we obtain
\[
 \partial_\rho\mathcal F(v,1)(x)
 =2v''(x)-b(x)\int_\R sK(s)(b\phi)(x-s)\dd s=-[L(t\phi)](x).
\]
Although $t\phi(t)$ is not periodic, its increment over a period is $T\phi(t)$, which $L$ annihilates. Thus $L(t\phi)$ is even and periodic, and
\[
 D\mathcal G(v,1)(u,\sigma)=\bigl(L(u-\sigma t\phi),u(0)\bigr).
\]

On the even subspaces, \(L\) is a compact perturbation of
\(-\partial_t^2+\beta^2\) because the embedding
\(H^2\hookrightarrow L^2\) is compact. Thus \(L\) is Fredholm of index zero,
as is \(D\mathcal G(v,1)\), a finite-rank perturbation of
\((u,\sigma)\mapsto(Lu,\sigma)\).
If $(u,\sigma)$ belongs to the kernel, the even function $h(t)=u(t)-\sigma t\phi(t)$ satisfies $Lh=0$ on $\R$ and
\[
 h(0)=u(0)=0,\qquad h'(0)=u'(0)-\sigma\phi(0)=0 .
\]
Both $h$ and $h'$ grow at most linearly. The equation gives $h''=Ah-b(K*(bh))$ with continuous right hand side by dominated convergence, so $h\in C^2(\R)$. Injectivity at the minimum gives $h=0$. Now $u(t)=\sigma t\phi(t)$ is periodic,
so \(0=u(t+T)-u(t)=\sigma T\phi(t)\). Since \(v\) is nonconstant,
\(\sigma=0\) and \(u=0\). This proves that \(D\mathcal G(v,1)\)
is an isomorphism.

By the analytic inverse function theorem there is a unique pair $(w_\mu,\rho_\mu)$ near $(v,1)$ with $\mathcal G(w_\mu,\rho_\mu)=(0,\mu)$ for $\mu$ near $c$. It depends real analytically on $\mu$. Since $w_\mu\to v$ in $C^1$ and $K^{(\rho_\mu)}\to K$ in $L^1$, equation~\eqref{eq:energy-fixed-circle} gives
\begin{equation*}
 w_\mu''=\rho_\mu^2\left[\beta^2w_\mu-
 \frac1p w_\mu^{p-1}\big(K^{(\rho_\mu)}*w_\mu^p\big)\right]
 \longrightarrow v''\quad\text{uniformly}\,.
\end{equation*}
By the openness argument in Section~\ref{sec:prescribing}, applied after rescaling the circle, $w_\mu'>0$ on $(0,T/2)$. Evenness and periodicity then imply that $T$ is its least period.

By uniqueness at the minimum \(\mu\) in Theorem~\ref{thm:class},
\(v_\mu(t)=w_\mu(t/\rho_\mu)\) and \(T(\mu)=\rho_\mu T\).
Since \(v_\mu(T(\mu)x)=w_\mu(Tx)\), the profile on \(\R/\Z\) and the least period are real analytic in \(\mu\). 

For the Jacobi equation we differentiate $v_\mu(t)=w_\mu(t/\rho_\mu)$ at fixed $t$. Denoting this derivative by a dot, we obtain
\[
 \dot v(t):=\partial_c v_c(t)=\left.\partial_\mu w_\mu(t)\right|_{\mu=c}
       -\left.\partial_\mu\rho_\mu\right|_{\mu=c}t\phi(t).
\]
Differentiating \(\mathcal G(w_\mu,\rho_\mu)=(0,\mu)\) and
\(v_\mu(t+T(\mu))=v_\mu(t)\), we obtain
\begin{equation}\label{eq:energy-period-derivative}
 L\dot v=0,\qquad \dot v(0)=1,\qquad \dot v'(0)=0,\qquad
 \dot v(t+T)-\dot v(t)=-T'(c)\phi(t).
\end{equation}
The fields \(\dot v\) and \(\phi\) grow at most linearly and are independent
since \(\dot v(0)=1\), \(\phi(0)=0\) and \(\phi'(0)>0\). By the dimension
bound, every radial Jacobi field of polynomial growth satisfies
\begin{equation}\label{eq:radial-jacobi-basis}
 h=h(0)\dot v+\frac{h'(0)}{v''(0)}\,\phi .
\end{equation}

\subsection{Strict monotonicity of the energy}

Recall that $\Omega_t(u,w)$ in~\eqref{eq:alternating} is the Wronskian $uw'-u'w$ plus the interaction of the two half-lines separated by $t$. For every order considered here the integral converges for $C^2$ functions of polynomial growth, since $|s|+|r|\le r-s+2|t|$ for $s<t<r$ and $K$ decays exponentially. Thus~\eqref{eq:omega-integrated} applies, and differentiation in the upper endpoint gives
\begin{equation}\label{eq:energy-green}
 \partial_t\Omega_t(u,w)=w(t)Lu(t)-u(t)Lw(t).
\end{equation}
In particular \(\Omega_t(\phi,\dot v)\) is independent of \(t\). To identify this number with the derivative of the energy, we first justify differentiation along the family with varying period.

For $\mu$ near $c$, the uniform $C^1$ bounds on $w_\mu,\partial_\mu w_\mu$ give $|\partial_\mu v_\mu(s)|\le C(1+|s|)$. In the energy~\eqref{eq:sing-energy} the interaction is
\[
 \Pi(t)=\iint_{s<t<r}[-K'(r-s)]v_\mu(s)^p v_\mu(r)^p\dd s\dd r.
\]
For a fixed separation $\ell=r-s>0$ we have $t-\ell<s<t$, so
\begin{equation*}
 |K'(\ell)|\int_{t-\ell}^t
 \left|\partial_\mu\big(v_\mu(s)^p v_\mu(s+\ell)^p\big)\right|\dd s
 \le C\ell(1+|t|+\ell)|K'(\ell)|\,.
\end{equation*}
The right hand side is integrable in $\ell$ by~\eqref{eq:kernel-moment} and exponential decay. The analogous bound for the potential uses $\int_\R(1+|s|)K(s)\dd s<\infty$. Hence we may differentiate the energy by dominated convergence.

With $\partial_c(v^p)=pb\dot v$ and $\partial_c W=K*(b\dot v)$, the integration by parts in~\eqref{eq:variation} gives
\begin{equation}\label{eq:energy-pairing}
 \frac{\mathrm{d}}{\mathrm{d}c}E(v_c)
 =v'\dot v'-v''\dot v+\frac{1}{p^2}\bigl(v^p(K*\partial_c(v^p))-\partial_c\Pi\bigr)
 =\Omega_t(\phi,\dot v).
\end{equation}
Here we use only the identity in Lemma~\ref{lem:pair}. Its proof applies to all these orders since $\dot v$ grows at most linearly, the boundary term at $r-s=\delta$ is $O(\delta K(\delta))=o(1)$ and~\eqref{eq:kernel-moment} holds for $0<\alpha<n$.

\subsubsection*{Nonvanishing of the energy derivative}

At the minimum the Wronskian in \(\Omega_0(\phi,\dot v)\) equals
\(-v''(0)<0\). To exclude cancellation by the integral term,
we show that if \(\Omega_t(\phi,\dot v)=0\), there is a third linearly
independent radial Jacobi field of at most quadratic growth, contrary to
\eqref{eq:energy-jacobi-dimension}.

\begin{lemma}\label{lem:energy-transverse}
Under the hypotheses of Theorem~\ref{thm:class}, \(E'(c)\ne0\) for \(0<c<c_0\).
\end{lemma}

\begin{proof}
Suppose \(E'(c)=0\). Write \(\Delta_T f(t)=f(t+T)-f(t)\). By~\eqref{eq:energy-period-derivative},
\[
 \Delta_T\phi=0,\qquad \Delta_T \dot v=-T'(c)\phi.
\]
We will construct a solution \(Y\) of \(LY=0\) of at most quadratic growth such that \(\Delta_TY=\dot v\). No linear combination of \(\phi\) and \(\dot v\) can have this property.

First solve the difference equation alone. Put $x=t/T$. Since $\Delta_T x=1$, we can cancel the additional term in $\Delta_T(x\dot v)$ by setting
\[
 Y_0(t)=x\dot v(t)+\tfrac12 T'(c)x(x+1)\phi(t).
\]
Then \(\Delta_TY_0=\dot v\). The operator \(L\) commutes with translation by \(T\), so \(\Delta_T(LY_0)=L\dot v=0\). It remains to find a periodic correction \(w\) satisfying \(Lw=-LY_0\).

On \(L^2(\mathbb T_T)\) with domain \(H^2(\mathbb T_T)\), \(L\) is a bounded self-adjoint perturbation of \(-\partial_t^2+\beta^2\), since \(K\) is even and \(A,b\) are real and bounded. Thus \(L\) is self-adjoint with compact resolvent.

Let \(\psi\) belong to the periodic kernel of \(L\). Since \(\psi\in H^2(\mathbb T_T)\hookrightarrow C^1(\mathbb T_T)\), the identity \(\psi''=A\psi-b(K*(b\psi))\) implies \(\psi\in C^2\). Integrating~\eqref{eq:energy-green} and translating both arguments in~\eqref{eq:alternating} by \(T\), we obtain
\[
 \int_0^T\psi LY_0\dd t
  =\Omega_0(\psi,Y_0)-\Omega_T(\psi,Y_0)
  =-\Omega_0(\psi,\Delta_TY_0)=-\Omega_0(\psi,\dot v).
\]
Here \(\psi\) and \(b\) are \(T\)-periodic. By~\eqref{eq:radial-jacobi-basis}, \(\psi\) is a linear combination of \(\phi\) and \(\dot v\). The last pairing vanishes since \(\Omega_0(\dot v,\dot v)=0\) and \(\Omega_0(\phi,\dot v)=E'(c)=0\) by~\eqref{eq:energy-pairing}.

The Fredholm alternative now provides a periodic \(w\in H^2(\mathbb T_T)\) with \(Lw=-LY_0\). Since \(LY_0\) is continuous, \(w\) is \(C^2\) by the equation for the correction. Consequently \(Y=Y_0+w\) satisfies \(LY=0\) and \(\Delta_TY=\dot v\). Both \(Y\) and \(Y'\) grow at most quadratically, in contradiction with~\eqref{eq:energy-jacobi-dimension}.
\end{proof}

\subsubsection*{Limits at the endpoints}

\begin{proof}[Proof of Theorem~\ref{thm:energy}]
By Lemma~\ref{lem:energy-transverse}, the continuous derivative
of \(c\mapsto E(v_c)\) has constant sign on \((0,c_0)\).
We determine the sign and the range from the endpoint energies.

Since \(v_c(0)=c\), it follows from~\eqref{eq:profile-shift} that \(v_c(t)\le c e^{\beta|t|}\). Together with \(|v_c'|\le\beta v_c\), this yields \(v_c\to0\) in \(C^1_{\mathrm{loc}}(\R)\) as \(c\downarrow0\). At the other endpoint, \(v_c\to c_0\) in \(C^2_{\mathrm{loc}}(\R)\) by Lemma~\ref{lem:anchor}. All the profiles satisfy \(v_c\le M_{n,\alpha}\), so continuity of the energy in Lemma~\ref{lem:physical-energy} implies
\begin{equation}\label{eq:energy-endpoints}
 \lim_{c\downarrow0}E(v_c)=0,\qquad
 \lim_{c\uparrow c_0}E(v_c)=E_0.
\end{equation}

Since \(E_0<0\) by \eqref{eq:constant-profile-energy}, the limits in \eqref{eq:energy-endpoints} force the derivative to be negative.
Thus each \(e\in(E_0,0)\) is attained at a unique \(c\in(0,c_0)\).

It remains to prove real analyticity of the energy. Averaging over a period removes the moving endpoints in the interaction integral. Write $v(t)=w(t/\rho)$ with $w$ of period $T$ and put $f=w^p$. In the formula for $\Pi(t)$ above, fix the separation $\ell=r-s$. Integration over one period gives
\[
 \int_0^{\rho T}\Pi(t)\dd t
 =\int_0^\infty(-\ell K'(\ell))
       \int_0^{\rho T}v(s)^p v(s+\ell)^p\dd s\dd\ell .
\]
Indeed, the integrals are absolutely convergent by~\eqref{eq:kernel-moment}, and translation over a full period leaves the inner integral unchanged. Put $\ell=\rho y$ and $s=\rho x$. Since $\int_0^T f(x)f(x+y)\dd x$ is even in $y$, we have
\begin{align*}
 \frac1{\rho T}\int_0^{\rho T}\Pi(t)\dd t
 &=\frac1{2T}\int_0^T f(x)\int_\R
        (-\rho^2yK'(\rho y)) f(x-y)\dd y\dd x\\
 &=\frac1{2T}\int_0^T f\big[(K^{(\rho)}-\rho\partial_\rho K^{(\rho)})*f\big]\dd x\,.
\end{align*}
In the last equality we used $K^{(\rho)}(y)=\rho K(\rho y)$. Combining this with the average of $Wv^p/p$, we obtain
\begin{equation*}
 E(v)=\frac1{2T}\int_0^T
 \left(\rho^{-2}|w'|^2-\beta^2w^2
 +\frac1{p^2}f\bigl[(K^{(\rho)}+\rho\partial_\rho K^{(\rho)})*f\bigr]\right)\dd x .
\end{equation*}
The formula for the derivative of \(K^{(\rho)}\) also holds in \(L^1(\R)\). Indeed, \(K+sK'\) is integrable by Lemma~\ref{lem:hartree-kernel}, and dilations act continuously on \(L^1\). The multiplier argument in Section~\ref{sec:minimum-dependence} therefore proves real analyticity of the averaged energy in the minimum. Since
the derivative never vanishes, the inverse energy map is real analytic
as well.
\end{proof}

\begin{remark}
When $\alpha=2$, we can compare $E$ directly with the scalar first integral in~\eqref{cl:scalar-integral}. Since $W=a_nv$ and $K=C_2G_\beta$, the integrals in~\eqref{eq:green-halves} have integrand $a_ne^{-\beta s}v(t\pm s)^p$.
For $s<t<r$, $-K'(r-s)=(C_2/2)e^{-\beta(t-s)}e^{-\beta(r-t)}$. Hence
\begin{equation*}
 \Pi(t)=\frac{C_2}{2a_n^2}(\beta^2v^2-v'^2)
       =\frac p2(\beta^2v^2-v'^2)\,.
\end{equation*}
Substituting in~\eqref{eq:sing-energy} and evaluating at a minimum gives
\begin{equation*}
 E(v_c)=\frac{p+1}{p}U(c),\qquad
 E'(c)=\frac{p+1}{p}U'(c)<0
\end{equation*}
by Section~\ref{cl:alpha-two}.
\end{remark}

\subsection{Classification of Jacobi fields of polynomial growth}\label{sec:jacobi}

We have determined all radial fields of polynomial growth in~\eqref{eq:radial-jacobi-basis}. We now show that every field with this growth is radial. For this step we may take any solution $v$ of~\eqref{cl:profile} and set $u(r)=r^{-\beta}v(\log r)$. On $\R\times\Sn$ write
\[
 (\mathcal K f)(t,\theta)=\int_\R\int_{\Sn}
 \frac{f(s,\omega)}{[2(\cosh(t-s)-\theta\cdot\omega)]^\gamma}
 \dd\omega\dd s .
\]
With $b=v^{p-1}$ and $A=\beta^2-(p-1)Wv^{p-2}$ as before, put $h(t,\theta)=e^{\beta t}\psi(e^t\theta)$. The change of variables in Section~\ref{sec:radial-profile} transforms~\eqref{eq:intro-jacobi} into
\begin{equation}\label{eq:angular-jacobi}
 -h_{tt}-\Delta_{\Sn}h+Ah=b\,\mathcal K(bh).
\end{equation}
For \(h\) of polynomial growth the integral converges absolutely, since \(b\) is bounded and the angular integral of the kernel is \(K(t-s)\), which is locally integrable and decays exponentially at infinity. The next lemma holds for all \(0<\alpha<n\), without any periodicity assumption on \(v\).

\begin{lemma}\label{lem:angular}
Let \(0<\alpha<n\) and let \(v\) solve~\eqref{cl:profile}.
Every \(C^2\) solution of~\eqref{eq:angular-jacobi} such that
\(\sup_{\theta\in\Sn}|h(t,\theta)|\le C(1+|t|)^N\) is independent of
\(\theta\).
\end{lemma}

\begin{proof}
For \(\ell\ge0\), denote by \(B_\ell(t)\) the eigenvalue on spherical
harmonics of degree \(\ell\) of the integral operator on \(\Sn\)
with kernel \([2(\cosh t-\theta\cdot\omega)]^{-\gamma}\), \(t\ne0\).
Thus \(B_0=K\). We claim that
\begin{equation}\label{eq:angle-order}
 0<B_\ell(t)\le B_1(t)\le K(t)\quad(\ell\ge1),\qquad
 B_1(t)=O(e^{-(\gamma+1)|t|})\quad (|t|\to\infty).
\end{equation}
Indeed the kernel is the integral of
\(e^{z\theta\cdot\omega}\) against
\(2^{-\gamma}z^{\gamma-1}e^{-z\cosh t}\dd z/\Gamma(\gamma)\)
over \(z>0\). By the Funk--Hecke formula and the Rodrigues formula
for the zonal polynomial normalized to be one at \(1\), the eigenvalue
of \(e^{z\theta\cdot\omega}\) is
\[
 \frac{|\mathbb S^{n-2}|\, z^\ell}{2^\ell((n-1)/2)_\ell}
 \int_{-1}^1 e^{zx}(1-x^2)^{\ell+(n-3)/2}\dd x .
\]
Integration by parts shows that the ratio of the eigenvalue of
degree \(\ell+1\) to that of degree \(\ell\) is the average of
\(x\) with the positive weight in the last integral, and hence belongs
to \((0,1)\). For the tail of \(B_1\), subtract the constant
\((2\cosh t)^{-\gamma}\) from the kernel before integrating against
a first harmonic. The asserted decay follows from the mean value theorem.

The coefficient \(f\) of any real spherical harmonic of degree
\(\ell\) in \(h\) solves
\begin{equation}\label{eq:angle-mode}
 -f''+(A+\ell(\ell+n-2))f=b[B_\ell*(bf)] .
\end{equation}
For $\ell\ge1$ we seek a positive supersolution that grows exponentially at both ends. By~\eqref{eq:angle-order} it suffices to construct one in degree one. Translation in a Euclidean coordinate and reflection in $t$ give the two degree-one solutions
\[
 f_-(t)=e^{-t}(\beta v-v'),\qquad
 f_+(t)=e^t(\beta v+v').
\]
To justify the convolution for $f_-$, differentiate the potential at a fixed $x\ne0$ and transfer the derivative to $u^p/p$. Near $x$ this follows by a smooth cutoff and local integrability of the kernel. At zero we integrate first over $\delta<|y|<R$. Since $u$ is radial, we may subtract $|x|^{-2\gamma}$ from the kernel on each sphere $|y|=s<|x|/2$, both in the inner boundary term and in the integral containing $\partial_i(u^p)$. Indeed,
\begin{equation*}
 \int_{\Sn}\omega_i\dd\omega=0,\qquad
 \big||x-s\omega|^{-2\gamma}-|x|^{-2\gamma}\big|\le C_xs\,.
\end{equation*}
By $|u(s)|+s|u'(s)|\le Cs^{-\beta}$ and $n-p\beta=\gamma$, the inner boundary term and the radial integrand are bounded, respectively, by
\begin{equation*}
 C_x\delta^{n-1}\delta\,\delta^{-p\beta}=C_x\delta^\gamma,\qquad
 C_xs^{n-1}s\,s^{-p\beta-1}=C_xs^{\gamma-1}\,.
\end{equation*}
The latter is integrable at zero. The outer boundary term is $O(R^{n-1-p\beta-2\gamma})=O(R^{-1-\gamma})$. Letting $\delta\downarrow0$ and $R\to\infty$, we obtain
\[
 -\partial_i V[u](r\theta)
 =r^{-\gamma}\theta_i\,[B_1*(bf_-)](\log r).
\]
The final integral converges by~\eqref{eq:angle-order}. Since
\(-\partial_i u(r\theta)=r^{-\beta}\theta_i f_-(\log r)\),
differentiating~\eqref{eq:hartree} proves~\eqref{eq:angle-mode} for \(f_-\) when \(\ell=1\). Applying the same argument to \(v(-t)\) and reflecting back proves the identity for \(f_+\). By~\eqref{eq:green-halves} and $W\ge\kappa(\inf_\R v)^p/p$,
\[
 \beta v(t)\pm v'(t)
 \ge\frac{\kappa}{p\beta}(\inf_\R v)^{2p-1}>0 .
\]

Set \(g=f_-+f_+\). By~\eqref{eq:angle-order}, \(g\) is a positive
supersolution of~\eqref{eq:angle-mode} for every \(\ell\ge1\).
If a polynomially bounded real solution \(f\) were nonzero, changing
its sign if necessary, \(f/g\) would attain a positive maximum \(M\)
at a finite point, since \(g(t)\ge \kappa(\inf_\R v)^{2p-1}e^{|t|}/(p\beta)\).
At this point \(Mg-f\) has a zero minimum. The left side of
\eqref{eq:angle-mode} on \(Mg-f\) is nonpositive, whereas the right
side is strictly positive by positivity of \(B_\ell\) and
\(Mg-f\not\equiv0\). This is a contradiction. Completeness of the
spherical harmonics proves the lemma.
\end{proof}

\begin{proof}[Proof of Theorem~\ref{thm:jacobi}]
Put $\widetilde h(s,\theta)=h(s-\tau,\theta)$. Translation invariance of~\eqref{eq:angular-jacobi} makes $\widetilde h$ a Jacobi field at $v_c$ with the same growth bound. Lemma~\ref{lem:angular} gives radiality, and~\eqref{eq:radial-jacobi-basis} gives a unique representation $\widetilde h=A_1\phi+A_2\dot v$. Returning to $r=|x|$ gives
\[
 \psi(x)=r^{-\beta}\bigl[A_1\phi(\log r+\tau)+A_2\dot v(\log r+\tau)\bigr]
 =A_1\partial_\tau u_{c,\tau}(x)+A_2\partial_c u_{c,\tau}(x).
\]
By Section~\ref{sec:minimum-dependence}, \(L\phi=L\dot v=0\) and both fields grow at most linearly. Reversing the change of variables therefore yields a Jacobi field with the required growth for every \(A_1,A_2\in\R\).

Write \(T=T(c)\). By~\eqref{eq:energy-period-derivative}, \(\dot v(t+T)=\dot v(t)-T'(c)\phi(t)\). Thus replacing \(\tau\) by \(\tau+T\) adds a multiple of the phase derivative to the derivative with respect to \(c\) and preserves their span. Since \(\phi(kT)=0\), we have \(\dot v(kT)=\dot v(0)=1\) and
\[
 h(kT-\tau,\theta)=\widetilde h(kT,\theta)=A_2 \qquad(k\in\Z).
\]
If \(h\) tends to zero at either end, letting \(k\to+\infty\) or \(k\to-\infty\) gives \(A_2=0\). The remaining field \(A_1\phi(t+\tau)\) is periodic, so the same limit forces it to vanish identically.
\end{proof}

\subsection{Finitely many orbits for a prescribed least period}\label{sec:finite-period}

The least period $T$ is real analytic and tends to infinity as $c\downarrow0$ by~\eqref{eq:period-lower}. Hence the zeros of $T'$ can accumulate only at the endpoints. By~\eqref{eq:energy-period-derivative}, $T'(c)=0$ precisely when $\partial_c v_c$ is a second $T(c)$-periodic Jacobi field. We exclude such fields for small $c>0$ by passing to the limit at a maximum. Near $c_0$ we use the local bifurcation in Lemma~\ref{lem:anchor}.

\begin{lemma}\label{lem:large-period-fields}
In the ranges of Theorem~\ref{thm:class}, \(T'(c)\ne0\) for all
sufficiently small \(c>0\).
\end{lemma}

\begin{proof}
Suppose $c_j\downarrow0$ and $T'(c_j)=0$. Put $T_j=T(c_j)\to\infty$ and translate each maximum to zero. By Corollary~\ref{cor:profile-compactness} we may assume that
\begin{equation*}
 v_j(t):=v_{c_j}(t+T_j/2)\longrightarrow q(t)
 \quad\text{in }C^2_{\mathrm{loc}}(\R),\qquad q(0)\ge c_0\,.
\end{equation*}
Set $W_j=p^{-1}K*v_j^p$ and $W_q=p^{-1}K*q^p$. Each $v_j$ is even about its maximum at zero, so $q$ is even. It is positive by $q(0)\ge c_0$ and the logarithmic derivative bound. By~\eqref{eq:energy-endpoints} and the continuity in Lemma~\ref{lem:physical-energy}, $E(q)=0$. Hence $\inf_\R q=0$ by the same lemma, and Proposition~\ref{lem:zero-tail} implies that the singularity of $r^{-\beta}q(\log r)$ is removable. Thus~\eqref{eq:intro-bubble} and the choice of center give
\begin{equation*}
 q(t)=2^{-\beta}A_{n,\alpha}(\cosh t)^{-\beta}\,.
\end{equation*}
Since $v_j$ decreases on $[0,T_j/2]$ and $q(t)\to0$ at infinity,
\[
 \lim_{R\to\infty}\limsup_{j\to\infty}
 \sup_{R\le |t|\le T_j/2} v_j(t)=0 .
\]

Since $T'(c_j)=0$, the field $\dot v_{c_j}$ is $T_j$-periodic by~\eqref{eq:energy-period-derivative}. It is even about zero and hence about $T_j/2$. Set $h_j(t)=\dot v_{c_j}(t+T_j/2)/\|\dot v_{c_j}\|_\infty$ and choose $t_j\in[-T_j/2,T_j/2]$ such that $|h_j(t_j)|=1$.
Then $h_j$ is an even Jacobi field at $v_j$. By~\eqref{eq:small-potential}, there is a $\delta>0$ independent of $j$ such that $W_jv_j^{p-2}\le Cv_j^\delta$ and $W_q q^{p-2}\le Cq^\delta$. Since $h_j(t_j)h_j''(t_j)\le0$, the Jacobi equation at $t_j$ implies
\[
 \beta^2\le C v_j(t_j)^\delta
       +\kappa v_j(t_j)^{p-1}\|v_j\|_\infty^{p-1}.
\]
Thus $v_j(t_j)$ stays bounded away from zero. The tail estimate above forces $t_j$ to remain bounded, so we may assume $t_j\to t_*$. The Jacobi equation also bounds $h_j''$ uniformly. Local compactness and dominated convergence in the convolution give, along a subsequence, $h_j\to h$ in $C^2_{\mathrm{loc}}(\R)$. The limit is a bounded even Jacobi field at $q$ with $|h(t_*)|=1$.

We show that such a field cannot exist. In fact,
\begin{equation*}
 -h''+\beta^2h=(p-1)W_q q^{p-2}h+q^{p-1}\big[K*(q^{p-1}h)\big]\,.
\end{equation*}
The right hand side decays exponentially by the preceding estimate on $W_q$ and the formula for $q$. Applying $G_\beta$ gives $h\in H^2(\R)$, since the bounded solution of the homogeneous equation is zero.

We follow the spherical calculation of Li, Liu, Tang and Xu~\cite{LLTX} for the Hartree bubble. For the fractional Yamabe bubble see D\'avila, del Pino and Sire~\cite{DPS}. For $(t,\theta)\in\R\times\Sn$ put $\zeta=(\theta/\cosh t,\tanh t)\in\mathbb S^n$. Denote the round metric on $\Sn$ by $g_{\Sn}$. In these coordinates the round metric on $\mathbb S^n$ is $(\cosh t)^{-2}(\dd t^2+g_{\Sn})$. Put $U=(\cosh t)^\beta h$ and $c_n=\beta(\beta+1)$. Integrating by parts for compactly supported $h$ and then using density, we obtain
\[
 \int_{\mathbb S^n}(|\nabla U|^2+c_n U^2)
  =|\Sn|\int_\R(|h'|^2+\beta^2 h^2)\dd t .
\]
Thus $U\in H^1(\mathbb S^n)$. For the points $\zeta,\eta$ corresponding to $(t,\theta),(s,\omega)$, respectively, we have
\begin{equation*}
 |\zeta-\eta|^2=\frac{2(\cosh(t-s)-\theta\cdot\omega)}{\cosh t\cosh s},
 \qquad \dd\eta=(\cosh s)^{-n}\dd s\dd\omega\,.
\end{equation*}
Write $a_*=2^{-\beta}A_{n,\alpha}$. By~\eqref{eq:bubble-convolution} and the normalization in the proof of Theorem~\ref{thm:class},
\begin{equation*}
 a_*^{2p-2}\int_{\mathbb S^n}|\zeta-\eta|^{-2\gamma}\dd\eta
 =a_*^{2p-2}J_0=\frac{pn(n-2)}4=pc_n\,.
\end{equation*}
Let $P_\alpha U(\zeta)=J_0^{-1}\int_{\mathbb S^n}|\zeta-\eta|^{-2\gamma}U(\eta)\dd\eta$. Since $p\beta+\gamma=n$ and $(p-1)\beta+\gamma=\beta+2$, we find
\begin{align*}
 W_q(t)q(t)^{p-2}&=c_n(\cosh t)^{-2}\,,\\
 q(t)^{p-1}\big[K*(q^{p-1}h)\big](t)
 &=pc_n(\cosh t)^{-\beta-2}(P_\alpha U)(\zeta)\,.
\end{align*}
On the other hand, differentiating $h=(\cosh t)^{-\beta}U$ gives
\begin{equation*}
 -h''+\beta^2h=(\cosh t)^{-\beta-2}(-\Delta_{\mathbb S^n}U+c_n U)\,.
\end{equation*}
Consequently,
\begin{equation*}
 -\Delta_{\mathbb S^n}U+(2-p)c_n U-pc_n P_\alpha U=0\,.
\end{equation*}
Initially this identity holds away from the poles. Let \(\chi_\delta\) be a smooth cutoff that vanishes within distance \(\delta\) of either pole, equals one outside the two caps of radius \(2\delta\), and satisfies \(|\nabla\chi_\delta|\le C/\delta\). For every \(\varphi\in C^\infty(\mathbb S^n)\),
\[
 \|\varphi-\chi_\delta\varphi\|_{H^1(\mathbb S^n)}^2
 \le C_\varphi(\delta^n+\delta^{n-2})\longrightarrow0
 \quad\text{as }\delta\to0.
\]
Since \(U\in H^1(\mathbb S^n)\) and \(P_\alpha\) is bounded on \(L^2\) by Schur's test, we may test the equation with \(\chi_\delta\varphi\) and pass to the limit. Thus the equation holds weakly on \(\mathbb S^n\).

On harmonics of degree \(k\), the eigenvalue of \(P_\alpha\) is
\((\gamma)_k/(p\beta)_k\) by the Funk--Hecke formula~\cite[Lemma~2.2 of the preprint]{LLTX}. This eigenvalue decreases strictly in \(k\). Hence
\(k(k+n-1)+(2-p)c_n-pc_n(\gamma)_k/(p\beta)_k\)
increases strictly and vanishes at \(k=1\). The only degree-one
harmonic invariant under rotations of the first \(n\) coordinates,
up to a factor, is \(\tanh t\), which is odd. This contradicts the
evenness and nonvanishing of \(h\).
\end{proof}

It remains to exclude accumulation at $c_0$. As in the proof of Lemma~\ref{lem:anchor}, write $v(t)=w(\omega t)$ and decompose the even $2\pi$-periodic profile as
\[
 w(x)=c_0+a\cos x+y(x),\qquad y\perp\cos x\quad\text{in }L^2.
\]
In terms of the rescaled kernel $K^{(\rho)}(s)=\rho K(\rho s)$, the equation on the fixed circle is
\[
 \mathcal R(w,\omega)=-\omega^2w''+\beta^2w
 -p^{-1}w^{p-1}\bigl(K^{(1/\omega)}*w^p\bigr)=0 .
\]
By the multiplier argument in Section~\ref{sec:minimum-dependence}, $\mathcal R$ is real analytic into $L^2_{\mathrm{even}}$ on a neighborhood of $(c_0,\omega_0)$ in $H^2_{\mathrm{even}}\times(0,\infty)$ on which $w>0$. On the complement of $\cos x$ the linearization in $w$ is invertible, since the eigenvalues $\lambda(k\omega_0)$ in~\eqref{eq:period-root} are nonzero for $k\ne1$ and grow quadratically in $k$.

The projected equation therefore gives an analytic $y(a,\omega)$, which agrees by local uniqueness with the branch in Lemma~\ref{lem:anchor}. The remaining scalar equation has the form $ag(a,\omega)=0$ with $g$ analytic and $g(0,\omega)=\lambda(\omega)$. Since $\partial_\omega g(0,\omega_0)=\lambda'(\omega_0)>0$, the analytic implicit function theorem gives $\omega=\omega(a)$ with $\omega(0)=\omega_0$. As $y(0,\omega)=\partial_a y(0,\omega)=0$, we have
\[
 c(a):=c_0+a+y(a,\omega(a))(0)=c_0+a+O(a^2).
\]
For small $a<0$ this is the minimum, so $T(c(a))=2\pi/\omega(a)$. Since $c'(0)=1$, the identity extends $T$ analytically across $c_0$.

\begin{corollary}\label{cor:finite-period}
Under the assumptions of Theorem~\ref{thm:class}, the derivative \(T'\) has only finitely many zeros in \((0,c_0)\). For each \(L>0\) there are, up to dilation, only finitely many Fowler solutions of~\eqref{eq:hartree} whose profiles have least period \(L\).
\end{corollary}

\begin{proof}
By Lemma~\ref{lem:large-period-fields}, \(T'\) has no zeros near \(0\). Since \(T\) is nonconstant and extends analytically across \(c_0\), the zeros of \(T'\) cannot accumulate in \((0,c_0]\). Hence there are only finitely many. By Theorem~\ref{thm:exist}\textup{(ii)}, it suffices to consider $L>T_*$. If the number of zeros of $T'$ is \(m\), Rolle's theorem shows that \(T(c)=L\) has at most \(m+1\) solutions. Each minimum determines a unique Fowler solution up to dilation by Theorem~\ref{thm:class}.
\end{proof}

\appendix
\section{Weighted estimates for the Hartree kernel}\label{app:estimates}

We return to the two estimates for the difference of profiles in Section~\ref{sec:weighted}. Throughout this appendix $0<\alpha<2$. Write $d=\alpha/2$, $\delta=1-d$, $\beta=(n-2)/2$, $\gamma=\beta+\delta$ and $H=\beta+1+d$. For the expansion $K=\sum_{j\ge0}d_jG_{q_j}$ in~\eqref{cl:exp}, recall that $q_j=\gamma+2j$. For $0\le\lambda<\gamma$ we use the notation of~\eqref{cp:moments},
\[
 D_j=q_j^2-\lambda^2,\qquad
 R_\lambda=\sum_{j\ge0}\frac{d_j}{D_j},\qquad
 Q=\sum_{j\ge1}\frac{d_j}{d_0 D_j}.
\]

Appendix~\ref{app:whole} bounds these moments and the trace term in $\int Z_jF'$ used in~\eqref{wt:complete} and~\eqref{cp:reflection}. Recall that $\alpha_3=4/5$ and $\alpha_n=3/2$ for $n\ge4$. For $\alpha\le\alpha_n$ we also choose $\lambda$ so that~\eqref{wt:line} and~\eqref{wt:half} control the terms involving $B'$ and the boundary values of $Z_j'$ in~\eqref{wt:identity}, respectively.

For $\alpha_n<\alpha<2$ we use $\lambda^2=(\beta^2+\gamma^2)/2$ as in~\eqref{cp:lambda}. Appendix~\ref{app:coupling} controls the negative square in~\eqref{cp:squares} for $n\ge4$. Appendix~\ref{app:orthogonal} proves positivity of~\eqref{rot:form} for $n=3$, including the boundary contribution in~\eqref{rot:lower}.

\subsection{Exponential moments and a trace estimate}\label{app:whole}

To compare the convolution term with the local potential we need the ratio of $R_\lambda$ to the constant $J_0=\int_\R K(t)(\cosh t)^{-H}\dd t$ in Proposition~\ref{prop:tangent}.

\begin{lemma}[Exponential moments]\label{lem:weighted-moment}
For $0\le\lambda<\gamma$ put $F_\lambda(x)=x(x+1)/(x^2-\lambda^2)$, $x>\lambda$. Then
\begin{equation}\label{wt:ratios}
 \frac{R_\lambda}{J_0}=
 \prod_{j=0}^\infty\frac{F_\lambda(\gamma+2j)}{F_\lambda(H+2j)}
 \le \frac{F_\lambda(\gamma)}{F_\lambda(H)^\delta}\,.
\end{equation}
For fixed $\beta,\lambda$, the ratio is log-convex in $d$ and tends to one as $d\downarrow0$.
\end{lemma}

\begin{proof}
The exponential decay of $K$ allows us to evaluate~\eqref{eq:multiplier} at $i\lambda$, with the squared moduli written as products of the two Gamma factors. In fact both sides are holomorphic in $|\operatorname{Im}\xi|<\gamma$. For $x>\lambda$ set
\begin{equation*}
 \mathcal G_\lambda(x)=
 \frac{\Gamma((x-\lambda)/2)\Gamma((x+\lambda)/2)}
      {\Gamma(x/2)\Gamma((x+1)/2)}\,.
\end{equation*}
By the formula for $J_0$ in Proposition~\ref{prop:tangent} and the duplication formula,
\begin{align*}
 \frac{R_\lambda}{J_0}
 &=2^{-2d}\frac{\Gamma(H)}{\Gamma(\gamma)}
 \frac{\Gamma((\gamma-\lambda)/2)\Gamma((\gamma+\lambda)/2)}
      {\Gamma((H-\lambda)/2)\Gamma((H+\lambda)/2)}\\
 &=\frac{\mathcal G_\lambda(\gamma)}{\mathcal G_\lambda(H)}.
\end{align*}
Since $\mathcal G_\lambda(x)=F_\lambda(x)\mathcal G_\lambda(x+2)$ and
$\mathcal G_\lambda(x)\sim(x/2)^{-1/2}$ as $x\to\infty$, iteration gives the product in~\eqref{wt:ratios}.

Let $f=\log F_\lambda$. The representation
\begin{equation*}
 f(x)=\int_0^1\frac{\dd s}{x+s}
       +\sum_{m\ge1}\frac{\lambda^{2m}}{m x^{2m}}
\end{equation*}
shows that $f$ is decreasing and convex, with $f''$ decreasing. The series and its first three derivatives converge locally uniformly for $x>\lambda$. Thus
\begin{equation*}
 \frac{\dd^2}{\dd d^2}\big[f(\gamma+2j)-f(H+2j)\big]
 = f''(\gamma+2j)-f''(H+2j)\ge0\,.
\end{equation*}
Finite products are log-convex, and the property passes to the limit. The value at $d=0$ follows from the Gamma quotient.

Finally, $\gamma+2=H+2\delta$. By convexity,
\begin{align*}
 f(\gamma)-\log\frac{R_\lambda}{J_0}
 &=\sum_{j\ge0}\big[f(H+2j)-f(H+2j+2\delta)\big]\\
 &\ge\delta\sum_{j\ge0}\big[f(H+2j)-f(H+2j+2)\big]
 =\delta f(H)\,,
\end{align*}
as desired.
\end{proof}

The first term of~\eqref{cl:exp} accounts for the pole of $R_\lambda$ at $\gamma$. We now estimate $Q$ for use in~\eqref{cp:moment} and~\eqref{rot:scalar}.

\begin{lemma}\label{lem:tail-moment}
Let $\beta\ge1/2$ and $t=\beta+1$. For $0\le\lambda<\gamma$ the moment $Q$ in~\eqref{cp:moments} satisfies
\begin{equation}\label{rot:tail}
 tQ\le\frac9{16}\delta(1+\delta)\quad(\delta\le3/5),\qquad
 tQ\le\frac35\delta\quad(\beta\ge1,\ \delta\le1/4).
\end{equation}
\end{lemma}

\begin{proof}
By positivity it suffices to take the limit as $\lambda\uparrow\gamma$. Set $a=(\gamma-\lambda)/2$ and $\psi=\Gamma'/\Gamma$. By~\eqref{eq:multiplier},
\begin{equation*}
 4a(\gamma-a)\frac{R_\lambda}{d_0}
 =\frac{\Gamma(t)\Gamma(d)}{\Gamma(1+\gamma)}
 \frac{\Gamma(1+a)\Gamma(1+\gamma-a)}
      {\Gamma(d+a)\Gamma(t-a)}\,.
\end{equation*}
The right side equals one at $a=0$. Taking its derivative there and using $\gamma^2-\lambda^2=4a(\gamma-a)$, we obtain
\begin{align*}
 4\gamma\lim_{\lambda\uparrow\gamma}Q
 &=\psi(1)-\psi(d)+\psi(t)-\psi(1+\gamma)\\
 &=\delta\sum_{j\ge1}\left(\frac1{j(j-\delta)}
             -\frac1{(j+\beta)(j+\gamma)}\right).
\end{align*}
The last equality follows by logarithmic differentiation of Euler's product for $\Gamma$. With $\phi(x)=x(x+\beta)$ this gives
\begin{equation*}
 \frac{4Q}{\delta}\le
 \sum_{j\ge1}\frac{\phi'(j)}{\phi(j)(\phi(j)-\delta\gamma)}\,.
\end{equation*}
Keep $j=1$ and use $2/(ab)\le a^{-2}+b^{-2}$ for $j\ge2$. For $b=0,\delta\gamma$ the function $\phi'/(\phi-b)^2$ is convex on $[1,\infty)$, since it is the negative derivative of $1/[x(x+\beta)]$ or $1/[(x-\delta)(x+\gamma)]$, respectively. Integrating over $[j-1/2,j+1/2]$ therefore gives, with $U=\phi(3/2)$,
\begin{equation*}
 \frac{4tQ}{\delta}
 \le \frac{t+1}{t-\delta\gamma}+\frac{t}{2}\left(\frac1U+\frac1{U-\delta\gamma}\right)
 =:P(t,\delta).
\end{equation*}
For fixed $t$ this bound is increasing and convex in $\delta$. It decreases with $t$ for $0\le\delta\le3/5$. Indeed, $t-\delta\gamma=(1-\delta)(t+\delta)$ and $U-\delta\gamma=(3/2-\delta)(t+1/2+\delta)$ give
\begin{equation*}
 P_t=-\frac1{(t+\delta)^2}+\frac1{6(t+1/2)^2}
       +\frac{1/2+\delta}{(3-2\delta)(t+1/2+\delta)^2}<0,
\end{equation*}
since $(t+\delta)/(t+1/2)\le4/3$ and $(1/2+\delta)/(3-2\delta)<2/3$.

For $t\ge3/2$, convexity and
\begin{equation*}
 P(3/2,0)=\frac{13}{6}<\frac94,\qquad
 P(3/2,3/5)<3+\frac34\left(\frac13+\frac49\right)<\frac{18}{5}
\end{equation*}
give $P(t,\delta)\le9(1+\delta)/4$ on $[0,3/5]$. For $t\ge2$ and $\delta\le1/4$ we have $P(t,\delta)\le P(2,1/4)<9/5+3/5$. This proves~\eqref{rot:tail}.
\end{proof}

We next estimate the boundary terms that arise when the weighted equation is tested against a derivative. With $B=\tau\sqrt{d_0}\,b$ and $F=Bu$, the functions $Z_j$ in~\eqref{cp:normalization} satisfy
\[
 -Z_j''-2\lambda Z_j'+D_j Z_j=F.
\]
On the two half-lines the derivatives are taken in the outward direction, and we sum over both halves.

\begin{lemma}[A trace estimate]\label{lem:weighted-trace}
Fix $j\ge0$ and $\beta<\lambda<\gamma$. Recall from Section~\ref{sec:scalar} that $\vartheta_\lambda(q)=1/128$ for $q\le2\lambda$ and $\vartheta_\lambda(q)=1/64$ otherwise. Take
\[
 (\eta,\vartheta)=\left(\frac{35}{9},\vartheta_\lambda(q_j)\right)
 \qquad\text{or}\qquad
 (\eta,\vartheta)=\left(\frac{12}{5},\frac1{16}\right).
\]
In both settings of Section~\ref{sec:weights}, on the line and on the two half-lines, we have
\begin{equation}\label{wt:both-sides}
 \int Z_j F'\ge (2-\eta)\lambda\|Z_j'\|_2^2
 -\frac{\vartheta\|B\|_\infty^2}{\lambda q_j^2}\|u'\|_2^2.
\end{equation}
\end{lemma}

\begin{proof}
On the line, integration by parts in~\eqref{cp:convolution} gives $\int Z_j F'=2\lambda\|Z_j'\|_2^2$. On the half-lines regard $u,F,Z_j$ as pairs of functions of the outward coordinate. Put $\mathcal B=(|Z_j'(0)|^2-D_j|Z_j(0)|^2)/2$. Since $F(0)=0$, integration by parts gives
\begin{equation*}
 \int Z_j F'=2\lambda\|Z_j'\|_2^2-\mathcal B.
\end{equation*}
To estimate $\mathcal B$, test the equation against $e^{-rt}$ with $r\ge2\lambda$. Using $r\int_0^\infty e^{-rt}Z_j\dd t=Z_j(0)+\int_0^\infty e^{-rt}Z_j'\dd t$, we find
\begin{equation}\label{wt:reflected}
 Z_j'(0)+\frac{D_j}rZ_j(0)=
 \int_0^\infty e^{-rt}\left[F+\left(r+2\lambda-\frac{D_j}r\right)Z_j'\right]\dd t\,.
\end{equation}
By $Z_j(0)\cdot Z_j'(0)=-\lambda|Z_j(0)|^2$ from~\eqref{cp:traces}, the squared norm of the left side exceeds $2\mathcal B$ by
$D_j(1-2\lambda/r+D_j/r^2)|Z_j(0)|^2\ge0$. Since $u(0)=0$,
\begin{equation}\label{wt:trace-integral}
 \left|\int_0^\infty e^{-rt}F\dd t\right|
 \le\frac{\|B\|_\infty}{r}\int_0^\infty e^{-rt}|u'|\dd t
 \le\frac{\|B\|_\infty}{r\sqrt{2r}}\|u'\|_2\,.
\end{equation}
Consequently, with $x=q_j/\lambda$ and $a=r/\lambda$,
\begin{equation*}
 \mathcal B\le\frac{1}{4a^3}
 \left(\big|a^2+2a+1-x^2\big|\sqrt{\lambda}\|Z_j'\|_2
       +x\,\frac{\|B\|_\infty}{q_j\sqrt{\lambda}}\|u'\|_2\right)^2 .
\end{equation*}
By Cauchy--Schwarz it suffices that
\begin{equation}\label{wt:reflection}
 \frac{((a+1)^2-x^2)^2}{4\eta}+\frac{x^2}{4\vartheta}\le a^3\,.
\end{equation}
Taking $a-x$ constant makes the expression on the left quadratic in $a$. For $\eta=12/5$ and $\vartheta=1/16$ take $a=x+3$. Multiplying the difference between the right and left sides of~\eqref{wt:reflection} by three gives
\begin{equation*}
 3a^3-20(a-1)^2-12(a-3)^2=(a-4)^2(3a-8)\ge0\,.
\end{equation*}
For $\eta=35/9$ take $a=x+6\ge7$. Since $49/\eta=63/5<38/3$, it suffices for $\vartheta=1/64$ to observe that
\begin{align*}
 6a^3-19(2a-5)^2-96(a-6)^2
 &=(6a-28)(a-12)^2-4(a-12)+53>0\,.
\end{align*}
Here $6a-28\ge14$. When $x\le2$, replacing $96$ by $192$ gives a concave polynomial on $[7,8]$ with endpoint values $327$ and $5$. This gives $\vartheta=1/128$ and completes the proof.
\end{proof}

\subsubsection*{Choice of the weight}

Assume $0<\alpha\le\alpha_n$. Recall that $M=\max\{1,\beta-d\}$ in the estimate $|a'|\le2Ma$. To prove~\eqref{wt:line} and~\eqref{wt:half}, first take
\begin{equation*}
 \lambda=\max\{\beta,7/8\},\qquad y=\frac{17}{9},\qquad k=y\lambda\,.
\end{equation*}
In~\eqref{wt:identity}, increasing $k$ improves the lower bound for $ka_\tau-a_\tau'/2$, whereas the trace estimate requires a positive remainder in front of $\|u'\|_2^2$. The choice above leaves $2\lambda-k=\lambda/9$ and allows $\eta=(k+2\lambda)/\lambda=35/9$ in Lemma~\ref{lem:weighted-trace}. In dimensions $n\ge4$ we first allow $\lambda=\beta$ and then increase it slightly. Since $H=\beta+1+d$ and $C_d=(d/(1+d))^d$,
\begin{equation*}
 \frac{\dd^2}{\dd d^2}\log(C_d H)
 =\frac1{d(1+d)^2}-\frac1{H^2}>0\,.
\end{equation*}
Moreover, $k-M=\min\{k-1,k-\beta+d\}$ is positive and concave. Thus by Lemma~\ref{lem:weighted-moment} the quotient of the right side of~\eqref{wt:line} by its left side is log-convex in $d$. At $d=0$ the desired inequality reduces to $\beta+1<4k(k-\max\{1,\beta\})$, which follows from the choice of $k$.

At the other endpoint we combine the factor $C_d$ with~\eqref{wt:ratios} before estimating either of them. Since $d+\delta=1$, the weighted arithmetic--geometric mean inequality gives
\begin{equation}\label{wt:high}
 C_d H\frac{R_\lambda}{J_0}
 \le H F_\lambda(\gamma)
       \left(\frac{d^2}{1+d}+\frac{\delta}{F_\lambda(H)}\right).
\end{equation}
For $\beta\ge1$ we have $\lambda=\beta$. With $\chi=1/\beta$,
\begin{equation*}
 \frac{H F_\beta(\gamma)}{\beta(y\beta-M)}
 =\frac{1+(1+d)\chi}{\min\{y-\chi,y-1+d\chi\}}
   \frac{1+\delta\chi}{2+\delta\chi}
   \frac{1+(1+\delta)\chi}{\delta}\,.
\end{equation*}
All three factors increase with $\chi$, since $(1+d)(y-1)>d$. Also $F_\beta(H)=(\beta+\ell)(\beta+\ell+1)/[\ell(2\beta+\ell)]$ increases with $\beta\ge1$ for $\ell=1+d\le2$. Thus the ratio of the right side of~\eqref{wt:high} to $4k(k-M)$ is largest at $\beta=1$. At $d=3/4$ the required inequality there is
\begin{equation*}
 \frac{55}{4}\left(\frac9{28}+\frac14\cdot\frac7{11}\right)
 <4y(y-1).
\end{equation*}
For $\beta=1/2$ we have $d=2/5$ and $\lambda=7/8$ at the endpoint. Substitution gives $HF_\lambda(\gamma)<10$ and $F_\lambda(H)>H$, so it suffices to observe that
\begin{equation*}
 10\left(\frac4{35}+\frac35\cdot\frac{10}{19}\right)
 <4y\lambda(y\lambda-1).
\end{equation*}

For~\eqref{wt:half} we must estimate $T_\lambda=\sum_{j\ge0}d_j \vartheta_\lambda(q_j)/q_j^2$. Since $q_0=\gamma\le2\lambda$, the first term has the smaller trace constant. By~\eqref{wt:ratios} at $\lambda=0$,
\begin{equation*}
 \frac{64T_\lambda}{J_0}
 \le\frac{\kappa}{J_0}-\frac{d_0}{2\gamma^2J_0}
 \le 1+\frac1\gamma-
 \frac{4^\delta\Gamma(\beta+1+d)}
      {2\gamma\Gamma(\beta+1)\Gamma(d)}
 \le 1+\frac{\delta}{\gamma}.
\end{equation*}
For the last inequality use the monotonicity of $\Gamma(s+d)/\Gamma(s)$ in $s$. If $\beta\ge1$, take $s=2$ and use $4^\delta(2-\delta)\ge2$ by log-concavity. If $\beta=1/2$, take $s=1$ and use $4^\delta\ge2$ since $\delta\ge3/5$.

For $\beta\ge1$, the three factors $H/\beta$, $(\beta+1)/\beta$ and $1+\delta/\gamma$ decrease with $\beta$. Hence
\begin{equation*}
 \frac{64H(\beta+1)T_\lambda}{\lambda^2J_0}
 \le 2(3-\delta)\frac{1+2\delta}{1+\delta}
 =7-\frac{1-3\delta+4\delta^2}{1+\delta}<7.
\end{equation*}
For $\beta=1/2$ use $H\le2$ and $\delta/\gamma\le2/3$ to bound the same expression by $5/\lambda^2<7$. In both cases the coefficient of $\|u'\|_2^2$ in the lower bound for~\eqref{wt:identity} is at least
\[
 2\lambda-k-\frac{H(\beta+1)T_\lambda}{\lambda J_0}
 >\frac{\lambda}{9}-\frac{7\lambda}{64}>0.
\]
This proves~\eqref{wt:half}. For fixed $n,\alpha$ the strict inequality~\eqref{wt:line} persists under a sufficiently small increase of $\lambda$. Since $T_\lambda$ is nonincreasing, so does~\eqref{wt:half}. Thus we may take $\beta<\lambda<\gamma$ as required.

\subsection{The quadratic form for \texorpdfstring{$n\ge4$}{n >= 4}}\label{app:coupling}

Here $\beta\ge1$ and $0<\delta\le1/4$. Our aim is to show that $\mathcal Q$ in~\eqref{cp:squares} is nonnegative and that its $u'^2$ coefficient has a positive lower bound. For $B>0$ we bound $\mathcal Q/(\theta B)$ from below by a concave function of one variable. This reduces the proof to two endpoint inequalities.

\subsubsection*{Bounds on the coefficients}

Recall the test in Section~\ref{sec:coupled}. With $\chi=1/\beta$, $\nu=1-\chi$, $\theta=2-\chi$ and $k=\beta\theta/2$, the coefficients in~\eqref{cp:gradient} are
\[
 m=k+\frac32-\frac{2\nu\lambda}{5},\qquad
 G=2\lambda-k-\frac{\theta^2}{m}-\frac{\nu\kappa\|B\|_\infty^2}{16\lambda d_0}.
\]
Recall also that $\ell=2-\delta$ and $B_*=(\beta+1)\sqrt{H\gamma}$ bounds $B=\tau\sqrt{d_0}\,b$. Put $R=(3-\delta)(1+\delta)$. We first show that
\begin{equation}\label{cp:G}
 G\ge1+\delta,\qquad \chi^2\theta B_*\le2\sqrt R.
\end{equation}
Put $r=\beta-1$. Since $2\beta+\delta\le2\lambda\le5\beta/2$, we have $m\ge2+r/2$. By~\eqref{wt:coefficients} and~\eqref{wt:ratios} at zero,
\begin{equation*}
 \frac{\nu\kappa\|B\|_\infty^2}{16\lambda d_0}
 =\frac{\nu\kappa\tau^2\|b\|_\infty^2}{16\lambda}
 \le\frac r{16}(1+2\chi)(1+\chi)^2\le\frac{5r}{12}.
\end{equation*}
In the last step we used that either $r=0$ or $r\ge1/2$ and $\chi\le2/3$. As $\theta=1+r\chi$, the bound on $G$ follows from
\begin{equation*}
 \left(\frac12+\frac{7r}{12}\right)\left(2+\frac r2\right)-\theta^2
 =r\left(\frac{17}{12}+\frac{7r}{24}-\chi(3-\chi)\right)\ge0.
\end{equation*}
Indeed, for $r\ge1/2$ the first two terms in parentheses sum to at least $25/16>14/9$. For the second bound in~\eqref{cp:G}, note that
\begin{equation*}
 \chi^2\theta B_*=(1+\chi)(2-\chi)\frac{\sqrt{H\gamma}}{\beta},\qquad
 \frac{H\gamma}{\beta^2}=1+2\chi+\ell\delta\chi^2.
\end{equation*}
The second inequality in~\eqref{cp:G} is an equality at $\chi=1$. For $\chi\le2/3$ use $H\gamma/\beta^2\le7R/9$ and $(1+\chi)(2-\chi)\le9/4$.

Suppose $B>0$ and set $x=B/B_*$, $\omega=\chi/\theta$ and $s_0=(2-\delta)/\sqrt R$. For the two ratios $\xi=b'/b$ and $\sigma=a/(\sqrt{d_0}\,b)$ we claim that
\begin{equation}\label{cp:range}
 |\xi|\le2\sqrt{1-x},\qquad
 \omega s_0x\le\sigma\le3/2.
\end{equation}
Indeed,~\eqref{cp:sigma} gives $\sigma\ge\ell x/\sqrt{H\gamma}\ge\omega s_0x$ and $\sigma\le2/\sqrt3+2(\beta+1)Q_*\le2/\sqrt3+3/10<3/2$.
For the derivative, put $b_*=A_0^{p-1}=\sqrt{H(\beta+1)/J_0}$. Combining~\eqref{eq:tangent-W} and~\eqref{eq:tangent-upper} gives
\begin{equation*}
 (v'/(\beta v))^2+(v^{p-1}/b_*)^{2/\ell}\le1.
\end{equation*}
The same inequality holds for the interpolant $V_s$ of Section~\ref{sec:weighted} by convexity of $(v,v')\mapsto (v')^2/v$ and $v\mapsto v^{1+2/\beta}$ after multiplication by $v$. Using $1-t^{2/\ell}\le(2/\ell)(1-t)$ on $[0,1]$, we have for $b_s=V_s^{p-1}$
\begin{equation*}
 |b_s'|\le\ell b_s\sqrt{1-(b_s/b_*)^{2/\ell}}
 \le2b_s\sqrt{1-b_s/b_*}.
\end{equation*}
Since $t\mapsto t\sqrt{1-t}$ is concave on $[0,1]$ and $x\le b/b_*$, integration in $s$ proves~\eqref{cp:range}.

\subsubsection*{Concavity in \texorpdfstring{$\omega$}{omega}}

To compare the coefficients of $u'^2$ in~\eqref{cp:squares}, set
\begin{equation*}
 P=\frac{\sqrt R}{2(1+\delta)},\quad S=\frac{3\delta\sqrt R}{10}.
\end{equation*}
Since $2k=\beta\theta$,~\eqref{cp:G} and~\eqref{cp:moment} give
\begin{equation*}
 \frac{\chi^2 B\theta}{4G}\le P x,\qquad \frac{QB\theta}{4k}\le Sx.
\end{equation*}
In the second estimate we used $Q_*B_*\theta/(4k)=3\delta\sqrt{H\gamma}/(10\beta)\le S$. Furthermore $(k-M)/\theta\ge-\omega/2$, since $k\ge M$ for $\beta\ge3/2$ and $k-M=-1/2$ at $\beta=1$.
The lower bound for $\sigma$ in~\eqref{cp:range} depends on $\omega$. Before applying concavity we must therefore express $\sigma$ as a convex combination of values admissible at $\omega=0$ and $\omega=1$. Set
\begin{equation*}
 \sigma_1=\max\{\sigma,s_0x\},\qquad
 \sigma_0=\begin{cases}
 (\sigma-\omega\sigma_1)/(1-\omega)&\text{if }\omega<1,\\
 0&\text{if }\omega=1.
 \end{cases}
\end{equation*}
By~\eqref{cp:range}, both numbers lie in $[0,3/2]$ and $\sigma_1=\sigma$ when $\omega=1$. Thus $\sigma=(1-\omega)\sigma_0+\omega\sigma_1$ in both cases.
Put $U=\chi u'/2$. Using $2/\theta=1+\omega$ and $2\nu/\theta=1-\omega$ in~\eqref{cp:squares}, we obtain
\begin{align}
 \frac{\mathcal Q}{B\theta}\ge{}&
 (1-\omega\sigma_1/2)u^2+w^2+
 \big[(1-\omega)(\sigma_0-3/4-\xi/2)+\omega(\sigma_1-3/2)\big]uw\notag\\
 &+(1+\omega)Uw+\frac{U^2}{Px}
 -Sx\big[(1+\omega)U+w-(1-\omega)\xi u/2\big]^2.\label{cp:hand}
\end{align}
The right side is concave in $\omega$ with the other quantities fixed. Its coefficient of $U^2$ is at least $(1-4PS)/(Px)>0$, since $4PS=3\delta(3-\delta)/5<1$. We minimize in $U$ at the two endpoints.

At $\omega=0$ the minimum is
\begin{equation*}
 \left(1-\frac{Sx\xi^2}{4(1-PSx^2)}\right)u^2+
 \left(\sigma_0-\frac34-\frac{1-2Sx}{2(1-PSx^2)}\xi\right)uw+
 \frac{1-(P/4+S)x}{1-PSx^2}w^2.
\end{equation*}
As $P\le1$, $S\le3/20$ and $\xi^2\le4(1-x)$, this is at least
\begin{equation*}
 \frac9{10}u^2-\left(\frac34+\sqrt{1-x}\right)|uw|
 +\left(1-\frac{2x}5\right)w^2\ge0.
\end{equation*}
For the first coefficient use $x(1-x)\le1/4$. For the last inequality apply Cauchy--Schwarz to get
$(3/4+\sqrt{1-x})^2\le(7/4)(7/4-x)<(18/5)(1-2x/5)$.

At $\omega=1$ positivity of the minimum is equivalent to
\begin{equation*}
 \Lambda(x):=\frac{1-(P+S)x}{1-4PSx^2}>
 \Psi(\sigma_1):=\frac{(3/2-\sigma_1)^2}{4-2\sigma_1}.
\end{equation*}
The function $\Psi$ is decreasing and convex on $[0,3/2]$, so $\Psi(\sigma_1)\le(1-x)\Psi(0)+x\Psi(s_0)$. Since $4PS<1$,
\begin{equation*}
 \Lambda(x)=\frac1{1+2\sqrt{PS}\,x}-\frac{x(\sqrt P-\sqrt S)^2}{1-4PSx^2}
 \ge\frac34(1-x)+x\Lambda(1).
\end{equation*}
We used the tangent to the first term at $x=1$, whose intercept is at least $3/4$, and $1-4PSx^2\ge1-4PS$. Since $\Psi(0)=9/16$, it remains to compare $\Psi(s_0)$ and $\Lambda(1)$.

Since $R$ increases and $\sqrt R<2$, the function $s_0+\delta/4$ decreases on $[0,1/4]$ and $s_0(1/4)=7/\sqrt{55}>15/16$. Hence
\begin{equation*}
 \Psi(s_0)\le \Psi(1-\delta/4)=\frac{(2+\delta)^2}{8(4+\delta)}
 \le\frac{1+\delta}{8}<\Lambda(1).
\end{equation*}
For the last inequality use $\sqrt{(3-\delta)/(1+\delta)}<7/4-\delta$, which follows from
\begin{equation*}
 (1+\delta)(7/4-\delta)^2-(3-\delta)
 =\frac{1-\delta}{16}+\frac{5\delta}{2}(1/4-\delta)+\delta^3>0.
\end{equation*}
Indeed,
\begin{align*}
 8(1-P-S)-(1+\delta)(1-4PS)
 &=7-\delta+\frac{3\delta R}{5}
 -\left(4+\frac{12\delta(1+\delta)}5\right)\sqrt{\frac{3-\delta}{1+\delta}}\\
 &>\frac{3\delta}{5}(1-\delta+3\delta^2)>0.
\end{align*}
This proves nonnegativity in~\eqref{cp:hand}. Multiplying back by $B\theta$ gives a lower bound $B_*\theta\chi^2(1-4PS)/(4P)$ for the coefficient of $u'^2$ in $\mathcal Q$. If $\tau=0$, then $\mathcal Q=G u'^2$ and~\eqref{cp:G} suffices.

\subsection{The potential and the quadratic form in dimension three}\label{app:orthogonal}

Here $\beta=1/2$, $0<\delta\le3/5$, $p=5-2\delta$ and $D=\lambda^2-\beta^2=\delta(1+\delta)/2$. We first bound $Q$ and $C_0$ for the comparison in~\eqref{rot:comparison}. We then complete the squares in $x$ and $x'$ in~\eqref{rot:form}.

\begin{proof}[Proof of~\eqref{rot:scalar}]
Lemma~\ref{lem:tail-moment} gives $Q\le3\delta(1+\delta)/8=3D/4$. Since $C_0^2=\beta(\beta+1)d_0/J_0$ and $d_0=2\gamma|\Sn|$, the formula for $J_0$ in Proposition~\ref{prop:tangent} gives
\begin{equation}\label{rot:amplitude}
 \mathcal A(\delta):=\frac{4^\delta\Gamma(5/2-\delta)}{\Gamma(5/2)\Gamma(1-\delta)},\qquad
 C_0^2=\frac9{16}(1+2\delta)\mathcal A(\delta).
\end{equation}
With $\psi=\Gamma'/\Gamma$, both $\mathcal A$ and $C_0^2$ are log-concave, since $\psi'(x)=\sum_{j\ge0}(x+j)^{-2}$ decreases on $(0,\infty)$. By the recurrence and duplication formulas for $\Gamma$,
\begin{equation*}
 \left.\frac{\dd}{\dd\delta}\log C_0^2\right|_{\delta=1/2}
 =1+\log4+\psi(1/2)-\psi(2)=0.
\end{equation*}
Thus $C_0^2\le C_0^2(1/2)=3/\pi$. Also $\mathcal A(0)=1$ and $(\log\mathcal A)'(0)=4\log2-8/3<1/3$, so $\log \mathcal A(\delta)\le\delta/3\le\log(1+2\delta)$. This proves both bounds on $C_0$.
\end{proof}

\begin{proof}[Proof of Lemma~\ref{lem:rot-arithmetic}]
Recall from the change of coordinates in Section~\ref{sec:coupled} that $g=1/(p+1)$, $f=1-g$ and $\zeta=f-g$. For $(z,L)$ in~\eqref{rot:domain} we have $\mu=\zeta z(1-L)$ and $0\le\mu\le\delta+D/4$ by~\eqref{rot:gap}. Put $\rho=fQz^2$, $\iota=\mu-2gD$ and $J=4(2\lambda-1)/p-\rho$. Then
\begin{equation}\label{rot:Xlower}
 \rho\le\frac3{10}z^2,\qquad p\rho<2\delta,\qquad
 J>\rho,\qquad -2gD\le \iota\le\delta.
\end{equation}
Indeed, $f\le5/6$, $Q\le3D/4\le9/25$, $z\le1$ and $p(1+\delta)\le49/8$ give the first two. The others follow from $2\lambda\ge1+\delta$, $\mu\le\delta+D/4$ and $2g\ge1/3$.

Put $r=y'/(2p)$. The terms in~\eqref{rot:form} containing $x$ or $x'$ are
\begin{equation*}
 \zeta D x^2-2\sqrt p\,\iota xr+\frac{pJ}{4}x'^2
 +\sqrt p\,x'\big[(\iota-\rho)y-\rho r\big].
\end{equation*}
Completing the two squares leaves a quadratic form in $(y,r)$ with symmetric matrix
\begin{equation}\label{rot:coeff}
 \begin{aligned}
 a_{11}&=\zeta D+z+\mu-\rho-\frac{(\iota-\rho)^2}{J},\\
 a_{12}&=a_*+\zeta D+z+\mu-\rho+\frac{\rho(\iota-\rho)}J,\\
 a_{22}&=4p(p-2\lambda)-\frac{p\iota^2}{\zeta D}-\rho\left(1+\frac{\rho}{J}\right).
 \end{aligned}
\end{equation}
We claim that
\begin{equation}\label{rot:det}
 a_{11}\ge\frac D4+z-\frac34z^2,\qquad
 0\le a_{12}\le\frac43D+\min\{7z,21/8\},\qquad a_{22}>30.
\end{equation}

\smallskip
\noindent\emph{The first diagonal entry.}
For fixed $z$,
\begin{equation}\label{rot:positive-side}
 a_{11}(\mu)-a_{11}(0)
 =\frac{\mu}{J}(J+4gD+2\rho-\mu)\ge0,
\end{equation}
because $\mu\le\delta+D/4\le4\delta/5+2D/3\le J+\rho+4gD$. At $\mu=0$, Cauchy--Schwarz gives
\begin{align*}
 \frac{p(2gD+\rho)^2}{(\zeta-1/4)D+3z^2/4-\rho}+p\rho
 &\le\frac{4pg^2D}{\zeta-1/4}+
       \frac{3p\rho z^2}{3z^2-4\rho}
 \le 2D+\frac53p\rho\\
 &\le\delta(1+\delta)\left(\frac{11}{3}-\frac54\delta\right)
 <4(2\lambda-1).
\end{align*}
At $z=0$ the second fraction is interpreted by continuity. Here we used $pg^2\le1/6$, $\zeta\ge7/12$, and $pf=p-1+g\le17/4-2\delta$. For the strict inequality observe that $2\lambda\le1+6\delta/5$, so
\begin{equation*}
 \frac{4(2\lambda-1)}{\delta}
 =4+\frac{4\delta}{2\lambda+1+\delta}
 \ge4+\frac76\delta,\qquad
 4+\frac76\delta-(1+\delta)\left(\frac{11}3-\frac54\delta\right)
 =\frac13-\frac54\delta(1-\delta)>0.
\end{equation*}
This proves the bound for $a_{11}$.

\smallskip
\noindent\emph{The mixed term.}
By~\eqref{rot:Xlower}, $a_{12}\ge(\zeta-2g)D+z-2\rho\ge0$. Also
\begin{equation*}
 -\rho+\frac{\rho(\iota-\rho)}J
 =\frac{\rho}J\left(\iota-\frac{4(2\lambda-1)}p\right)
 \le\frac{\mu}{5},
\end{equation*}
since $\iota\le\delta$, $\iota\le\mu$ and $4(2\lambda-1)/p\ge4\delta/5$. By~\eqref{rot:domain}, $\mu\le\zeta z(1-3z/4)$. Hence~\eqref{rot:positive} yields
\begin{equation*}
 a_{12}\le\frac43D+\min\{pz,f(3+\delta)/2\}+\frac95z-\frac35z^2
 \le\frac43D+\min\{7z,21/8\}.
\end{equation*}
Here $f(3+\delta)/2$ increases with $\delta$ and $(9z-3z^2)/5$ increases with $z$. Their sum is at most its value at $\delta=3/5$, $z=1$.

\smallskip
\noindent\emph{The second diagonal entry.}
Since $z(1-3z/4)\le1/3$, we have $\iota\le\zeta/3-2gD$. If $\iota\ge0$, use $\iota^2\le\delta(\zeta/3-2gD)$ to get
\begin{equation*}
 \frac{p\iota^2}{\zeta D}\le\frac{2p}{3(1+\delta)}-\frac{2p\delta}{p-1}
 \le\frac{10}3-4\delta.
\end{equation*}
For $\iota<0$ the same bound follows from $p\iota^2/(\zeta D)\le4pg^2D/\zeta\le4/7$. Thus
\begin{equation*}
 a_{22}\ge4(5-2\delta)(4-16\delta/5)-10/3+4\delta-3/5>30,
\end{equation*}
since the polynomial decreases on $[0,3/5]$. This proves~\eqref{rot:det}.

Finally put $s=\min\{3z,1\}$. Then $z-3z^2/4\ge s/4$. For $0\le D\le1/2$ and $0\le s\le1$, the second inequality below follows by convexity from the four vertices of this rectangle.
\begin{equation*}
 a_{12}^2\le\left(\frac43 D+\frac{21}{8}s\right)^2
 \le\frac{15}{2}(D+s)\le30a_{11}<a_{11}a_{22}.
\end{equation*}
The matrix in~\eqref{rot:coeff} is therefore positive definite.
\end{proof}

\medskip
\noindent\textbf{Use of AI tools.}
This paper continues our earlier joint work with J.~H.~Andrade and P.~Piccione~\cite{AFPY} on critical Hartree equations with isolated singularities.
We completed the proofs in the course of discussions with an AI assistant.
In particular, the AI assistant contributed ideas for classifying singular solutions in the case $0<\alpha<2$ (see Section~\ref{sec:weighted}).
We also used AI to polish the English of the manuscript.

\end{document}